\documentclass[11pt,a4paper,final,oneside,openright,reqno]{amsart}

 \usepackage{latexsym, amsfonts, amsthm, amsmath, amssymb, tikz, enumitem, booktabs, float,color,multicol,epsf, url,epsfig,epstopdf, array, setspace, graphicx, inputenc, csquotes, xcolor,tikz-cd}

\usepackage[margin=1in,footskip=0.25in]{geometry}
\usepackage{titlesec}
\usepackage{amsfonts}
\usepackage{amsmath}
\usepackage{amssymb}
\usepackage{url}
\usepackage{hyperref}
\usepackage{color}
\usepackage{lipsum}
\usepackage{mathtools}
 \usepackage[T1]{fontenc}
\usepackage{tikz-cd}
\tikzcdset{scale cd/.style={every label/.append style={scale=#1},
    cells={nodes={scale=#1}}}}
 \usepackage{url}
 \usepackage{hyperref}
\usepackage{pdfpages}
\usepackage{graphicx}
\usepackage{titletoc}
\usepackage{marginnote}
\usepackage{enumitem}
\usepackage[all]{hypcap}
\usepackage{mathtools}
\usepackage{titlesec}
\titleformat{\subsubsection}[hang]
  {\normalfont\normalsize\bfseries}
  {\thesubsubsection}{1em}{}

\titlecontents{section}
  [0em] 
  {\vspace{0.5em}} 
  {\thecontentslabel\quad} 
  {} 
  {\hfill\contentspage} 
  [\vspace{0.5em}] 

\titlecontents{subsection}
  [0em] 
  {\vspace{0.3em}} 
  {\thecontentslabel\quad} 
  {} 
  {\hfill\contentspage} 
  [\vspace{0.3em}] 

\let\oldcup\cup
\let\oldcap\cap
\usepackage{mathabx}
\let\cup\oldcup
\let\cap\oldcap

\titleformat{\section}
{\normalfont\Large\bfseries}{\thesection}{1em}{}
\titleformat{\subsection}
{\normalfont\large\bfseries}{\thesubsection}{1em}{}

\numberwithin{equation}{section}

\newcommand{\mylabel}[2]{#2\def\@currentlabel{#2}\label{#1}}

\newcommand{\defeq}{\mathrel{\mathop:}=}

\newtheorem*{theorem*}{theorem}
\newtheorem{theorem}{Theorem}[section]
\newtheorem{corollary}[theorem]{Corollary}
\newtheorem{proposition}[theorem]{Proposition}
\newtheorem{lemma}[theorem]{Lemma}
\theoremstyle{definition}
\newtheorem{example}[theorem]{Example}
\newtheorem{definition}[theorem]{Definition}
\newtheorem{remark}[theorem]{Remark}
\newtheorem*{remark*}{Remark}

\newcommand{\Address}{{
  \bigskip
  \footnotesize 
 
 \noindent\textsc{School of Mathematical Sciences, Tel Aviv University, Ramat Aviv, Tel Aviv 69978
Israel}\\
 \textit{E-mail address:}\href{mailto:smatijevic@tauex.tau.ac.il}{\tt smatijevic@tauex.tau.ac.il}
}}

\title{Contact Dynamics on Lipschitz Hypersurfaces}

\author{Stefan Matijevi{\'c}}

\begin{document}

\maketitle

\begin{abstract}

We develop generalized characteristics on Lipschitz hypersurfaces in
smooth symplectic manifolds and Reeb dynamics on those of contact type,
recovering classical $C^1$ dynamics and Clarke's Hamiltonian formulation
in the convex case. We prove existence and completeness results for
trajectories and give examples from mechanics. For Hamiltonians given by nonconstant $C^1$ functions of the Liouville
coordinate, a condition on the hypersurface characterizes energy
conservation and thus determines when the Hamiltonian--Reeb
correspondence holds. This condition holds
for Clarke regular hypersurfaces of contact type in an arbitrary
symplectic manifold and for polyhedral ones in $\mathbb{R}^{2n}$, but
can fail in general.

Using a metric that controls hypersurfaces and their conormal
directions, we extend Czarnecki and Rifford's smooth approximation
theorem to manifolds. The resulting stability of Reeb dynamics yields
closed generalized Reeb orbits on closed hypersurfaces of contact type
in symplectic four-manifolds and in $\mathbb{R}^{2n}$, and on those
enclosing the zero section in cotangent bundles over closed manifolds.
With the ambient Liouville form fixed, capacities extend uniquely and
continuously from smooth to Lipschitz Liouville domains. If the finite
values of a capacity lie in the boundary action spectrum in the smooth
case, the same holds for its Lipschitz extension. In dimension four,
ECH spectral invariants and capacities also extend continuously, with
finite values given by sums of actions of embedded closed generalized
Reeb orbits counted with multiplicity.

\end{abstract}

\tableofcontents

\section{Introduction}
The study of motion in classical mechanics leads naturally to
Hamiltonian dynamics on energy hypersurfaces. In the $C^1$
setting, hypersurfaces of contact type provide a framework for
studying these dynamics using contact and symplectic geometry. Yet $C^1$
regularity can fail in elementary mechanical models.

Consider a mass constrained to move along a line and attached
to two inclined springs, as in \cite{CWPGT06,CWPGT08}.
As the separation between the spring supports tends to zero,
the conservative model reduces, after normalization, to
\[
H:T^*\mathbb{R}\longrightarrow\mathbb{R},
\qquad
H(q,p)=\frac12p^2+\frac12(|q|-1)^2.
\]
This bistable oscillator arises in models of mechanical
snap-through and has stable equilibria at
$(q,p)=(\pm1,0)$, while its restoring force jumps at the
origin. For every $E>\tfrac12$, the sublevel set
$\{H\leq E\}$ is the union of two overlapping discs centered
at $(\pm1,0)$. Its boundary is a compact, star-shaped
Lipschitz curve with two corners, bounding a nonconvex domain.

A complementary motivation for this project comes from
symplectic invariants. The symplectic capacities of a compact
domain often depend only on the symplectic type of its interior,
whereas their interpretation as periods of closed Reeb orbits
requires suitable boundary assumptions. Such assumptions are
not preserved by symplectomorphisms between interiors. Indeed,
the construction in \cite{BM25} associates to every smoothly
bounded domain in $\mathbb{R}^{2n}$ a domain with symplectomorphic
interior whose boundary has full Hausdorff dimension $2n$.
This raises a natural question: how much boundary regularity
is needed to retain this dynamical interpretation?

Clarke's foundational work \cite{Cla81} established a
Hamiltonian framework for Reeb dynamics on convex
hypersurfaces. Beyond convexity, solutions of differential
inclusions associated with locally Lipschitz Hamiltonians
need not conserve energy \cite{Kun96}, so energy levels need
not be invariant. This motivates an approach in which Reeb
dynamics is defined directly on the hypersurface.

We develop a theory of generalized characteristics on
Lipschitz hypersurfaces in smooth symplectic manifolds and
Reeb dynamics on those of contact type, and establish
corresponding existence, completeness, and invariance results.
For Hamiltonians given by nonconstant $C^1$ functions of the Liouville
coordinate, we show that energy is conserved along every generalized
Hamiltonian trajectory if and only if the multiflow of the extended
Reeb vector field preserves the Liouville foliation. We give an
equivalent condition on the hypersurface itself, which determines
when the Hamiltonian--Reeb correspondence holds. We establish this invariance
for Clarke regular hypersurfaces of contact type in $(M,\omega)$ and for
polyhedral hypersurfaces of contact type in $\mathbb{R}^{2n}$.
We also give counterexamples showing that it can fail in general.

Using smooth approximation and stability results for
generalized Reeb dynamics with respect to a suitable metric,
we prove the existence of closed orbits on hypersurfaces of
contact type in four-dimensional symplectic manifolds, in
Euclidean space, and in cotangent bundles for hypersurfaces
enclosing the zero section. Finally, we establish continuity
and extension results for symplectic capacities, together
with spectrality results relating their finite values to
closed generalized Reeb orbits or, in the ECH setting,
finite collections of such orbits.

\subsection*{Generalized characteristics and Reeb dynamics}

We begin by extending the notions of the characteristic bundle
and characteristics to Lipschitz hypersurfaces in a symplectic
manifold $(M,\omega)$. We refer the reader to
Section~\ref{sectionpreliminaries} for the notation and
background from nonsmooth analysis used below.

Let $\Omega\subset(M,\omega)$ be an epi-Lipschitz domain.
We define the \emph{positive characteristic cone field}
on $\partial\Omega$ by
\[
    \mathcal{C}_\Omega^+(x)
    \defeq
    \left\{
        v\in T_xM
        \;\middle|\;
        \omega_x(v,u)\geq 0
        \quad\forall u\in T_\Omega^C(x)
    \right\},
    \qquad x\in\partial\Omega,
\]
and the \emph{negative characteristic cone field} by
\[
    \mathcal{C}_\Omega^-(x)
    \defeq
    \left\{
        v\in T_xM
        \;\middle|\;
        \omega_x(v,u)\leq 0
        \quad\forall u\in T_\Omega^C(x)
    \right\},
    \qquad x\in\partial\Omega.
\]

These cones are closed, convex, and opposite:
\[
    \mathcal{C}_\Omega^-(x)
    =-\mathcal{C}_\Omega^+(x).
\]
Since $T_\Omega^C(x)$ has nonempty interior and $\omega$
is nondegenerate,
\[
    \mathcal{C}_\Omega^-(x)\cap\mathcal{C}_\Omega^+(x)=\{0\}.
\]

\begin{definition}
Let $\Sigma\subset M$ be a Lipschitz hypersurface.
Its \emph{unoriented characteristic cone field} is defined by
\[
    \mathcal{C}_\Sigma(x)
    \defeq
    \mathcal{C}_\Omega^+(x)\cup\mathcal{C}_\Omega^-(x),
    \qquad x\in\Sigma,
\]
where $\Omega$ is an epi-Lipschitz domain with
$\partial\Omega=\Sigma$ locally near $x$.
\end{definition}

Switching the local side interchanges the positive and negative
characteristic cones, so their union is independent of the
choice of $\Omega$. When $\Sigma$ is $C^1$,
\[
    \mathcal{C}_\Sigma(x)
    =\ker\bigl(\omega_x\bigr|_{T_x\Sigma}),
\]
recovering the classical characteristic line bundle.
In the standard symplectic space $(\mathbb{R}^{2n},\omega_0)$,
where
\[
    \omega_0\defeq\sum_{j=1}^n dx_j\wedge dy_j,
\]
we have
\[
    \mathcal{C}_\Sigma(x)
    =J_0N_\Omega^C(x)\cup\bigl(-J_0N_\Omega^C(x)\bigr).
\]
Here we identify covectors with vectors using the Euclidean
inner product, and $J_0$ is the standard complex structure,
with the convention
\[
    \omega_0(u,v)=\langle J_0u,v\rangle.
\]

\begin{definition}
A locally Lipschitz curve $\gamma:I\to\Sigma$ is a
\emph{parametrized generalized characteristic} if
\begin{equation}\label{characteristicsequationdefinition}
    \partial\gamma(t)
    \subset
    \mathcal{C}_\Sigma(\gamma(t))\setminus\{0\},
    \qquad t\in I,
\end{equation}
where $\partial\gamma(t)$ is its Clarke generalized derivative
(see Definition~\ref{definitionClarkegeneralizedderivative}).
A \emph{generalized characteristic} is an equivalence class
of parametrized generalized characteristics under locally
bi-Lipschitz reparametrizations.
\end{definition}

\begin{remark*}
Condition~\eqref{characteristicsequationdefinition}
characterizes Lipschitz immersions into $\Sigma$ whose tangent
directions lie in $\mathcal{C}_\Sigma$ almost everywhere and
whose orientation relative to the characteristic cones is
locally preserved
(see Lemma~\ref{characterisationofgeneralisedcharacteristicslocally}).
\end{remark*}

\begin{proposition}\label{mainexistanceofcharacteristics}
Let $\Sigma$ be a Lipschitz hypersurface in $(M,\omega)$.
Then:
\begin{enumerate}
    \item Every point of $\Sigma$ lies on a generalized
    characteristic.

    \item If $\Sigma$ is $C^1$, generalized characteristics
    coincide with classical characteristics.

    \item $C^1$ symplecto\-morphisms preserve generalized
    characteristics.
\end{enumerate}
\end{proposition}

To define Reeb dynamics, we equip the hypersurface with
a transverse Liouville vector field. Recall that a Liouville
vector field for $\omega$ is a smooth vector field $Y$,
defined on an open subset of $M$, satisfying
\[
    \mathcal{L}_Y\omega=\omega.
\]
Its associated Liouville form $\lambda=\iota_Y\omega$
satisfies $d\lambda=\omega$.

\begin{definition}
A compact Lipschitz hypersurface
$\Sigma\subset(M,\omega)$ is of contact type if it admits
a transverse Liouville vector field defined near $\Sigma$.
\end{definition}

Transversality to Lipschitz hypersurfaces is understood
in the sense of Definition~\ref{definitiontransversallity}.

Once the associated Liouville form $\lambda$ is fixed,
we say that $\Sigma$ is of contact type with respect to
$\lambda$ and write $(\Sigma,\lambda)$.

\begin{remark*}
Up to symplectomorphisms between neighborhoods preserving
the associated Liouville forms, Lipschitz hypersurfaces of
contact type are precisely Lipschitz graphs in Liouville
collars of closed, smooth contact manifolds.

Indeed, let $(N,\alpha)$ be a closed, smooth contact
manifold. In the Liouville collar
\[
    \bigl((-\delta,\delta)\times N,d(e^s\alpha)\bigr),
\]
the graph
\[
    \Sigma_f=\{(f(x),x)\mid x\in N\}
\]
of any Lipschitz function $f:N\to(-\delta,\delta)$ is transverse
to $\partial_s$ and hence of contact type.
Conversely, the smooth approximation established below yields
a nearby smooth hypersurface transverse to the same Liouville
vector field as $\Sigma$. Its collar contains $\Sigma$ as a
Lipschitz graph.
\end{remark*}

\begin{definition}
Let $(\Sigma,\lambda)\subset(M,\omega)$ be a Lipschitz
hypersurface of contact type. Its \emph{set-valued Reeb
vector field} $R$ is defined by
\begin{equation}\label{ReebsystemforLipshitzhypersurfices}
    R(x)=\mathcal{C}_\Sigma(x)\cap
    \{v\in T_xM\mid \lambda(x)[v]=1\},
    \qquad x\in\Sigma.
\end{equation}
\end{definition}

If $\Sigma=\partial\Omega$ for an epi-Lipschitz domain $\Omega$
and $Y$ is positively transverse to $\partial\Omega$, then
\[
    R(x)=\mathcal{C}_\Omega^+(x)\cap
    \{v\in T_xM\mid \lambda(x)[v]=1\}.
\]
Equivalently, the Reeb field is characterized by
\[
    \iota_R\omega|_{T^C_\Omega(x)}\geq 0,
    \qquad \iota_R\lambda=1.
\]

Let $I\subseteq\mathbb{R}$ be an interval.
An absolutely continuous curve $\gamma:I\to\Sigma$ is a
\emph{(generalized) Reeb orbit} if
\begin{equation}\label{generalizedReebsystem}
    \dot{\gamma}(t)\in R(\gamma(t))
    \quad\text{for a.e. }t\in I.
\end{equation}

\begin{proposition}
\label{existanceofReebdynamicsmain}
Let $(\Sigma,\lambda)\subset(M,\omega)$ be a compact Lipschitz
hypersurface of contact type, and let $R$ be its generalized
Reeb field. Then the following statements hold:
\begin{enumerate}
    \item For every $x\in\Sigma$, the set $R(x)\subset T_xM$
    is nonempty, convex, and compact.

    \item The set-valued map
    \[
        R:\Sigma\rightrightarrows TM
    \]
    is upper semicontinuous. That is, for every $x\in\Sigma$
    and every open set $W\subset TM$ containing $R(x)$,
    there exists a neighborhood $V$ of $x$ in $\Sigma$
    such that
    \[
        R(y)\subset W,\qquad y\in V.
    \]

    \item Through every point of $\Sigma$ there passes a local
    Reeb orbit. Moreover, every maximal Reeb orbit is defined
    on $\mathbb{R}$.

    \item If $\Sigma$ is $C^1$, then $R$ is single-valued and
    agrees with the usual continuous Reeb vector field.
    Generalized Reeb orbits are then precisely the integral
    curves of this vector field.
\end{enumerate}
\end{proposition}

Reeb orbits on Lipschitz hypersurfaces of contact type need
not be uniquely determined by their initial point.
As we show below, in the convex setting our definition
recovers Clarke's generalized Hamiltonian formulation
\cite{Cla81}, in which many examples of nonuniqueness
are known. Uniqueness holds under $C^{1,1}$ regularity.
It also holds on the boundaries of the symplectic convex
four-polytopes considered in \cite{CH21}. Indeed, Naugle
proves local uniqueness of oriented unit-speed generalized
characteristics on these boundaries
\cite[Proposition~3.2.2 and Theorem~3.2.30]{Nau18}.
Integrating the standard Liouville form along such a
characteristic determines its Reeb parametrization
once the initial point is fixed.

\begin{remark*}
Unlike in the smooth case, Reeb dynamics on Lipschitz
hypersurfaces cannot generally be defined intrinsically,
without reference to the ambient $C^2$ symplectic manifold.

Indeed, Example~\ref{starshpaeddomainstrictlycontactomorphicwithdifferentReebdynamics}
provides a star-shaped domain $W\subset\mathbb{R}^4$
and a strict bi-Lipschitz contactomorphism
\[
    \varphi:(\partial W,\lambda_0)\longrightarrow(S^3,\lambda_0),
\]
although Reeb dynamics on $\partial W$ is not unique.
Since Reeb dynamics on $S^3$ is unique, some Reeb orbit on
$\partial W$ is not mapped to a Reeb orbit on $S^3$.
Extending $\varphi$ radially also shows that bi-Lipschitz
symplectomorphisms need not preserve generalized
characteristics.
\end{remark*}

\subsection*{Examples}

We now give examples from mechanics, navigation, and billiards.
Following \cite{Cla79b, Cla81}, we define the generalized
Hamiltonian field of a locally Lipschitz Hamiltonian $H$ by
\[
    X_H(x)
    :=\{v\in T_xM\mid -\iota_v\omega_x\in \partial H(x)\}.
\]

See Definition~\ref{definitionClarkegeneralizeddifferential}
for $\partial H$ and the subsequent discussion for details
on generalized Hamiltonian fields in the Lipschitz setting.

Let $H$ be locally Lipschitz and suppose that, for a smooth
Liouville vector field $Y$ and some $r>0$,
\[
H(\phi_Y^s(x))=e^{rs}H(x).
\]
Then every compact positive level $\Sigma_E=\{H=E\}$ is of
contact type. Indeed, $Y$ is nonzero on $\Sigma_E$, and in a
flow box for $Y$ the level is the Lipschitz graph
\[
s=\frac{1}{r}\log\frac{E}{H(u,0)},
\]
which is transverse to $Y$.

In the Liouville collar of $\Sigma_E$, the Hamiltonian has
profile $\varphi(s)=Ee^{rs}$. Applying
Proposition~\ref{energyconservationliouvillepreservationeqivalence}
at $s=0$, we obtain
\[
R=\frac{1}{rE}X_H\big|_{\Sigma_E},
\]
where $R$ is the generalized Reeb field with respect to
$\lambda=\iota_Y\omega$. Hamiltonian trajectories contained
in $\Sigma_E$ therefore become Reeb trajectories after a
constant rescaling of time.

\textbf{Cosphere bundles and optical metrics:}
Let $Q$ be a closed smooth manifold and
$F:T^*Q\setminus\{0\}\to(0,\infty)$ a locally Lipschitz,
fibrewise positively $1$-homogeneous function.
The unit cosphere $\Sigma=\{F=1\}$ is of contact type
with respect to $Y=p\partial_p$, with $R=X_F$.

A smooth Riemannian metric $g$ and a positive Lipschitz
refractive index $a$ determine the optical co-norm
\[
    F(q,p)=\frac{|p|_{g^*}}{a(q)}.
\]
Its unit cosphere is $\{|p|_{g^*}=a(q)\}$.
Thus a nonsmooth refractive index produces a nonsmooth
hypersurface, even though each fibre section is smooth.

\textbf{Zermelo navigation:}
Let $(Q,g)$ be a closed smooth Riemannian manifold and
$W$ a Lipschitz wind field with $|W|_g<1$.
The admissible velocities are
\[
    \dot q=W(q)+u,\qquad |u|_g\le1.
\]
In Euclidean space, control systems of this form with
locally Lipschitz drifts are studied in \cite{BIN18}.
The corresponding maximized Hamiltonian is
\[
    H(q,p)
    =\max_{|u|_g\le1}p(W(q)+u)
    =|p|_{g^*}+p(W(q)).
\]
It is positive away from the zero section and fibrewise
$1$-homogeneous. Thus $\{H=1\}$ is of contact type,
with $R=X_H$.
A concrete example on the flat torus is
\[
    W(q)=\varepsilon|\sin q_1|\partial_{q_2},
    \qquad 0<\varepsilon<1.
\]

\textbf{Mechanical energy surfaces:}
Let $Q$ be a closed manifold equipped with a smooth
Riemannian metric $g$, and let $V\in C^{0,1}(Q)$.
The Hamiltonian
\[
    H(q,p)=\frac12|p|_{g^*}^2+V(q)
\]
has compact energy surfaces of contact type for $E>\max V$.
With respect to $\lambda_{\mathrm{can}}$,
\[
    R=\frac{X_H}{2(E-V(q))}.
\]
These hypersurfaces are also the unit cospheres of the
Lipschitz Jacobi metrics $2(E-V)g$.

A simple nonconvex example in $\mathbb{R}^{2n}$ is
the bistable Hamiltonian
\[
    H(q,p)=\frac12(|p|^2+|q|^2)-|q_1|+\frac12.
\]
For $n=1$, this agrees, up to normalization and an additive
constant, with the conservative discontinuous limit of the
inclined-spring oscillator studied in
\cite{CWPGT06,CWPGT08}.
For $E>\frac12$, its sublevel set is the union of two
overlapping balls. Its boundary is of contact type
with respect to $Y_0=\frac12(q\partial_q+p\partial_p)$,
since, for every $(q,p)\in\{H=E\}$ and every
$\zeta_0\in\partial H(q,p)$,
\[
    \zeta_0(Y_0(q,p))
    =E-\frac12+\frac12|q_1|>0.
\]

\textbf{Billiard doubles:}
Let $(Q,g)$ be a compact smooth Riemannian manifold
with smooth boundary. In boundary normal coordinates,
write $g=ds^2+h_s$.
The double $DQ$ carries the Lipschitz metric
\[
    g_D=ds^2+h_{|s|}.
\]
See \cite[Section~2.2]{Gia26} for this construction.
Its unit cosphere is a compact Lipschitz hypersurface
of contact type in $T^*DQ$, with
\[
    R=X_H,\qquad H(q,p)=\frac12|p|_{g_D^*}^2.
\]
Geodesics crossing the seam transversely fold to billiard
trajectories in $Q$ satisfying the usual reflection law.
The table need not be convex. Tangential encounters
require separate treatment.

\subsection*{Conservation of energy and Liouville foliation}

A locally Lipschitz Hamiltonian $H:M\to\mathbb{R}$ satisfies
the \emph{energy conservation property} if $H\circ\gamma$
is constant along every generalized Hamiltonian trajectory,
that is, along every absolutely continuous curve $\gamma:I\to M$
satisfying
\[
\dot{\gamma}(t)\in X_H(\gamma(t))
\qquad\text{for almost every }t\in I,
\]
where
\[
X_H(x)
:=
\{v\in T_xM\mid -\iota_v\omega_x\in\partial H(x)\}.
\]

As noted in \cite{Cla79b} and demonstrated in \cite{Kun96},
Lipschitz Hamiltonians need not satisfy this property.
We now consider Hamiltonians adapted to hypersurfaces
of contact type.

Let $(\Sigma,Y)$ be a Lipschitz hypersurface of contact type.
The flow $\varphi_Y^s$ of $Y$ defines the
\emph{Liouville foliation}
\[
\{\Sigma_s\}_{s\in(-\varepsilon,\varepsilon)},
\qquad
\Sigma_s:=\varphi_Y^s(\Sigma),
\]
of the neighborhood
\[
U:=\bigcup_{s\in(-\varepsilon,\varepsilon)}\Sigma_s.
\]
We extend the generalized Reeb field $R$ from $\Sigma$
to $U$ by
\[
\widetilde R(\varphi_Y^s(x))
:=
e^{-s}D\varphi_Y^s(x)R(x),
\qquad
x\in\Sigma,\quad s\in(-\varepsilon,\varepsilon).
\]
The extended Reeb equation for absolutely continuous curves
$\gamma:I\to U$ is
\[
\dot{\gamma}(t)\in\widetilde R(\gamma(t))
\qquad\text{for almost every }t\in I.
\]

\begin{definition}\label{definitionliouvillefoliationinvarianceproperty}
We say that $(\Sigma,Y)$ satisfies the
\emph{Liouville foliation invariance property} if every solution
of the extended Reeb equation remains in the leaf containing
its initial point.
\end{definition}

This property is the geometric counterpart of energy conservation
for Hamiltonians depending only on the Liouville coordinate.

\begin{proposition}\label{energyconservationliouvillepreservationeqivalence}
Let $(\Sigma,Y)$ be a Lipschitz hypersurface of contact type,
and let $\varphi:(-\varepsilon,\varepsilon)\to\mathbb{R}$
be a nonconstant $C^1$ function. Define the Hamiltonian
\[
H:U\to\mathbb{R},
\qquad
H|_{\Sigma_s}=\varphi(s).
\]
Then
\[
X_H|_{\Sigma_s}
=
\varphi'(s)\widetilde{R}|_{\Sigma_s},
\qquad s\in(-\varepsilon,\varepsilon).
\]
Moreover, $H$ satisfies the energy conservation property
if and only if $(\Sigma,Y)$ satisfies the Liouville
foliation invariance property.
\end{proposition}

Invariance of the entire Liouville foliation is equivalent
to invariance of the single leaf $\Sigma$. The property
can therefore be characterized by a condition on a particular
class of absolutely continuous curves on $\Sigma$
(see Lemma~\ref{lemmalocalcharacterisationpreservationoffoliation}).

In Example~\ref{Conservationofenergycounterexample},
we construct a star-shaped domain $W\subset\mathbb{R}^{2n}$
with Lipschitz boundary for which $(\partial W,\lambda_0)$
fails to satisfy the Liouville foliation invariance property.
Nevertheless, the property holds for a broad class of
Lipschitz hypersurfaces of contact type.

\begin{proposition}\label{propositionclarkeregularity}
Let $(\Sigma,Y)\subset(M,\omega)$ be a Lipschitz hypersurface
of contact type. Suppose that at least one of the following
conditions holds:
\begin{enumerate}
    \item $\Sigma$ is Clarke regular.
    \item $M=\mathbb{R}^{2n}$ and $\Sigma$ is polyhedral.
\end{enumerate}
Then $(\Sigma,Y)$ satisfies the Liouville foliation
invariance property.
\end{proposition}

Clarke regularity is defined in
Definition~\ref{definitionClarkeregurlarity}.
The class of Clarke regular hypersurfaces is invariant under
$C^1$ diffeomorphisms and includes all $C^1$ hypersurfaces
and boundaries of convex domains, as well as many Lipschitz
hypersurfaces that are neither $C^1$ nor locally boundaries
of convex domains.

The polyhedral case is not covered by Clarke regularity
in general. At a nonsmooth saddle point of a polyhedral
hypersurface, neither local side is convex, so neither
provides a Clarke regular defining domain.
Nevertheless, Liouville foliation invariance still holds.

\subsection*{Closed Reeb orbits and capacities}

Write $\mathbb{T}=\mathbb{R}/\mathbb{Z}$ for the circle.
Let $(\Sigma,\lambda)\subset(M,\omega)$ be a Lipschitz
hypersurface of contact type. We denote its set of closed
Reeb orbits by
\[
\mathcal{R}(\Sigma)
=
\left\{
\gamma:\mathbb{T}\to\Sigma \ \text{absolutely continuous}
\ \middle|\
\exists\,T>0:\ \dot{\gamma}(t)\in T R(\gamma(t))
\quad\text{a.e.}
\right\}
\]
and its action spectrum by
\[
\sigma(\Sigma,\lambda)
=
\{\mathcal{A}(\gamma)\mid \gamma\in\mathcal{R}(\Sigma)\},
\qquad
\mathcal{A}(\gamma)=\int_\gamma\lambda.
\]
Since $\lambda_{\gamma(t)}(\dot{\gamma}(t))=T$ almost
everywhere, we have $\mathcal{A}(\gamma)=T$. Thus the action
spectrum is precisely the set of periods of closed Reeb orbits,
including the periods of their multiple covers.

Our approximation and stability results use the
Clarke--Hausdorff metric, which controls Hausdorff convergence
of both domains and their unit Clarke normal bundles
(see Definitions~\ref{defClarkeHausdorffdistandeepiLipshitz}
and~\ref{defClarkeHausdorffdistandehypersurfice}).
Smooth approximation of closed epi-Lipschitz sets in this
metric was established in \cite{CR06}. We extend this
construction to compact coorientable Lipschitz hypersurfaces
and compact epi-Lipschitz domains in smooth manifolds.
Combining this approximation with the stability of Reeb
dynamics established in
Proposition~\ref{PropositionapproximationClarkeHausdorff}
yields the following theorem.

\begin{theorem}\label{mainexistanceofcloedcharacteristics}
Let $(\Sigma,\lambda)\subset(M,\omega)$ be a Lipschitz
hypersurface of contact type. Suppose that at least one of
the following conditions holds:
\begin{enumerate}
    \item $\dim M=4$,
    \item $(M,\omega)=(T^*Q,\omega_{\mathrm{can}})$, where $Q$
    is a closed manifold, and $\Sigma$ bounds a compact domain
    containing the zero section in its interior,
    \item $(M,\omega)=(\mathbb{R}^{2n},\omega_0)$.
\end{enumerate}
Then $(\Sigma,\lambda)$ admits a closed generalized Reeb orbit.
\end{theorem}

Theorem~\ref{mainexistanceofcloedcharacteristics} is a version
of the Weinstein conjecture for Lipschitz hypersurfaces.
It also extends Clarke's existence result for generalized
closed characteristics on boundaries of convex bodies
\cite{Cla81}.

The corresponding smooth existence results are due to
Taubes \cite{Tau07} when $\dim M=4$, Hofer--Viterbo
\cite[Corollary~1]{HV88} for hypersurfaces in $T^*Q$
enclosing the zero section, and Viterbo \cite{Vit87}
for hypersurfaces of contact type in $\mathbb{R}^{2n}$.
In the proof, we use quantitative versions of these results.

\begin{definition}
Let $(M,\omega)$ be a smooth symplectic manifold.
A \emph{Lipschitz Liouville domain} is a pair $(\Omega,\lambda)$,
where $\Omega\subset M$ is a compact epi-Lipschitz domain
and $\lambda$ is a smooth primitive of $\omega$ on an open
neighborhood of $\Omega$, such that the Liouville vector field
$Y$ defined by
\[
\iota_Y\omega=\lambda
\]
is positively transverse to $\partial\Omega$.
\end{definition}

For capacities in the Liouville setting, we follow the framework
of Gutt and Hutchings \cite{GH18}. We adapt their notion of
generalized Liouville embedding to the Lipschitz setting in
Definition~\ref{defgeneralizedLiouvilleembeding} and define
capacities on Lipschitz Liouville domains in
Definition~\ref{defcapacitiesLiouvilledomains}.

\begin{theorem}\label{maincapacitiestheorem}
Let $c$ be a capacity on smooth Liouville domains.
Then the following statements hold:
\begin{enumerate}
    \item There exists a unique extension of $c$ to a capacity
    $\overline{c}$ on Lipschitz Liouville domains that is
    continuous with respect to the Clarke--Hausdorff metric,
    with the ambient Liouville form held fixed.

    \item If $c(\Omega)\in\sigma(\partial\Omega,\lambda)$ for every
    smooth Liouville domain $(\Omega,\lambda)$ with
    $c(\Omega)<+\infty$, then
    $\overline{c}(\Omega)\in\sigma(\partial\Omega,\lambda)$ for every
    Lipschitz Liouville domain $(\Omega,\lambda)$ with
    $\overline{c}(\Omega)<+\infty$.
\end{enumerate}
\end{theorem}

\begin{remark}
Theorem~\ref{maincapacitiestheorem} applies to the symplectic
homology capacity \cite[Section~5.3]{Vit99} and to the
Gutt--Hutchings capacities \cite{GH18}.

The Floer--Hofer capacity \cite{FHW94}, the Ekeland--Hofer
capacities \cite{EH89,EH90}, and Viterbo's generating-function
capacity \cite{Vit92} are already defined on Euclidean domains.
For these capacities, the same Liouville-flow comparison gives
Clarke--Hausdorff continuity at every compact domain in
$\mathbb{R}^{2n}$ with Lipschitz boundary admitting a globally
defined Liouville vector field that is positively transverse
to every boundary component.
\end{remark}

\begin{remark}
In a symplectic four-manifold, the approximation argument
also extends ECH spectral invariants \cite{Hut11} to closed
Lipschitz hypersurfaces of contact type. The Liouville form
need only be defined on a neighborhood of the hypersurface.
For continuity, we restrict to hypersurfaces that are graphs
over a fixed closed smooth hypersurface in a fixed Liouville
collar. With the ambient Liouville form held fixed and ECH
classes identified by projection along the Liouville flow,
the extended invariants are continuous in the
Clarke--Hausdorff topology within this class.

Every positive extended spectral invariant is a finite sum
of periods of embedded closed generalized Reeb orbits with
positive integer multiplicities. The value zero corresponds
to the empty sum. The same representation holds for every
finite ECH capacity
(see Corollary~\ref{ECHcapacitiescorrolarry}).

In the Lipschitz setting, the embedded orbits appearing in
these representations may intersect. If generalized Reeb
trajectories are uniquely determined by their initial point,
however, the orbits can be chosen to be pairwise disjoint
(see Remark~\ref{ECHcapacitiesremark}).

For Lipschitz Liouville domains, our extension agrees with
Hutchings's definition of ECH capacities for arbitrary subsets
of symplectic four-manifolds \cite[Definition~4.9]{Hut11}.
\end{remark}

\textbf{AI disclosure.}
The author wrote the initial draft of the manuscript and subsequently
used ChatGPT to refine the wording and help check steps in the proofs. Discussions with ChatGPT
also helped shape the examples in the introduction,
Example~\ref{starshpaeddomainstrictlycontactomorphicwithdifferentReebdynamics},
and the argument for Corollary~\ref{ECHcapacitiescorrolarry}.
The author takes full responsibility for the content of the manuscript.

\textbf{Acknowledgements.}
We thank Alberto Abbondandolo, Leonid Polterovich,
Yaron Ostrover, and Filip Bro\'ci\'c for their comments
on an earlier version of this paper. The author was partially
supported by ISF--NSFC grant~3231/23 and by the Israel
Science Foundation (grant No.~769/26).

\section{Preliminaries}\label{sectionpreliminaries}

We recall the notions from nonsmooth analysis used throughout
the paper and formulate them on smooth manifolds.

\subsection*{Cones of epi-Lipschitz domains}

Let $U\subset\mathbb{R}^{m-1}$ be open and let
$f:U\to\mathbb{R}$ be a function. Its graph and epigraph are
\[
    \Gamma(f)
    =\{(x,t)\in U\times\mathbb{R}\mid t=f(x)\}
    \qquad\text{and}\qquad
    \operatorname{epi}(f)
    =\{(x,t)\in U\times\mathbb{R}\mid t\geq f(x)\},
\]
respectively.

We study sets locally represented by graphs and epigraphs of
Lipschitz functions. Let $M$ be a smooth $m$-dimensional manifold.

\begin{itemize}
    \item A subset $\Sigma\subset M$ is a \emph{Lipschitz hypersurface}
    if, in local coordinates near each point of $\Sigma$, it is
    locally the graph of a Lipschitz function, up to a Euclidean
    isometry.

    \item A closed subset $\Omega\subset M$ is an
    \emph{epi-Lipschitz domain} if, in local coordinates near
    each point of $\Omega$, it is locally the epigraph of a
    Lipschitz function, up to a Euclidean isometry.
\end{itemize}

Every Lipschitz hypersurface is locally the boundary of an
epi-Lipschitz domain. This need not hold globally, since the boundary
of an epi-Lipschitz domain must be coorientable.

Let $\Omega\subset\mathbb{R}^{m}$ be an epi-Lipschitz domain.
The \emph{Clarke tangent cone} to $\Omega$ at $x\in\partial\Omega$
is defined by
\[
v\in T_\Omega^C(x)
\quad\Longleftrightarrow\quad
\begin{gathered}
    \text{for every sequence }x_k\in\Omega\text{ with }x_k\to x
    \text{ and every sequence }t_k\downarrow 0,\\
    \text{there exists a sequence }v_k\to v
    \text{ such that }x_k+t_kv_k\in\Omega.
\end{gathered}
\]
The \emph{Clarke normal cone} is its polar:
\[
    N_\Omega^C(x)
    :=\bigl(T_\Omega^C(x)\bigr)^\circ
    =\left\{
        n\in\mathbb{R}^{m}
        \;\middle|\;
        \langle n,v\rangle\leq 0
        \quad\forall v\in T_\Omega^C(x)
    \right\}.
\]

\begin{figure}[H]
\centering
\begin{tikzpicture}[scale=1.4]

\coordinate (O) at (0,0);
\coordinate (A) at (1.8,0);
\coordinate (B) at (0.9,0.35);
\coordinate (C) at (1.35,1.05);
\coordinate (D) at (0.55,0.85);
\coordinate (E) at (0.35,1.75);
\coordinate (F) at (-0.35,0.9);
\coordinate (G) at (-1.35,1.15);
\coordinate (H) at (-0.9,0.25);
\coordinate (I) at (-1.65,-0.15);
\coordinate (J) at (-0.8,-0.55);
\coordinate (K) at (-0.85,-1.45);
\coordinate (L) at (0,-0.8);
\coordinate (M) at (0.75,-1.45);
\coordinate (N) at (0.65,-0.55);

\filldraw[thick,fill=gray!15]
    (A) -- (B) -- (C) -- (D) -- (E) -- (F) --
    (G) -- (H) -- (I) -- (J) -- (K) -- (L) --
    (M) -- (N) -- cycle;

\fill (O) circle (1.2pt);
\node at (0,-0.35) {$\Omega$};

\coordinate (x) at (E);

\pgfmathsetmacro{\normalRight}{atan2(0.2,0.9)}
\pgfmathsetmacro{\normalLeft}{atan2(0.7,-0.85)}
\pgfmathsetmacro{\tangentLeft}{\normalLeft+90}
\pgfmathsetmacro{\tangentRight}{\normalRight+270}

\fill[blue!25]
    (x)
    -- ++(\normalRight:0.8)
    arc[start angle=\normalRight,
        end angle=\normalLeft,
        radius=0.8]
    -- cycle;

\foreach \angle in {\normalRight,\normalLeft} {
    \draw[blue,very thick]
        (x) -- ++(\angle:0.3);
    \draw[blue,very thick,dotted]
        (x) ++(\angle:0.3) -- ++(\angle:0.5);
}

\node[blue,font=\footnotesize]
    at (0.55,2.3) {$N_\Omega^C(x)$};

\fill[teal!20]
    (x)
    -- ++(\tangentLeft:0.8)
    arc[start angle=\tangentLeft,
        end angle=\tangentRight,
        radius=0.8]
    -- cycle;

\foreach \angle in {\tangentLeft,\tangentRight} {
    \draw[teal,very thick]
        (x) -- ++(\angle:0.3);
    \draw[teal,very thick,dotted]
        (x) ++(\angle:0.3) -- ++(\angle:0.5);
}

\node[teal,font=\footnotesize]
    at (0.113,0.9) {$T_\Omega^C(x)$};

\fill (x) circle (1.2pt);
\node[above left,font=\footnotesize] at (x) {$x$};

\end{tikzpicture}
\caption{Clarke tangent and normal cones at a boundary point
of an epi-Lipschitz domain.}
\label{fig:normalcones}
\end{figure}
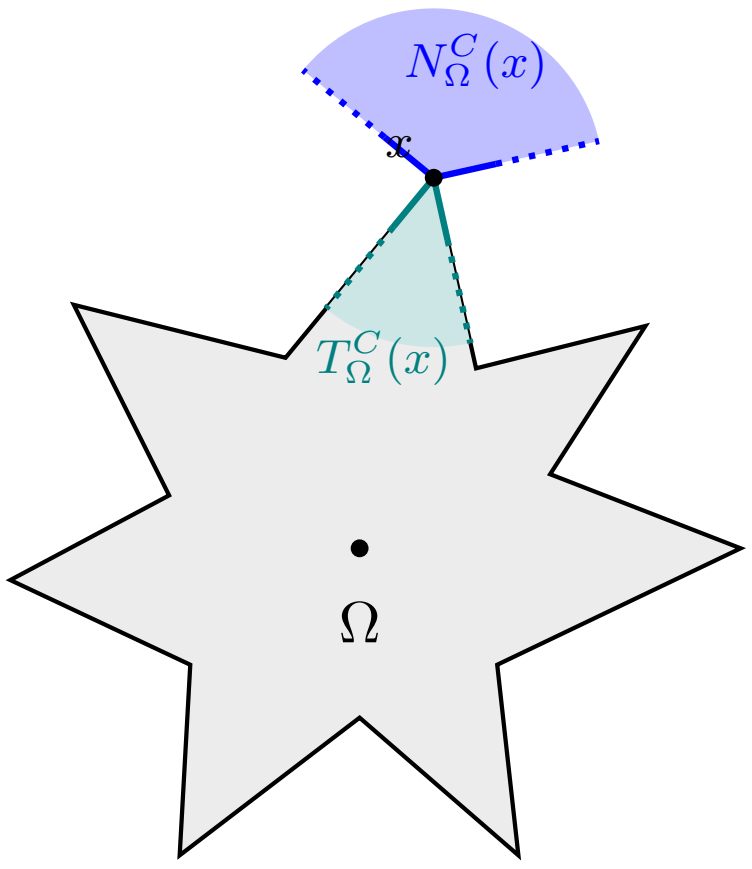

These cones are illustrated in Figure~\ref{fig:normalcones}.
For details on Clarke cones, see \cite{Cla83}.

For an epi-Lipschitz domain $\Omega\subset M$, choose a smooth chart
$\varphi:U\to\varphi(U)\subset\mathbb{R}^{m}$ around
$x\in\partial\Omega$. We define the \emph{Clarke tangent cone} by
\[
    T_\Omega^C(x)
    :=(d\varphi_x)^{-1}
    \left(
        T_{\varphi(\Omega\cap U)}^C(\varphi(x))
    \right)
    \subset T_xM,
\]
and the \emph{Clarke conormal cone} by
\[
    N_\Omega^C(x)
    :=\left\{
        n\in T_x^*M
        \;\middle|\;
        \langle n,v\rangle\leq 0
        \quad\forall v\in T_\Omega^C(x)
    \right\},
\]
where $\langle n,v\rangle:=n(v)$ is the natural pairing.
Since Clarke tangent cones are preserved by $C^1$ diffeomorphisms,
these definitions are independent of the chart.

Let $V$ be a smooth vector field defined near $\partial\Omega$.
We call $V$ \emph{positively transverse} to $\partial\Omega$
at $x\in\partial\Omega$ if
\[
    \langle n,V(x)\rangle>0
    \qquad
    \forall n\in N_\Omega^C(x)\setminus\{0\},
\]
and \emph{negatively transverse} if
\[
    \langle n,V(x)\rangle<0
    \qquad
    \forall n\in N_\Omega^C(x)\setminus\{0\}.
\]
We call $V$ positively or negatively transverse to $\partial\Omega$
if the corresponding condition holds everywhere on $\partial\Omega$.

\begin{definition}\label{definitiontransversallity}
A smooth vector field $V$ defined near a Lipschitz hypersurface
$\Sigma\subset M$ is \emph{transverse} to $\Sigma$ at $x\in\Sigma$
if it is positively or negatively transverse to $\partial\Omega$
at $x$, where $\Omega$ is an epi-Lipschitz domain with
$\Sigma=\partial\Omega$ locally near $x$.
We call $V$ \emph{transverse} to $\Sigma$ if it is transverse
at every point of $\Sigma$.
\end{definition}

\subsection*{Clarke generalized derivatives and gradients}

Let $I\subseteq\mathbb{R}$ be an interval and
$\gamma:I\to\mathbb{R}^{m}$ a locally Lipschitz curve.
Write $\mathcal{D}_\gamma$ for its set of differentiability points.
The \emph{Clarke generalized derivative} of $\gamma$ at $t\in I$
is
\[
    \partial\gamma(t)
    \defeq
    \operatorname{conv}
    \left\{
        v\in\mathbb{R}^{m}
        \;\middle|\;
        \begin{gathered}
            v=\lim_{k\to\infty}\dot\gamma(t_k),\\
            t_k\in\mathcal{D}_\gamma,\qquad t_k\to t
        \end{gathered}
    \right\}.
\]

\begin{definition}\label{definitionClarkegeneralizedderivative}
For a locally Lipschitz curve $\gamma:I\to M$, we define
\[
    \partial\gamma(t)
    \defeq
    (d\varphi_{\gamma(t)})^{-1}
    \bigl(\partial(\varphi\circ\gamma)(t)\bigr)
    \subset T_{\gamma(t)}M,
\]
where $\varphi$ is a smooth chart around $\gamma(t)$ and
$\varphi\circ\gamma$ is restricted to a sufficiently small
interval around $t$.
\end{definition}

The chain rule for $C^1$ coordinate changes makes this
definition independent of the chart.

Let $U\subset\mathbb{R}^m$ be open and let $f:U\to\mathbb{R}$
be locally Lipschitz. Denote its set of differentiability points
by $\mathcal{D}_f$. The \emph{Clarke generalized differential}
of $f$ at $x\in U$ is
\[
    \partial f(x)
    :=
    \operatorname{conv}
    \left\{
        \xi\in(\mathbb{R}^m)^*
        \;\middle|\;
        \begin{gathered}
            \xi=\lim_{k\to\infty}df(x_k),\\
            x_k\in\mathcal{D}_f,\qquad x_k\to x
        \end{gathered}
    \right\}.
\]

\begin{figure}[H]
\hspace{0.7cm}
\begin{tikzpicture}[scale=1.4]

\coordinate (O) at (0,0);

\coordinate (A) at (1.8,0);
\coordinate (B) at (0.9,0.35);
\coordinate (C) at (1.35,1.05);
\coordinate (D) at (0.55,0.85);
\coordinate (E) at (0.35,1.75);
\coordinate (F) at (-0.35,0.9);
\coordinate (G) at (-1.35,1.15);
\coordinate (H) at (-0.9,0.25);
\coordinate (I) at (-1.65,-0.15);
\coordinate (J) at (-0.8,-0.55);
\coordinate (K) at (-0.85,-1.45);
\coordinate (L) at (0,-0.8);
\coordinate (M) at (0.75,-1.45);
\coordinate (N) at (0.65,-0.55);

\filldraw[thick,fill=gray!15]
    (A) -- (B) -- (C) -- (D) -- (E) -- (F) --
    (G) -- (H) -- (I) -- (J) -- (K) -- (L) --
    (M) -- (N) -- cycle;

\fill (O) circle (1.2pt);

\coordinate (x) at (E);

\coordinate (P1) at (0.505,1.052);
\coordinate (P2) at (0.460,1.255);
\coordinate (P3) at (0.415,1.458);

\coordinate (Q1) at (0.103,1.450);
\coordinate (Q2) at (-0.065,1.250);
\coordinate (Q3) at (-0.232,1.050);

\draw[red,thick,->]
    (P1) -- ++(15.4:0.22);
\draw[red,thick,->]
    (P2) -- ++(15.4:0.22);
\draw[red,thick,->]
    (P3) -- ++(15.4:0.22);

\draw[red,thick,->]
    (Q1) -- ++(140.5:0.22);
\draw[red,thick,->]
    (Q2) -- ++(140.5:0.22);
\draw[red,thick,->]
    (Q3) -- ++(140.5:0.22);

\draw[green!60!black,very thick,->]
    (x) -- ++(15.4:0.30);
\draw[green!60!black,very thick,->]
    (x) -- ++(140.5:0.30);

\draw[blue,very thick]
    (0.640,1.830) -- (0.119,1.943);

\node[blue,font=\footnotesize]
    at (0.5,2.1) {$\partial H_W(x)$};

\end{tikzpicture}
\caption{Generalized gradient of the $2$-homogeneous Hamiltonian
$H_W$. The star-shaped polytope shown is a sublevel set of $H_W$.}
\label{fig:generalizedgradient}
\end{figure}
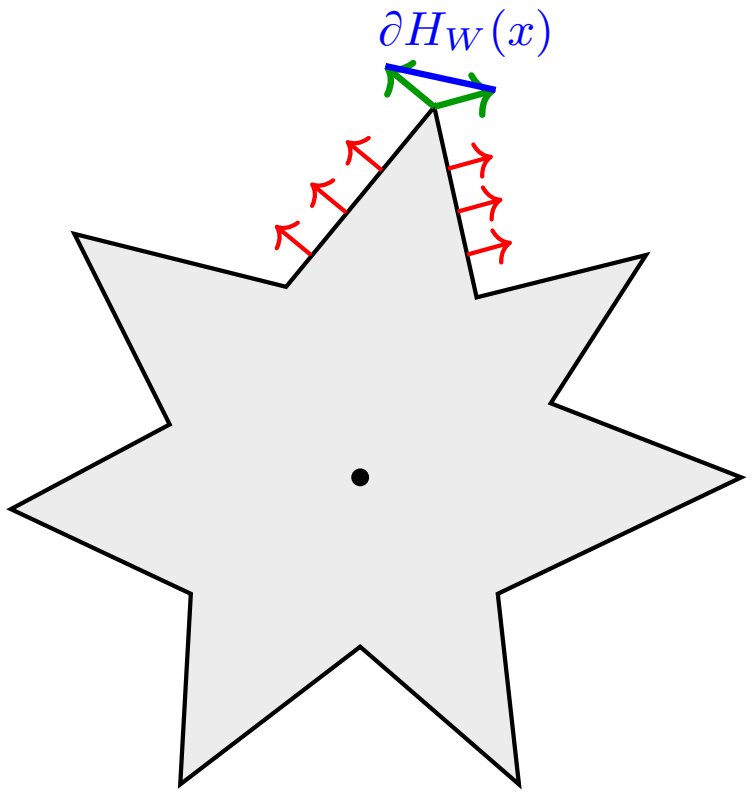

In Euclidean space, we identify covectors with vectors using
the standard inner product and refer to $\partial f$
as the \emph{Clarke generalized gradient} ( see
Figure~\ref{fig:generalizedgradient} for an illustration).

\begin{definition}\label{definitionClarkegeneralizeddifferential}
For a locally Lipschitz function $f:M\to\mathbb{R}$ on a
smooth manifold, we define its Clarke generalized differential by
\[
    \partial f(x)
    :=
    (d\varphi_x)^*
    \left(
        \partial(f\circ\varphi^{-1})(\varphi(x))
    \right)
    \subset T_x^*M,
\]
where $\varphi$ is a smooth chart around $x$.
\end{definition}

The chain rule for $C^1$ coordinate changes makes this
definition independent of the chart.
The set $\partial f(x)$ is nonempty, compact, and convex.
If $f$ is $C^1$ near $x$, then $\partial f(x)=\{df(x)\}$.

Let $(M,\omega)$ be a smooth symplectic manifold.
Following \cite{Cla79b, Cla81}, we define the generalized
Hamiltonian field of a locally Lipschitz Hamiltonian
$H:M\to\mathbb{R}$ by
\[
    X_H(x)
    :=\{v\in T_xM\mid -\iota_v\omega_x\in\partial H(x)\}.
\]

Let $\varphi:U\to V\subset\mathbb{R}^{2n}$ be a Darboux chart
with coordinates $(q,p)$ in which
\[
    \omega=\sum_{j=1}^n dq_j\wedge dp_j.
\]
Writing $h=H\circ\varphi^{-1}$, we have
\[
    d\varphi_x\bigl(X_H(x)\bigr)
    =J_0\partial h(\varphi(x)),
    \qquad
    J_0=
    \begin{pmatrix}
        0&-I\\
        I&0
    \end{pmatrix}.
\]
Thus, for $z=\varphi\circ\gamma=(q,p)$, the generalized
Hamiltonian equation becomes
\[
    \dot z(t)\in J_0\partial h(z(t))
    \qquad\text{for almost every }t.
\]
Equivalently,
\[
    \begin{pmatrix}
        \dot p(t)\\
        -\dot q(t)
    \end{pmatrix}
    \in\partial h(q(t),p(t))
    \qquad\text{for almost every }t.
\]
These signs follow from our convention
$-\iota_v\omega\in\partial H$.

\subsection*{Clarke regularity}

\begin{definition}\label{definitionBouligandcontingentcone}
Let $S\subset M$ be a locally closed set, and let $x\in S$.
The \emph{Bouligand contingent cone} of $S$ at $x$ is
\[
T^B_S(x)
\defeq
\left\{
v\in T_xM
\ \middle|\
\begin{array}{l}
\exists\,t_k\downarrow 0,\quad
x_k\in S,\quad x_k\to x,\\[1mm]
\displaystyle
\frac{\psi(x_k)-\psi(x)}{t_k}
\longrightarrow d\psi_x(v)
\end{array}
\right\},
\]
where $\psi$ is a smooth local chart around $x$.
This definition is independent of the choice of chart.
\end{definition}

For a domain $\Omega\subset M$ and $x\in\partial\Omega$,
we use the convention
\[
    T^B_\Omega(x)\defeq T^B_{\overline{\Omega}}(x).
\]
An epi-Lipschitz domain $\Omega\subset M$ is
\emph{Clarke regular at $x\in\partial\Omega$} if
\[
    T^C_\Omega(x)=T^B_\Omega(x).
\]
We call $\Omega$ \emph{Clarke regular} if it is Clarke regular
at every boundary point.

\begin{definition}\label{definitionClarkeregurlarity}
A Lipschitz hypersurface $\Sigma\subset M$ is
\emph{Clarke regular at $x\in\Sigma$} if there exist
a neighborhood $V$ of $x$ and an epi-Lipschitz domain
$\Omega\subset V$ such that
$\Sigma\cap V=\partial_V\Omega$ and $\Omega$ is Clarke
regular at $x$. Here $\partial_V$ denotes the boundary
relative to $V$.
We call $\Sigma$ \emph{Clarke regular} if it is Clarke regular
at every point.
\end{definition}

\subsection*{Capacities on Lipschitz Liouville domains}

Following \cite{GH18}, a \emph{generalized Liouville embedding}
between smooth Liouville domains
\[
\varphi:(W,\lambda)\hookrightarrow(W',\lambda')
\]
is a symplectic embedding satisfying
\[
\bigl[(\varphi^*\lambda'-\lambda)|_{\partial W}\bigr]
=0
\quad\text{in }H^1(\partial W;\mathbb{R}).
\]

This notion extends naturally to Lipschitz Liouville domains.
To formulate the boundary exactness condition, we use
Lipschitz de Rham cohomology.

Let $N$ be a Lipschitz manifold. Denote by
$\Omega_{\mathrm{flat}}^k(N)$ the space of differential
$k$-forms whose coefficients and distributional exterior
derivatives are locally essentially bounded in Lipschitz
charts.

\begin{definition}\label{defLipshitzdeRhamcohomology}
The \emph{Lipschitz de Rham cohomology} of $N$ is
\[
H^k_{\mathrm{Lip,dR}}(N)
:=
\frac{\ker(d:\Omega_{\mathrm{flat}}^k(N)
\to\Omega_{\mathrm{flat}}^{k+1}(N))}
{d\Omega_{\mathrm{flat}}^{k-1}(N)}.
\]
\end{definition}

In particular, a closed flat $1$-form $\alpha$ represents
the zero class if and only if $\alpha=df$ for a locally
Lipschitz function $f:N\to\mathbb{R}$. For more on Lipschitz de Rham cohomology, see \cite{Tel83}.

\begin{definition}\label{defgeneralizedLiouvilleembeding}
A \emph{generalized Liouville embedding}
between Lipschitz Liouville domains $(\Omega,\lambda)$
and $(\Omega',\lambda')$ is a Lipschitz embedding
\[
\varphi:\Omega\hookrightarrow\Omega'
\]
whose restriction
\[
\varphi|_{\operatorname{int}\Omega}:
(\operatorname{int}\Omega,d\lambda)
\hookrightarrow
(\operatorname{int}\Omega',d\lambda')
\]
is a smooth symplectic embedding and which satisfies
\[
\bigl[
(\varphi|_{\partial\Omega})^*\lambda'
-\lambda|_{\partial\Omega}
\bigr]
=0
\quad\text{in }
H^1_{\mathrm{Lip,dR}}(\partial\Omega).
\]
\end{definition}

Since $\Omega$ and $\Omega'$ are compact, the Lipschitz
condition on $\varphi$ is independent of the choice of
auxiliary smooth Riemannian metrics on the ambient manifolds.

We now define capacities on Lipschitz Liouville domains
using these embeddings. Let $\mathcal{L}_{2n}$ denote
the class of $2n$-dimensional Lipschitz Liouville domains.

\begin{definition}\label{defcapacitiesLiouvilledomains}
A \emph{capacity on Lipschitz Liouville domains} is a map
\[
c:\mathcal{L}_{2n}\longrightarrow[0,+\infty]
\]
satisfying the following properties:
\begin{enumerate}
    \item \textbf{Monotonicity.}
    If there exists a generalized Liouville embedding
    \[
    (W,\lambda)\hookrightarrow(W',\lambda'),
    \]
    then
    \[
    c(W,\lambda)\leq c(W',\lambda').
    \]

    \item \textbf{Conformality.}
    For every $a>0$,
    \[
    c(W,a\lambda)=a\,c(W,\lambda).
    \]

    \item \textbf{Nontriviality.}
    \[
    0<c(B(1),\lambda_0)
    \leq c(Z(1),\lambda_0)<+\infty.
    \]
\end{enumerate}
\end{definition}

Here $B(1)$ is the closed unit ball and $Z(1)$ is the standard
open unit cylinder. Since $Z(1)$ is noncompact,
$c(Z(1),\lambda_0)$ denotes the supremum of $c(W,\lambda_0)$
over all smooth compact Liouville subdomains $W\subset Z(1)$.

\section{On the local existence of generalized characteristics and Reeb orbits }

In this section, we prove Propositions
\ref{mainexistanceofcharacteristics} and
\ref{existanceofReebdynamicsmain}. We also give a Hamiltonian
description of the generalized Reeb vector field in the
star-shaped setting (Lemma~\ref{lemmareebvectorfieldstarshaped})
and construct a strict bi-Lipschitz contactomorphism that
does not preserve Reeb dynamics
(Example~\ref{starshpaeddomainstrictlycontactomorphicwithdifferentReebdynamics}).

\begin{lemma}\label{characterisationofgeneralisedcharacteristicslocally}
Let $\Omega\subset(M,\omega)$ be an epi-Lipschitz domain with
nonempty boundary $\Sigma=\partial\Omega$, and let $g$ be
an auxiliary Riemannian metric on $M$. Let $I\subseteq\mathbb{R}$
be a connected interval, and let $\gamma:I\to\Sigma$ be an
absolutely continuous curve. Then $\gamma$ is a parametrized
generalized characteristic if and only if one of the inclusions
\[
\dot{\gamma}(t)\in\mathcal{C}_\Omega^+(\gamma(t)),
\qquad\text{for a.e. }t\in I,
\]
or
\[
\dot{\gamma}(t)\in\mathcal{C}_\Omega^-(\gamma(t)),
\qquad\text{for a.e. }t\in I,
\]
holds and, for every compact interval $I'\subset I$, there
exist constants $0<a_{I'}\leq b_{I'}<+\infty$ such that
\[
a_{I'}\leq
\|\dot{\gamma}(t)\|_{g}
\leq b_{I'},
\qquad\text{for a.e. }t\in I'.
\]
This condition is independent of the choice of $g$.
\end{lemma}

\begin{proof}
We interpret the Clarke generalized derivative of $\gamma$
in local coordinates. More precisely, if
$\varphi:U\to\mathbb{R}^{2n}$ is a smooth chart around
$\gamma(t)$, then
\[
\partial\gamma(t)
=
D\varphi(\gamma(t))^{-1}
\partial(\varphi\circ\gamma)(t)
\subset T_{\gamma(t)}M.
\]
The chain rule for smooth changes of coordinates shows that
this definition is independent of the chart.

Suppose first that $\gamma$ is a parametrized generalized
characteristic. Thus, $\gamma$ is locally Lipschitz and
\[
\partial\gamma(t)\subseteq
\mathcal{C}_\Sigma(\gamma(t))\setminus\{0\},
\qquad t\in I.
\]
Since $\partial\gamma(t)$ is convex and
\[
\mathcal{C}_\Sigma(\gamma(t))
=
\mathcal{C}_\Omega^+(\gamma(t))
\cup
\mathcal{C}_\Omega^-(\gamma(t)),
\]
where the two cones are opposite, convex, and intersect
only at zero, for each $t\in I$ either
\[
\partial\gamma(t)\subseteq
\mathcal{C}_\Omega^+(\gamma(t))\setminus\{0\}
\]
or
\[
\partial\gamma(t)\subseteq
\mathcal{C}_\Omega^-(\gamma(t))\setminus\{0\}.
\]

We show that these conditions are open in $I$. Suppose that
\[
\partial\gamma(t_0)\subseteq
\mathcal{C}_\Omega^+(\gamma(t_0))\setminus\{0\}
\]
for some $t_0\in I$. If the same inclusion did not hold
throughout a neighborhood of $t_0$, there would exist
$t_k\to t_0$ and
\[
\eta_k\in\partial\gamma(t_k)
\subseteq\mathcal{C}_\Omega^-(\gamma(t_k)).
\]
Work in a local trivialization of $TM$ near $\gamma(t_0)$.
Local Lipschitz continuity of $\gamma$ implies that
$(\eta_k)$ is bounded. After passing to a subsequence,
we may therefore assume that $\eta_k\to\eta$.
Upper semicontinuity of $\partial\gamma$ and outer
semicontinuity of $\mathcal{C}_\Omega^-$ give
\[
\eta\in\partial\gamma(t_0)
\cap\mathcal{C}_\Omega^-(\gamma(t_0)).
\]
Our assumption then implies
\[
\eta\in
\mathcal{C}_\Omega^+(\gamma(t_0))
\cap
\mathcal{C}_\Omega^-(\gamma(t_0))
=\{0\},
\]
contradicting $0\notin\partial\gamma(t_0)$.
Thus the positive-cone condition is open. The same argument
applies to the negative-cone condition.

Since $I$ is connected, one of these two conditions holds
throughout $I$. At every point of differentiability,
$\dot\gamma(t)\in\partial\gamma(t)$, so the corresponding
inclusion for $\dot\gamma$ holds almost everywhere.

Local Lipschitz continuity gives a uniform upper bound
for $\|\dot\gamma(t)\|_{g}$ on every compact interval
$I'\subset I$. Moreover, upper semicontinuity of
$\partial\gamma$, compactness of its values, and
$0\notin\partial\gamma(t)$ imply that its elements have
norm uniformly bounded away from zero near each $t$.
A finite covering argument gives the required positive
lower bound on every compact interval.

Conversely, assume that
\[
\dot\gamma(t)\in\mathcal{C}_\Omega^+(\gamma(t)),
\qquad\text{for a.e. }t\in I,
\]
and that the stated bounds hold. Absolute continuity and
the local upper bound on the speed imply that $\gamma$
is locally Lipschitz.

Fix $t\in I$. Choose a compact interval $I'\subset I$
containing a relative neighborhood of $t$ such that
$\gamma(I')$ lies in a coordinate chart
$\varphi:U\to\mathbb{R}^{2n}$. Set
\[
z=\varphi\circ\gamma.
\]
Since $\gamma(I')$ is compact, the Riemannian norm and
the coordinate norm are uniformly equivalent there.
Consequently, there exist constants $\alpha,B>0$ and
a set $S\subseteq I'$ of full measure such that $z$ is
differentiable on $S$ and
\[
\dot z(s)\in
D\varphi(\gamma(s))\mathcal{C}_\Omega^+(\gamma(s)),
\qquad
\alpha\leq|\dot z(s)|\leq B,
\qquad s\in S.
\]

Consider the set
\[
K_t\defeq
\left\{
w\in\mathbb{R}^{2n}\ \middle|\
w=\lim_{k\to\infty}\dot z(t_k),
\quad t_k\in S,\quad t_k\to t
\right\}.
\]
By the bounds above and outer semicontinuity of the
characteristic cone, $K_t$ is a nonempty compact subset of
\[
D\varphi(\gamma(t))
\mathcal{C}_\Omega^+(\gamma(t))
\setminus\{0\}.
\]
The cone
$D\varphi(\gamma(t))\mathcal{C}_\Omega^+(\gamma(t))$
is convex and pointed. Hence $\operatorname{conv}K_t$
is contained in this cone and does not contain zero.

Since the Clarke generalized derivative can be computed
after excluding any set of measure zero,
\[
\partial z(t)=\operatorname{conv}K_t.
\]
It follows that
\[
\partial\gamma(t)
=
D\varphi(\gamma(t))^{-1}\partial z(t)
\subseteq
\mathcal{C}_\Omega^+(\gamma(t))\setminus\{0\}.
\]
Since $t$ was arbitrary, $\gamma$ is a parametrized
generalized characteristic. The negative-cone case
is analogous.

Finally, any two Riemannian metrics are uniformly
equivalent on the compact set $\gamma(I')$. Thus the
bounds in the statement are independent of the choice
of metric.
\end{proof}

\begin{lemma}\label{existanceofliouvilevectorfieldnearpoinepilipshitz}
Let $\Sigma\subset(M,\omega)$ be a Lipschitz hypersurface.
Then, for every $x\in\Sigma$, there exists a locally
defined Liouville vector field that is transverse
to $\Sigma$ at $x$.
\end{lemma}

\begin{proof}
Fix $p\in\Sigma$ and choose an epi-Lipschitz domain $\Omega$
in a neighborhood of $p$ whose boundary agrees with $\Sigma$
near $p$. Choose a sufficiently small Darboux chart
$\varphi:U\to\widetilde U$ around $p$. Set
$\widetilde\Omega=\varphi(\Omega\cap U)$ and $x=\varphi(p)$.
It suffices to construct the vector field in this chart.

Since $N^C_{\widetilde\Omega}(x)$ is a nontrivial, closed,
convex, pointed cone, we can choose
$n\in N^C_{\widetilde\Omega}(x)\cap S^{2n-1}$ such that
\begin{equation}\label{positivetransversalitychoiceofelement}
    \langle n,n'\rangle>0,
    \qquad
    n'\in N^C_{\widetilde\Omega}(x)\setminus\{0\}.
\end{equation}
Let $y=\lambda n$ for some $\lambda>0$ and consider the
translation
\[
    \Phi(z)=z-(y-x),
\]
which maps $y$ to $x$. Since $\Phi$ is symplectic,
\[
    Y=\Phi_*Y_0,
    \qquad Y_0(z)=\frac12 z,
\]
is a Liouville vector field on $\widetilde U$. Moreover,
\[
    Y(x)=Y_0(\Phi^{-1}(x))
    =Y_0(y)=\frac{\lambda}{2}n.
\]
By \eqref{positivetransversalitychoiceofelement}, $Y$ is
positively transverse to $\partial\widetilde\Omega$ at $x$.
Pulling $Y$ back by $\varphi$ proves the claim.
\end{proof}

\begin{lemma}\label{boundaryofepilipshitzReebeqationlocal}
Let $\Omega\subset(M,\omega)$ be an epi-Lipschitz domain,
and let $x\in\Sigma=\partial\Omega$. Assume that $\lambda$
is a Liouville form defined on a neighborhood $U$ of $x$,
with corresponding Liouville vector field $Y$. Define
\[
    R(y)\defeq
    \mathcal{C}_\Sigma(y)\cap
    \{v\in T_yM\mid \lambda(y)[v]=1\},
    \qquad y\in\Sigma\cap U.
\]
Then the following statements hold:
\begin{enumerate}
    \item There exists a linear isomorphism
    \[
        A:T_xM\to T_x^*M
    \]
    such that
    \[
        A(\mathcal{C}_\Omega^+(x))=N_\Omega^C(x),
        \qquad
        A(\mathcal{C}_\Omega^-(x))=-N_\Omega^C(x).
    \]
    Moreover,
    \[
        \langle Av,v\rangle=0,
        \qquad
        \lambda(x)[v]=\langle Av,Y(x)\rangle,
        \qquad v\in T_xM.
    \]

    \item The set $R(x)$ is nonempty if and only if
    \[
        Y(x)\notin
        T_\Omega^C(x)\cap(-T_\Omega^C(x)).
    \]
    More precisely,
    \[
        R(x)\cap\mathcal{C}_\Omega^+(x)\neq\emptyset
        \iff Y(x)\notin T_\Omega^C(x),
    \]
    and
    \[
        R(x)\cap\mathcal{C}_\Omega^-(x)\neq\emptyset
        \iff Y(x)\notin -T_\Omega^C(x).
    \]

    \item The set $R(x)$ is nonempty and compact if and
    only if $Y$ is transverse to $\partial\Omega$ at $x$.
    Under this assumption, $Y$ is positively transverse
    at $x$ if and only if
    \[
        R(x)\cap\mathcal{C}_\Omega^-(x)=\emptyset,
    \]
    and negatively transverse at $x$ if and only if
    \[
        R(x)\cap\mathcal{C}_\Omega^+(x)=\emptyset.
    \]
\end{enumerate}
\end{lemma}

\begin{proof}
\textbf{Claim (1):}
Define $A(v)=-\omega_x(v,\cdot)$. Nondegeneracy of
$\omega_x$ makes $A$ an isomorphism, and the definitions
give
\[
    v\in\mathcal{C}_\Omega^+(x)
    \iff Av\in N_\Omega^C(x).
\]
The corresponding identity for the negative cone follows
by linearity. Skew-symmetry gives
\[
    \langle Av,v\rangle=0,
    \qquad
    \langle Av,Y(x)\rangle
    =\omega_x(Y(x),v)=\lambda(x)[v].
\]

\medskip
\noindent
\textbf{Claim (2):}
Polar duality and Claim (1) yield
\begin{align*}
    Y(x)\notin T_\Omega^C(x)
    &\iff
    \exists n\in N_\Omega^C(x):
    \langle n,Y(x)\rangle>0\\
    &\iff
    \exists v\in\mathcal{C}_\Omega^+(x):
    \lambda(x)[v]>0\\
    &\iff
    R(x)\cap\mathcal{C}_\Omega^+(x)\neq\emptyset,
\end{align*}
where the last equivalence follows by positive rescaling.
The same argument for the negative cone proves the other
equivalence. Taking their union gives the characterization
of nonemptiness.

\medskip
\noindent
\textbf{Claim (3):}
Assume first that $R(x)$ is nonempty and compact.
By Claim (2), either $Y(x)\notin T_\Omega^C(x)$ or
$Y(x)\notin -T_\Omega^C(x)$. We first consider the case
\[
    Y(x)\notin T_\Omega^C(x)
\]
and show that $Y$ is positively transverse to
$\partial\Omega$ at $x$.

There exists $n\in N_\Omega^C(x)\setminus\{0\}$ such that
\[
    \langle n,Y(x)\rangle>0.
\]
Suppose that there exists
$n'\in N_\Omega^C(x)\setminus\{0\}$ satisfying
\[
    \langle n',Y(x)\rangle\leq 0.
\]
Since $\Omega$ is epi-Lipschitz, its Clarke normal cone
is pointed:
\[
    N_\Omega^C(x)\cap(-N_\Omega^C(x))=\{0\}.
\]
By convexity and pointedness of this cone, there exists
$n''\in N_\Omega^C(x)\setminus\{0\}$ such that
\[
    \langle n'',Y(x)\rangle=0.
\]
Indeed, if $\langle n',Y(x)\rangle=0$, take $n''=n'$.
Otherwise, a suitable convex combination of $n$ and
$n'$ has zero pairing with $Y(x)$, and pointedness
ensures that this convex combination is nonzero.

By Claim (2), we may choose
\[
    v\in R(x)\cap\mathcal{C}_\Omega^+(x).
\]
Claim (1) gives $A^{-1}n''\in\mathcal{C}_\Omega^+(x)$.
Since $\mathcal{C}_\Omega^+(x)$ is a convex cone,
\[
    v+\mu A^{-1}n''\in\mathcal{C}_\Omega^+(x),
    \qquad \mu\geq 0.
\]
Moreover,
\[
    \lambda(x)[v+\mu A^{-1}n'']
    =1+\mu\langle n'',Y(x)\rangle
    =1.
\]
Thus
\[
    v+\mu A^{-1}n''\in R(x),
    \qquad \mu\geq 0.
\]
Since $A^{-1}n''\neq 0$, this contradicts the compactness
of $R(x)$. Consequently,
\[
    \langle n,Y(x)\rangle>0,
    \qquad n\in N_\Omega^C(x)\setminus\{0\},
\]
so $Y$ is positively transverse to $\partial\Omega$
at $x$.

The analogous argument shows that if
$Y(x)\notin -T_\Omega^C(x)$ and $R(x)$ is nonempty
and compact, then $Y$ is negatively transverse to
$\partial\Omega$ at $x$.

Conversely, assume that $Y$ is positively transverse
to $\partial\Omega$ at $x$. Then
\[
    \langle n,Y(x)\rangle>0,
    \qquad n\in N_\Omega^C(x)\setminus\{0\}.
\]
In particular, $Y(x)\notin T_\Omega^C(x)$, so Claim (2)
implies
\[
    R(x)\cap\mathcal{C}_\Omega^+(x)\neq\emptyset.
\]
Choose an inner product on $T_xM$, and denote its norm
by $\|\cdot\|$ and its unit sphere by $S_x$. By Claim (1),
$\lambda(x)$ is strictly positive on
$\mathcal{C}_\Omega^+(x)\setminus\{0\}$. Hence
\[
    \alpha\defeq
    \min\{\lambda(x)[v]\mid
    v\in\mathcal{C}_\Omega^+(x)\cap S_x\}>0,
\]
since $\mathcal{C}_\Omega^+(x)\cap S_x$ is nonempty
and compact. For every
$v\in R(x)\cap\mathcal{C}_\Omega^+(x)$, we therefore have
\[
    1=\lambda(x)[v]
    =\lambda(x)\left[\frac{v}{\|v\|}\right]\|v\|
    \geq\alpha\|v\|,
\]
and consequently
\[
    \|v\|\leq\frac{1}{\alpha}.
\]
Thus $R(x)\cap\mathcal{C}_\Omega^+(x)$ is bounded.

On the other hand, if $v\in\mathcal{C}_\Omega^-(x)$,
then $Av\in -N_\Omega^C(x)$, so
\[
    \lambda(x)[v]=\langle Av,Y(x)\rangle\leq 0.
\]
It follows that
\[
    R(x)\cap\mathcal{C}_\Omega^-(x)=\emptyset
\]
and hence
\[
    R(x)=
    \mathcal{C}_\Omega^+(x)\cap
    \{v\in T_xM\mid\lambda(x)[v]=1\}.
\]
This set is nonempty, closed, and bounded, and therefore
compact.

Similarly, if $Y$ is negatively transverse to
$\partial\Omega$ at $x$, then $R(x)$ is nonempty and
compact, and
\[
    R(x)\cap\mathcal{C}_\Omega^+(x)=\emptyset.
\]
These observations also establish the stated
characterizations of positive and negative transversality.

\end{proof}

\begin{lemma}
Let $\Omega\subset\mathbb{R}^{2n}$ be an epi-Lipschitz
domain with nonempty boundary. Then the cone-valued maps
$\mathcal{C}_\Omega^+$ and $\mathcal{C}_\Omega^-$ are
outer semicontinuous on $\partial\Omega$. In particular,
if $\Sigma\subset\mathbb{R}^{2n}$ is a Lipschitz
hypersurface, then the unoriented characteristic cone
$\mathcal{C}_\Sigma$ is outer semicontinuous.
\end{lemma}

\begin{proof}
Let $x_k\in\partial\Omega$ satisfy
$x_k\to x\in\partial\Omega$, and let
$\eta_k\in\mathcal{C}_\Omega^+(x_k)$ satisfy
$\eta_k\to\eta$. We show that
$\eta\in\mathcal{C}_\Omega^+(x)$.

Fix $v\in T_\Omega^C(x)$. Since $\Omega$ is epi-Lipschitz,
the Clarke tangent cone map is lower semicontinuous,
as follows from \cite[Theorem~2]{Roc79}. Hence
\[
    T_\Omega^C(x)
    \subseteq
    \liminf_{k\to\infty}T_\Omega^C(x_k).
\]
Consequently, there exist $v_k\in T_\Omega^C(x_k)$
such that $v_k\to v$. Since
$\eta_k\in\mathcal{C}_\Omega^+(x_k)$, we have
\[
    \omega_0(\eta_k,v_k)\geq 0.
\]
Passing to the limit yields
\begin{equation}\label{ineqalitycharacteristicconeoutersemicontinuity}
    \omega_0(\eta,v)\geq 0.
\end{equation}
Since $v\in T_\Omega^C(x)$ was arbitrary, it follows
that $\eta\in\mathcal{C}_\Omega^+(x)$. Therefore,
$\mathcal{C}_\Omega^+$ is outer semicontinuous.

The same conclusion holds for
$\mathcal{C}_\Omega^-=-\mathcal{C}_\Omega^+$.
Finally, the assertion for $\mathcal{C}_\Sigma$ follows
from the local identity
\[
    \mathcal{C}_\Sigma
    =\mathcal{C}_\Omega^+\cup\mathcal{C}_\Omega^-,
\]
where $\Omega$ is an epi-Lipschitz domain whose boundary
locally agrees with $\Sigma$, and the fact that a finite
union of outer semicontinuous set-valued maps is outer
semicontinuous.
\end{proof}

\begin{lemma}\label{lemmareebvectorfieldproperties}
Let $\Sigma\subset(M,\omega)$ be a Lipschitz hypersurface.
Assume that $\lambda$ is a Liouville form defined on an
open set $U\subset M$, whose corresponding Liouville
vector field $Y$ is transverse to $\Sigma\cap U$.
Denote by $R$ the induced generalized Reeb vector field.
Then the following statements hold:
\begin{enumerate}
    \item For every $x\in\Sigma\cap U$, the set $R(x)$
    is a nonempty, convex, compact subset of $T_xM$.

    \item The set-valued map
    \[
        R:\Sigma\cap U\rightrightarrows TM
    \]
    is upper semicontinuous. That is, for every
    $x\in\Sigma\cap U$ and every open set $W\subset TM$
    containing $R(x)$, there exists a neighborhood $V$
    of $x$ in $\Sigma\cap U$ such that
    \[
        R(y)\subset W,\qquad y\in V.
    \]
\end{enumerate}
\end{lemma}

\begin{proof}
\textbf{Claim (1):}
Fix $x\in\Sigma\cap U$, and choose a local epi-Lipschitz
domain $\Omega$ whose boundary agrees with $\Sigma$
near $x$. By Claim (3) of
Lemma~\ref{boundaryofepilipshitzReebeqationlocal},
$R(x)$ is nonempty and compact. Moreover, depending
on the sign of the transversality of $Y$, either
\[
    R(x)=\mathcal{C}_\Omega^+(x)\cap
    \{v\in T_xM\mid\lambda(x)[v]=1\}
\]
or
\[
    R(x)=\mathcal{C}_\Omega^-(x)\cap
    \{v\in T_xM\mid\lambda(x)[v]=1\}.
\]
In either case, $R(x)$ is the intersection of two
convex sets and is therefore convex.

\medskip
\noindent
\textbf{Claim (2):}
Fix an auxiliary Riemannian metric $g$ on $M$.
Suppose that $R$ is not upper semicontinuous at some
$x\in\Sigma\cap U$. Then there exist an open set
$W\subset TM$ containing $R(x)$, a sequence
$x_k\to x$ in $\Sigma\cap U$, and vectors
\[
    \zeta_k\in R(x_k)\setminus W.
\]
We work in a local trivialization of $TM$ near $x$.
We first show that the sequence $\|\zeta_k\|_g$ is bounded.
Otherwise, after passing to a subsequence, we may assume that
\[
    \|\zeta_k\|_g\to+\infty,
    \qquad
    \frac{\zeta_k}{\|\zeta_k\|_g}\to\eta\in T_xM,
    \qquad
    \|\eta\|_g=1.
\]
By outer semicontinuity of the characteristic cone,
\[
    \eta\in\mathcal{C}_\Sigma(x).
\]
On the other hand, continuity of $\lambda$ gives
\[
    \lambda(x)[\eta]
    =
    \lim_{k\to\infty}
    \lambda(x_k)\left[
        \frac{\zeta_k}{\|\zeta_k\|_g}
    \right]
    =
    \lim_{k\to\infty}\frac{1}{\|\zeta_k\|_g}
    =0.
\]
This contradicts transversality, which implies that
$\lambda(x)$ does not vanish on
$\mathcal{C}_\Sigma(x)\setminus\{0\}$.

Thus, after passing to a subsequence, we may assume
that $\zeta_k\to\zeta\in T_xM$. Outer semicontinuity
of the characteristic cone yields
\[
    \zeta\in\mathcal{C}_\Sigma(x),
\]
while continuity of $\lambda$ gives
\[
    \lambda(x)[\zeta]
    =
    \lim_{k\to\infty}\lambda(x_k)[\zeta_k]
    =1.
\]
Hence $\zeta\in R(x)\subset W$. Since $W$ is open,
this contradicts $\zeta_k\notin W$.
\end{proof}

Recall the definition of the Bouligand contingent cone
from Definition~\ref{definitionBouligandcontingentcone}.

\begin{proposition}\label{localexistanceofReebsolution}
Let $\Omega\subset(M,\omega)$ be an epi-Lipschitz domain
with boundary $\Sigma=\partial\Omega$. Assume that
$\lambda$ is a Liouville form defined on an open
neighborhood $U$ of $\Sigma$, whose corresponding
Liouville vector field $Y$ is transverse to $\Sigma$.
Denote by $R$ the induced generalized Reeb vector field.
Then the following statements hold:
\begin{enumerate}
    \item For every $x\in\Sigma$,
    \[
        R(x)\cap T_\Omega^C(x)\neq\emptyset,
        \qquad
        R(x)\cap(-T_\Omega^C(x))\neq\emptyset.
    \]

    \item For every $x\in\Sigma$,
    \[
        R(x)\cap T_\Sigma^B(x)\neq\emptyset,
        \qquad
        (-R(x))\cap T_\Sigma^B(x)\neq\emptyset.
    \]

    \item For every $x\in\Sigma$, there exist $\delta>0$
    and an absolutely continuous curve
    \[
        \gamma:(-\delta,\delta)\to\Sigma,
        \qquad \gamma(0)=x,
    \]
    such that
    \[
        \dot\gamma(t)\in R(\gamma(t))
        \qquad\text{for a.e. }t\in(-\delta,\delta).
    \]
\end{enumerate}
\end{proposition}

\begin{proof}
\textbf{Claim (1):}
Fix $x\in\Sigma$, and assume first that $Y$ is positively
transverse to $\partial\Omega$ at $x$. Let
\[
    A:T_xM\to T_x^*M,
    \qquad A(v)=-\omega_x(v,\cdot),
\]
be the linear isomorphism from
Lemma~\ref{boundaryofepilipshitzReebeqationlocal}, and define
\[
    K(x)\defeq
    \{n\in N_\Omega^C(x)\mid\langle n,Y(x)\rangle=1\}.
\]
Positive transversality implies that $K(x)$ is nonempty,
convex, and compact, and that every nonzero element of
$N_\Omega^C(x)$ is a positive multiple of an element
of $K(x)$. Moreover,
\[
    R(x)=A^{-1}(K(x)).
\]
Thus, for every $n\in K(x)$, the vector $A^{-1}n$
belongs to $R(x)$ and satisfies
\[
    \langle n,A^{-1}n\rangle=0.
\]

For the bilinear pairing
\[
    K(x)\times R(x)\to\mathbb{R},
    \qquad (n,\eta)\mapsto\langle n,\eta\rangle,
\]
the minimax theorem gives
\[
    \min_{\eta\in R(x)}
    \max_{n\in K(x)}\langle n,\eta\rangle
    =
    \max_{n\in K(x)}
    \min_{\eta\in R(x)}\langle n,\eta\rangle
    \leq 0,
\]
where the last inequality follows by testing the inner
minimum at $\eta=A^{-1}n$.
Choose a minimizer $\eta_-\in R(x)$ on the left-hand side.
Then
\[
    \langle n,\eta_-\rangle\leq 0,
    \qquad n\in K(x).
\]
By positive homogeneity, this inequality holds for every
$n\in N_\Omega^C(x)$. Polar duality therefore gives
\[
    \eta_-\in R(x)\cap T_\Omega^C(x).
\]

Similarly,
\[
    \max_{\eta\in R(x)}
    \min_{n\in K(x)}\langle n,\eta\rangle
    =
    \min_{n\in K(x)}
    \max_{\eta\in R(x)}\langle n,\eta\rangle
    \geq 0,
\]
where we again test at $\eta=A^{-1}n$.
Choosing a maximizer $\eta_+\in R(x)$ yields
\[
    \langle n,\eta_+\rangle\geq 0,
    \qquad n\in N_\Omega^C(x),
\]
and hence
\[
    \eta_+\in R(x)\cap(-T_\Omega^C(x)).
\]

The case in which $Y$ is negatively transverse is analogous.
The preceding pointwise argument uses only the identity
$\lambda(x)[v]=\langle Av,Y(x)\rangle$ and the sign of
transversality. It therefore also applies after replacing
$(\lambda(x),Y(x))$ by $(-\lambda(x),-Y(x))$. This replacement
changes $R(x)$ to $-R(x)$, and negation interchanges the two
asserted intersections.

\medskip
\noindent
\textbf{Claim (2):}
Fix $x\in\Sigma$, and choose
\[
    \eta_-\in R(x)\cap T_\Omega^C(x),
    \qquad
    \eta_+\in R(x)\cap(-T_\Omega^C(x))
\]
as in Claim (1). Work in a smooth coordinate chart
around $x$, identifying points and tangent vectors
with their coordinate representations. Set $Z=Y$ if
$Y$ is positively transverse to $\partial\Omega$ at $x$,
and $Z=-Y$ otherwise. Thus $Z$ is positively transverse
to $\partial\Omega$ at $x$.

Choose a sequence $\delta_k>0$ with $\delta_k\to 0$,
and set
\[
    \eta_-^{k}=\eta_- -\delta_k Z(x),
    \qquad
    \eta_+^{k}=\eta_+ +\delta_k Z(x).
\]
Positive transversality of $Z$ gives
\[
    \eta_-^{k}\in\operatorname{int}T_\Omega^C(x),
    \qquad
    \eta_+^{k}\in\operatorname{int}(-T_\Omega^C(x)).
\]
Thus these vectors are strictly inward and strictly
outward directions, respectively. By
\cite[Theorem~2]{Roc79}, we may choose $s_k>0$
with $s_k\to 0$ such that
\[
    x+s_k\eta_-^{k}\in\operatorname{int}\Omega,
    \qquad
    x+s_k\eta_+^{k}\notin\overline{\Omega}.
\]
We choose $s_k$ sufficiently small that the segment
joining these two points remains in the coordinate
neighborhood.

Since this segment joins an interior point to an
exterior point, there exists $t_k\in(0,1)$ such that
\[
    x_k
    =
    x+s_k\bigl(
        t_k\eta_-^{k}+(1-t_k)\eta_+^{k}
    \bigr)
    \in\Sigma.
\]
Expanding, we obtain
\[
    \frac{x_k-x}{s_k}
    =
    t_k\eta_-+(1-t_k)\eta_+
    +\delta_k(1-2t_k)Z(x).
\]
After passing to a subsequence, assume that
$t_k\to t\in[0,1]$. Then
\[
    \frac{x_k-x}{s_k}
    \longrightarrow
    \eta\defeq t\eta_-+(1-t)\eta_+.
\]
By the definition of the Bouligand contingent cone,
$\eta\in T_\Sigma^B(x)$. Moreover, convexity of
$R(x)$ gives $\eta\in R(x)$. Therefore,
\[
    R(x)\cap T_\Sigma^B(x)\neq\emptyset.
\]

To obtain the second intersection, observe that
\[
    -\eta_+\in(-R(x))\cap T_\Omega^C(x),
    \qquad
    -\eta_-\in(-R(x))\cap(-T_\Omega^C(x)).
\]
Applying the same interpolation argument to the
convex set $-R(x)$ gives
\[
    (-R(x))\cap T_\Sigma^B(x)\neq\emptyset.
\]

\medskip
\noindent
\textbf{Claim (3):}
By Lemma~\ref{lemmareebvectorfieldproperties},
$R$ and $-R$ are upper semicontinuous with nonempty,
convex, compact values. In local coordinates, these
maps are also locally bounded. Claim (2) provides
the tangency conditions required by the viability
theorem (see \cite[Theorem~4.2.1]{AC84}).

Applying this theorem locally to $R$ and $-R$,
respectively, gives absolutely continuous curves
\[
    \gamma_+:[0,\delta_+)\to\Sigma,
    \qquad
    \gamma_-:[0,\delta_-)\to\Sigma,
    \qquad
    \gamma_+(0)=\gamma_-(0)=x,
\]
satisfying
\[
    \dot\gamma_+(t)\in R(\gamma_+(t)),
    \qquad
    \dot\gamma_-(t)\in -R(\gamma_-(t))
\]
almost everywhere. Shrinking the time intervals
if necessary, set
\[
    \delta=\min\{\delta_+,\delta_-\}
\]
and define
\[
    \gamma(t)=
    \begin{cases}
        \gamma_-(-t), & -\delta<t\leq 0,\\
        \gamma_+(t), & 0\leq t<\delta.
    \end{cases}
\]
Then $\gamma$ is absolutely continuous,
$\gamma(0)=x$, and
\[
    \dot\gamma(t)\in R(\gamma(t))
    \qquad\text{for a.e. }t\in(-\delta,\delta).
\]
\end{proof}

\begin{proof}[Proof of Proposition~\ref{mainexistanceofcharacteristics}]
Fix an auxiliary Riemannian metric $g$ on $M$.

\medskip
\noindent
\textbf{Claim (1):}
Let $\Sigma\subset M$ be a Lipschitz hypersurface, and let
$x\in\Sigma$. Choose an epi-Lipschitz domain $\Omega$, defined
in a neighborhood of $x$, whose boundary agrees locally
with $\Sigma$. By the construction in
Lemma~\ref{existanceofliouvilevectorfieldnearpoinepilipshitz},
there exists a locally defined Liouville vector field
$Y$ that is positively transverse to $\partial\Omega$
at $x$. After shrinking its domain, we may assume that
$Y$ is positively transverse to $\partial\Omega\cap U$
throughout a neighborhood $U$ of $x$. Write
\[
    \lambda=\iota_Y\omega.
\]

By Claim (3) of Proposition~\ref{localexistanceofReebsolution},
there exists an absolutely continuous curve
\[
    \gamma:(-\delta,\delta)\to\partial\Omega\cap U,
    \qquad \gamma(0)=x,
\]
such that
\[
    \dot\gamma(t)\in R(\gamma(t))
    \qquad\text{for a.e. }t\in(-\delta,\delta).
\]
Positive transversality gives
\[
    R(y)=
    \mathcal{C}_\Omega^+(y)\cap
    \{v\in T_yM\mid\lambda(y)[v]=1\},
    \qquad y\in\partial\Omega\cap U.
\]
In particular,
\[
    \dot\gamma(t)\in\mathcal{C}_\Omega^+(\gamma(t))
    \qquad\text{for a.e. }t\in(-\delta,\delta).
\]

Set $I=(-\delta,\delta)$, and fix a compact interval
$I'\subset I$. The set $K=\gamma(I')$ is compact.
By outer semicontinuity of $\mathcal{C}_\Omega^+$,
the set
\[
    \mathcal{S}_K\defeq
    \bigcup_{y\in K}
    \{v\in\mathcal{C}_\Omega^+(y)\mid\|v\|_g=1\}
    \subset TM
\]
is compact. Positive transversality implies that
$\lambda(y)[v]>0$ for every
$v\in\mathcal{S}_K\cap T_yM$. Hence
\[
    c_K\defeq
    \min_{\substack{y\in K,\,
    v\in\mathcal{C}_\Omega^+(y)\\
    \|v\|_g=1}}
    \lambda(y)[v]>0.
\]
Also, let
\[
    L_K\defeq\max_{y\in K}\|\lambda(y)\|_{g^*},
\]
where $g^*$ denotes the dual metric. For every $y\in K$
and $v\in R(y)$, we have
\[
    c_K\|v\|_g
    \leq\lambda(y)[v]
    =1
    \leq L_K\|v\|_g.
\]
Consequently,
\[
    \frac{1}{L_K}
    \leq\|\dot\gamma(t)\|_g
    \leq\frac{1}{c_K}
    \qquad\text{for a.e. }t\in I'.
\]
Lemma~\ref{characterisationofgeneralisedcharacteristicslocally}
therefore implies that $\gamma$ is a parametrized
generalized characteristic. The argument for a negatively
transverse Liouville vector field is analogous, with
$\mathcal{C}_\Omega^-$ in place of $\mathcal{C}_\Omega^+$.

\medskip
\noindent
\textbf{Claim (2):}
If $\Sigma$ is $C^1$, then
\[
    \mathcal{C}_\Sigma(x)
    =(T_x\Sigma)^\omega
    =\ker\bigl(\omega_x|_{T_x\Sigma}\bigr).
\]
Every classical characteristic is therefore a parametrized
generalized characteristic, since
$\partial\gamma(t)=\{\dot\gamma(t)\}$ for a $C^1$ curve.

Conversely, let $\gamma:I\to\Sigma$ be a parametrized
generalized characteristic, and fix an auxiliary Riemannian
metric $g$. By
Lemma~\ref{characterisationofgeneralisedcharacteristicslocally},
applied locally, its speed is bounded above and away from
zero on compact parameter intervals. Hence the arc-length
parameter
\[
    s(t)=\int_{t_0}^t\|\dot\gamma(\tau)\|_g\,d\tau
\]
defines an increasing, locally bi-Lipschitz homeomorphism,
and $\widetilde\gamma=\gamma\circ s^{-1}$ has unit speed
almost everywhere.

Locally, choose a continuous unit section $X$ of the
characteristic line bundle. The same lemma shows that
the orientation of $\widetilde\gamma$ is locally constant,
so, after choosing the sign of $X$,
\[
    \dot{\widetilde\gamma}(s)
    =X(\widetilde\gamma(s))
    \qquad\text{for a.e. }s.
\]
The right-hand side is continuous. Absolute continuity
therefore implies that $\widetilde\gamma$ is $C^1$ and
satisfies this identity everywhere. Thus it is a classical
characteristic.

\medskip
\noindent
\textbf{Claim (3):}
Let
\[
    \Phi:U\subset(M,\omega)\to V\subset(M',\omega')
\]
be a $C^1$ symplectomorphism, and let $\Sigma\subset U$
be a Lipschitz hypersurface. We first show that $\Phi$
preserves the characteristic cone field.

Fix $x\in\Sigma$, and let $\Omega$ be a local epi-Lipschitz
domain whose boundary agrees with $\Sigma$ near $x$.
The Clarke tangent cones satisfy
\[
    T_{\Phi(\Omega)}^C(\Phi(x))
    =
    D\Phi(x)T_\Omega^C(x).
\]
Since $\Phi^*\omega'=\omega$, for every $\eta\in T_xM$
we have
\begin{align*}
    \eta\in\mathcal{C}_\Omega^+(x)
    &\iff
    \omega_x(\eta,v)\geq 0
    \quad\text{for every }v\in T_\Omega^C(x)\\
    &\iff
    \omega'_{\Phi(x)}
    \bigl(D\Phi(x)\eta,D\Phi(x)v\bigr)\geq 0
    \quad\text{for every }v\in T_\Omega^C(x)\\
    &\iff
    D\Phi(x)\eta\in
    \mathcal{C}_{\Phi(\Omega)}^+(\Phi(x)).
\end{align*}
Therefore,
\[
    \mathcal{C}_{\Phi(\Omega)}^+(\Phi(x))
    =
    D\Phi(x)\mathcal{C}_\Omega^+(x).
\]
Since the negative characteristic cones are the
negatives of the positive ones, we also have
\[
    \mathcal{C}_{\Phi(\Omega)}^-(\Phi(x))
    =
    D\Phi(x)\mathcal{C}_\Omega^-(x).
\]
Moreover, $D\Phi(x)$ is invertible and therefore preserves
nonzero vectors. Consequently,
\begin{equation}\label{characteristicsconebundleundersymplectomorphisms}
    \mathcal{C}_{\Phi(\Sigma)}(\Phi(x))\setminus\{0\}
    =
    D\Phi(x)
    \bigl(\mathcal{C}_\Sigma(x)\setminus\{0\}\bigr).
\end{equation}

Now let $\gamma:I\to\Sigma$ be a parametrized generalized
characteristic, and set
\[
    \widetilde\gamma=\Phi\circ\gamma.
\]
The curve $\widetilde\gamma$ is locally Lipschitz, and
the chain rule gives
\[
    \partial\widetilde\gamma(t)
    =
    D\Phi(\gamma(t))\partial\gamma(t).
\]
Together with
\eqref{characteristicsconebundleundersymplectomorphisms},
this yields
\[
    \partial\widetilde\gamma(t)
    \subseteq
    \mathcal{C}_{\Phi(\Sigma)}(\widetilde\gamma(t))
    \setminus\{0\},
    \qquad t\in I.
\]
Thus $\widetilde\gamma$ is a parametrized generalized
characteristic.
\end{proof}

\begin{proof}[Proof of Proposition~\ref{existanceofReebdynamicsmain}]
\textbf{Claim (1):}
This follows from Claim (1) of
Lemma~\ref{lemmareebvectorfieldproperties}.

\medskip
\noindent
\textbf{Claim (2):}
This follows from Claim (2) of
Lemma~\ref{lemmareebvectorfieldproperties}.

\medskip
\noindent
\textbf{Claim (3):}
Local existence follows by applying
Proposition~\ref{localexistanceofReebsolution} locally.
Fix an auxiliary Riemannian metric $g$ on $M$.
Compactness of $\Sigma$ and upper semicontinuity of $R$,
together with compactness of its values, imply that
there exists $C>0$ such that
\[
    \|v\|_g\leq C,
    \qquad x\in\Sigma,\quad v\in R(x).
\]
Thus every solution has uniformly bounded speed.
If its interval of definition has a finite endpoint,
the solution converges to a point of $\Sigma$ at that
endpoint. Local existence through this limiting point
then allows the solution to be extended. Consequently,
every maximal solution is defined on all of $\mathbb{R}$.

\medskip
\noindent
\textbf{Claim (4):}
Suppose that $\Sigma$ is of class $C^1$. Then $R$ is
single-valued and coincides with the classical Reeb
vector field. In particular, $R$ is continuous, and
every generalized Reeb trajectory $\gamma$ satisfies
\[
    \dot\gamma(t)=R(\gamma(t))
    \qquad\text{for a.e. }t.
\]
Since $t\mapsto R(\gamma(t))$ is continuous, absolute
continuity of $\gamma$, applied in local coordinates,
implies that $\gamma$ is $C^1$ and satisfies this
equation everywhere.
\end{proof}

Let $W\subset\mathbb{R}^{2n}$ be a compact domain that is
star-shaped with respect to the origin, with
$0\in\operatorname{int}W$. Assume that every ray emanating
from the origin intersects $\partial W$ at exactly one
point. Then there is a unique positively $2$-homogeneous
Hamiltonian
\[
    H_W:\mathbb{R}^{2n}\to[0,+\infty)
\]
such that $H_W|_{\partial W}=1$. Explicitly,
\[
    H_W=g_W^2,
\]
where
\[
    g_W(x)\defeq\inf\{r>0\mid x\in rW\}
\]
is the Minkowski functional of $W$.

\begin{lemma}\label{lemmareebvectorfieldstarshaped}
Let $W\subset\mathbb{R}^{2n}$ be a compact domain that is
star-shaped with respect to the origin, with
$0\in\operatorname{int}W$. Assume that $\partial W$ is
Lipschitz and that $(\partial W,\lambda_0)$ is of contact
type. Then the associated positively $2$-homogeneous
Hamiltonian $H_W$ is Lipschitz on bounded sets, and
\[
    R(x)=J_0\partial H_W(x),
    \qquad x\in\partial W,
\]
where $\partial H_W$ denotes the Clarke subdifferential.
\end{lemma}

\begin{proof}
The standard Liouville vector field $Y_0(x)=x/2$ is
positively transverse to $\partial W$. Strict radial
transversality and Clarke's Lipschitz inverse function
theorem \cite[Chapter~3, Theorem~3.12]{CLSW98}, applied
to the radial projection in local boundary charts,
imply that the radial function
\[
    \rho_W:S^{2n-1}\to(0,+\infty),
    \qquad
    \rho_W(u)u\in\partial W,
\]
is locally Lipschitz. By compactness of $S^{2n-1}$,
it is Lipschitz and bounded away from zero.
Consequently, the formula
\[
    g_W(x)=\frac{|x|}{\rho_W(x/|x|)},
    \qquad x\neq 0,
    \qquad g_W(0)=0,
\]
shows that the Minkowski functional $g_W$ is globally
Lipschitz.

Let $L$ be a Lipschitz constant for $g_W$. Since
$g_W(0)=0$, we have
\[
    0\leq g_W(x)\leq L|x|,
    \qquad x\in\mathbb{R}^{2n}.
\]
Using $H_W=g_W^2$, we obtain
\begin{align*}
    |H_W(x)-H_W(y)|
    &=|g_W(x)-g_W(y)|\,|g_W(x)+g_W(y)|\\
    &\leq L^2|x-y|(|x|+|y|).
\end{align*}
Thus there exists $C>0$ such that
\begin{equation}\label{inequalitygrowthHw}
    |H_W(x)-H_W(y)|
    \leq C|x-y|(|x|+|y|),
    \qquad x,y\in\mathbb{R}^{2n}.
\end{equation}
In particular, $H_W$ is Lipschitz on bounded sets.

Let $\mathcal{D}_{\partial W}$ denote the set of
differentiability points of $\partial W$. Radial
transversality implies that $H_W$ is differentiable
at every point of $\mathcal{D}_{\partial W}$.
For $x\in\partial W$, set
\[
    G(x)\defeq
    \left\{
    \lim_{i\to\infty}\nabla H_W(x_i)
    \ \middle|\
    x_i\in\mathcal{D}_{\partial W},\quad x_i\to x
    \right\}.
\]
By the generalized gradient formula
\cite[Chapter~2, Theorem~8.1]{CLSW98} and positive
$2$-homogeneity,
\[
    \partial H_W(x)=\operatorname{conv}G(x).
\]
Indeed, differentiability points of $H_W$ approaching
$x$ can be radially projected onto differentiability
points of $\partial W$, and
\[
    \nabla H_W(ry)=r\nabla H_W(y),
    \qquad r>0,
\]
whenever $H_W$ is differentiable at $y$.

Euler's identity gives
\[
    \langle y,\nabla H_W(y)\rangle
    =2H_W(y)=2,
    \qquad y\in\mathcal{D}_{\partial W}.
\]
Passing to limits and taking convex combinations yields
\[
    \langle x,\zeta\rangle=2,
    \qquad
    \zeta\in\partial H_W(x),\quad x\in\partial W.
\]

At every $y\in\mathcal{D}_{\partial W}$, the gradient
$\nabla H_W(y)$ is a positive multiple of the outward
unit normal. Hence
\[
    N_W^F(y)=\mathbb{R}_{\geq 0}\nabla H_W(y),
\]
where
\[
    N_W^F(y)
    \defeq
    \bigl(T_W^B(y)\bigr)^\circ
    =
    \left\{
    \zeta\in\mathbb{R}^{2n}
    \;\middle|\;
    \langle\zeta,v\rangle\leq0
    \quad\forall v\in T_W^B(y)
    \right\}
\]
is the \emph{Fréchet normal cone}. Since $W$ is an epi-Lipschitz domain, its Clarke normal
cone can be recovered from the Fréchet normal cones
at differentiability points of its boundary. This follows
in local graph coordinates from the epigraph normal-cone
formula and the generalized gradient formula
\cite[Chapter~2, Theorems~5.7 and~8.1]{CLSW98}. Therefore we have 
\[
    N_W^C(x)
    =
    \operatorname{conv}
    \left(
    \limsup_{\substack{y\to x\\y\in\mathcal{D}_{\partial W}}}
    N_W^F(y)
    \right).
\]

The normalization
$\langle y,\nabla H_W(y)\rangle=2$ and local boundedness
of the gradients imply that
\[
    \limsup_{\substack{y\to x\\y\in\mathcal{D}_{\partial W}}}
    N_W^F(y)
    =
    \mathbb{R}_{\geq 0}G(x).
\]
Indeed, if
$a_i\nabla H_W(x_i)\to n$, with $a_i\geq 0$ and
$x_i\to x$, then
\[
    2a_i=\langle x_i,a_i\nabla H_W(x_i)\rangle
    \longrightarrow\langle x,n\rangle.
\]
After passing to a subsequence, the locally bounded
gradients also converge, which proves one inclusion.
The reverse inclusion is immediate.

It follows that
\begin{align*}
    N_W^C(x)
    &=\operatorname{conv}
    \bigl(\mathbb{R}_{\geq 0}G(x)\bigr)\\
    &=\mathbb{R}_{\geq 0}\operatorname{conv}G(x)
    =\mathbb{R}_{\geq 0}\partial H_W(x).
\end{align*}
No closure is needed because $\partial H_W(x)$
is compact and lies in the affine hyperplane
\[
    \{\zeta\in\mathbb{R}^{2n}\mid\langle x,\zeta\rangle=2\},
\]
so the cone it generates is closed. Consequently,
\[
    \mathcal{C}_W^+(x)
    =
    \mathbb{R}_{\geq 0}J_0\partial H_W(x).
\]

Finally, for every $\zeta\in\partial H_W(x)$,
\[
    \lambda_0(x)[J_0\zeta]
    =
    \frac12\langle J_0x,J_0\zeta\rangle
    =
    \frac12\langle x,\zeta\rangle
    =1.
\]
Since $Y_0$ is positively transverse to $\partial W$,
we conclude that
\[
    R(x)
    =
    \mathcal{C}_W^+(x)\cap
    \{v\in\mathbb{R}^{2n}\mid\lambda_0(x)[v]=1\}
    =
    J_0\partial H_W(x).
\]
\end{proof}

\begin{example}\label{starshpaeddomainstrictlycontactomorphicwithdifferentReebdynamics}
There exists a star-shaped domain $W\subset\mathbb{R}^4$
with Lipschitz boundary such that $(\partial W,\lambda_0)$
is strictly bi-Lipschitz contactomorphic to $(S^3,\lambda_0)$,
but Reeb dynamics on $\partial W$ is not unique.
\end{example}

\begin{proof}
Choose a measurable set $A\subset(0,\tfrac12)$ such that
both $A$ and its complement have positive measure in every
nonempty open subinterval of $(0,\tfrac12)$.
Put $f=\mathbf{1}_A$ and define
\[
h(\theta)=
\begin{cases}
    \displaystyle 1+\int_0^\theta f(s)\,ds,
    &0\leq\theta\leq\tfrac12,\\[2mm]
    \displaystyle 1+m(A)-\int_0^{\theta-1/2}f(s)\,ds,
    &\tfrac12\leq\theta\leq1,
\end{cases}
\]
where $m$ denotes Lebesgue measure.
Since $h(0)=h(1)$, this defines a positive Lipschitz function
on $\mathbb T$. Moreover,
\[
h'(\theta)=f(\theta)
\quad\text{a.e. on }(0,\tfrac12),
\qquad
\partial h(\theta)=[0,1]
\quad\text{for every }\theta\in(0,\tfrac12).
\]

For $z=\rho e^{2\pi i\theta}\neq0$, set
\[
H_{W'}(z)=\frac{\rho^2}{h(\theta)},
\qquad
H_{W'}(0)=0,
\]
and define
\[
W'=\{H_{W'}\leq1\},
\qquad
W=W'\times_2W'
=\{(z_1,z_2):H_{W'}(z_1)+H_{W'}(z_2)\leq1\}.
\]
Both domains have positive Lipschitz radial functions, so
their boundaries are Lipschitz and transverse to the standard
Liouville vector field.

In the region $\rho>0$ and $\theta\in(0,\tfrac12)$, the
Hamiltonian inclusion for $H_{W'}$ is
\[
\dot\rho=\frac{\rho s}{2\pi h(\theta)^2},
\qquad
\dot\theta=\frac{1}{\pi h(\theta)},
\qquad s\in[0,1].
\]

We first construct two generalized Reeb trajectories through
the same point. Let
\[
\beta_i(t)=\sqrt{h(\theta_i(t))}\,e^{2\pi i\theta_i(t)},
\qquad
\dot\theta_i=\frac{1}{\pi h(\theta_i)},
\]
be normalized boundary trajectories on $\partial W'$.
Choose $\theta_1(0)$ to be a density point of $A^c$ and
$\theta_2(0)$ a density point of $A$, both in $(0,\tfrac12)$.
On a sufficiently short interval $[0,T]$, so that both angles
remain in $(0,\tfrac12)$, define
\[
\chi(t)
=\mathbf{1}_{A^c}(\theta_1(t))\mathbf{1}_A(\theta_2(t)),
\qquad
u(t)=\varepsilon\int_0^t\chi(s)\,ds,
\qquad \varepsilon>0.
\]
Each angle map is a local $C^1$ diffeomorphism with positive
derivative. Hence the sets $\{\theta_1\in A^c\}$ and
$\{\theta_2\in A\}$ both have density one at $t=0$ relative
to $[0,T]$. Their intersection $\{\chi=1\}$ therefore has
density one at $t=0$, and $u$ is nonconstant.

For sufficiently small $\varepsilon,T>0$, consider
\[
\gamma_u(t)=
\left(
    \sqrt{\frac{1+u(t)}{2}}\,\beta_1(t),
    \sqrt{\frac{1-u(t)}{2}}\,\beta_2(t)
\right).
\]
By homogeneity,
\[
H_{W'}(\gamma_{u,1}(t))=\frac{1+u(t)}{2},
\qquad
H_{W'}(\gamma_{u,2}(t))=\frac{1-u(t)}{2},
\]
so $\gamma_u$ remains on $\partial W$.
Writing $\rho_i$ for the radial component of $\gamma_{u,i}$,
we obtain
\[
\dot\rho_i(t)
=\frac{\rho_i(t)}{2\pi h(\theta_i(t))^2}\,s_i(t),
\qquad i=1,2,
\]
where
\[
s_1=f(\theta_1)
+\frac{\pi h(\theta_1)^2\dot u}{1+u},
\qquad
s_2=f(\theta_2)
-\frac{\pi h(\theta_2)^2\dot u}{1-u}.
\]
Almost everywhere on the set where $\dot u>0$, we have
$f(\theta_1)=0$ and $f(\theta_2)=1$. Thus $s_1,s_2\in[0,1]$
almost everywhere if $\varepsilon,T$ are sufficiently small.

Since $H_W(z_1,z_2)=H_{W'}(z_1)+H_{W'}(z_2)$ and the two
summands depend on separate variables, their Clarke
subdifferentials satisfy
\[
\partial H_W(z_1,z_2)
=
\partial H_{W'}(z_1)\times\partial H_{W'}(z_2).
\]
Indeed, the sequences of differentiability points in the two
factors can be chosen independently, and taking convex hulls
gives the stated equality. Consequently, the two controls
$s_1,s_2$ give a solution $\gamma_u$ of the Hamiltonian
inclusion for $H_W$. Since $\gamma_u$ lies on $\partial W$,
Lemma~\ref{lemmareebvectorfieldstarshaped} implies that it
is a generalized Reeb trajectory. Taking $u\equiv0$ gives
another such trajectory $\gamma_0$. They have the same initial
point and are distinct because $u$ is nonconstant.

Finally, put
\[
\bar h=\int_0^1h(\theta)\,d\theta
=1+\frac{m(A)}{2},
\qquad
\psi(\theta)=\frac{1}{\bar h}\int_0^\theta h(s)\,ds,
\]
and define
\[
F(\rho e^{2\pi i\theta})
=\rho\sqrt{\frac{\bar h}{h(\theta)}}\,
e^{2\pi i\psi(\theta)},
\qquad F(0)=0.
\]
This is a positively $1$-homogeneous bi-Lipschitz
homeomorphism. Since $\lambda_0=\pi\rho^2\,d\theta$ in
these coordinates and $\psi'(\theta)=h(\theta)/\bar h$,
\[
F^*\lambda_0
=
\pi\frac{\bar h\rho^2}{h(\theta)}
\frac{h(\theta)}{\bar h}\,d\theta
=
\lambda_0
\quad\text{almost everywhere}.
\]
The same calculation holds along Lipschitz parametrizations:
only the angular derivative enters the Liouville form, and the
form vanishes at the origin. Thus $F\times F$ preserves the
Liouville form almost everywhere in Lipschitz boundary charts.
The ambient map also satisfies
$(F\times F)^*\omega_0=\omega_0$ almost everywhere.

Since $|F(z)|^2=\bar h H_{W'}(z)$, the restriction
\[
F\times F:\partial W\longrightarrow
\partial B^4_{\sqrt{\bar h}}
\]
is a strict bi-Lipschitz contactomorphism. To see directly
what happens to the unparametrized characteristic, write
$w(t)=(F\times F)(\gamma_u(t))$. Then
\[
|w_1(t)|^2=\frac{\bar h}{2}(1+u(t)),
\qquad
|w_2(t)|^2=\frac{\bar h}{2}(1-u(t)).
\]
Both coordinate moduli are constant along every Hopf circle.
Since $u$ is nonconstant, the image of $\gamma_u$ under
$F\times F$ is not contained in any characteristic of the
round sphere.

By homogeneity, $F\times F$ restricts to a strict bi-Lipschitz
contactomorphism
\[
\partial(\bar h^{-1/2}W)\longrightarrow S^3.
\]
Dilation by $\bar h^{-1/2}$ rescales $\lambda_0$ by
$\bar h^{-1}$, so the two trajectories through the same point
remain distinct Reeb trajectories after a common constant
rescaling of time. Thus $\bar h^{-1/2}W$ gives the required
example.
\end{proof}

\section{Energy conservation and Liouville foliation}\label{sectionconservationofenergy}

In this section, we prove Propositions
\ref{energyconservationliouvillepreservationeqivalence}
and \ref{propositionclarkeregularity}. We also characterize
the Liouville foliation invariance property
(Definition~\ref{definitionliouvillefoliationinvarianceproperty})
in terms of curves on the hypersurface
(Lemma~\ref{lemmalocalcharacterisationpreservationoffoliation})
and give an example in which this property fails
(Example~\ref{Conservationofenergycounterexample}).

Let $\Sigma\subset(M,\omega)$ be a compact Lipschitz
hypersurface of contact type with respect to a Liouville
vector field $Y$, and denote its flow by $\phi_Y^s$.
Strict transversality implies that, for some $\varepsilon>0$,
the map
\[
    \Phi:(-\varepsilon,\varepsilon)\times\Sigma\to U,
    \qquad
    \Phi(s,x)=\phi_Y^s(x),
\]
is a bi-Lipschitz homeomorphism onto an open neighborhood
$U$ of $\Sigma$. The hypersurfaces
\[
    \Sigma_s\defeq\phi_Y^s(\Sigma),
    \qquad |s|<\varepsilon,
\]
form the \emph{Liouville foliation} of $U$ induced by
$(\Sigma,Y)$.

Recall that the \emph{Liouville extension} of the generalized
Reeb vector field $R$ is defined by
\[
    \widetilde R(\phi_Y^s(x))
    \defeq e^{-s}D\phi_Y^s(x)R(x),
    \qquad x\in\Sigma,\quad |s|<\varepsilon.
\]

\begin{proof}[Proof of Proposition~\ref{energyconservationliouvillepreservationeqivalence}]
Let $r:U\to(-\varepsilon,\varepsilon)$ be the locally
Lipschitz collar coordinate defined by
\[
    r(\phi_Y^s(y))=s,
    \qquad y\in\Sigma,
\]
so that $H=\varphi\circ r$. The Clarke chain rule gives
\[
    \partial H(x)\subseteq\varphi'(r(x))\,\partial r(x).
\]
This is an equality. Indeed, if $\varphi'(r(x))=0$, both sides
equal $\{0\}$. Otherwise, applying the chain rule to
$r=\varphi^{-1}\circ H$, using a local inverse of $\varphi$,
gives the reverse inclusion. Thus
\[
    \partial H(x)=\varphi'(r(x))\,\partial r(x).
\]

We next show that
\[
    A_x^{-1}\partial r(x)=\widetilde R(x),
    \qquad A_x(v)=-\iota_v\omega_x.
\]
Fix $x\in\Sigma_s$, and set $\Omega_s=\{r\leq s\}$
locally near $x$. In flow-box coordinates $(u,t)$
with $Y=\partial_t$, transversality allows us to write
$\Sigma_s$ as the graph of a Lipschitz function $t=f(u)$.
Then
\[
    r(u,t)=s+t-f(u),
    \qquad
    \partial r(u,t)=\{(-p,1)\mid p\in\partial f(u)\}.
\]
The normal-cone formula for Lipschitz hypographs,
obtained from \cite[Chapter~2, Theorem~5.7]{CLSW98},
therefore gives
\[
    \partial r(x)
    =
    N_{\Omega_s}^C(x)\cap
    \{\zeta\in T_x^*M\mid\langle\zeta,Y(x)\rangle=1\}.
\]
Since $A_x^{-1}N_{\Omega_s}^C(x)=\mathcal C_{\Omega_s}^+(x)$
and $\langle A_xv,Y(x)\rangle=\lambda(x)[v]$, we obtain
\[
    A_x^{-1}\partial r(x)
    =
    \mathcal C_{\Omega_s}^+(x)\cap
    \{v\in T_xM\mid\lambda(x)[v]=1\}
    =
    \widetilde R(x).
\]
The last equality follows from the definition of
$\widetilde R$, preservation of characteristic cones
by the Liouville flow, and
$(\phi_Y^s)^*\lambda=e^s\lambda$.
Applying $A_x^{-1}$ to the chain-rule identity yields
\begin{equation}\label{hamiltonianandextendedReebeqationidentity}
    X_H(x)=\varphi'(r(x))\,\widetilde R(x).
\end{equation}

Assume now that $(\Sigma,Y)$ satisfies the Liouville
foliation invariance property. Let $\gamma:I\to U$
be a Hamiltonian trajectory, and set $s=r\circ\gamma$.
Near any $t_0\in I$ with $\varphi'(s(t_0))\neq 0$,
the change of parameter
\[
    \tau(t)=\int_{t_0}^t\varphi'(s(u))\,du
\]
has a $C^1$ inverse and transforms $\gamma$ into an
extended Reeb trajectory. Foliation invariance implies
that $s$ is constant near $t_0$.

For every $q$ with $\varphi'(q)\neq 0$, the set
$s^{-1}(q)$ is therefore both open and closed in $I$.
If $\gamma$ meets such a leaf, connectedness implies
that it remains there and conserves energy. Otherwise,
$\varphi'(s(t))=0$ for every $t\in I$, so
\eqref{hamiltonianandextendedReebeqationidentity} gives
$\dot\gamma=0$ almost everywhere. Thus $\gamma$ is
constant and again conserves energy.

Conversely, assume that $H$ satisfies the energy
conservation property. Since $\varphi$ is nonconstant,
there exists $s_0$ with $\varphi'(s_0)\neq 0$.
Choose an interval $J$ containing $s_0$ on which
$\varphi'$ does not vanish. Every extended Reeb
trajectory through $\Sigma_{s_0}$ can locally be
reparametrized as a Hamiltonian trajectory.
Energy conservation and injectivity of $\varphi|_J$
then imply that it remains in $\Sigma_{s_0}$ locally.

To transfer this conclusion to every leaf, recall that
\[
    \widetilde R(\phi_Y^c(z))
    =
    e^{-c}D\phi_Y^c(z)\widetilde R(z)
\]
whenever both sides are defined. Let $\gamma:I\to U$
be an extended Reeb trajectory, fix
$t_*\in\operatorname{int}I$, and set
\[
    c=s_0-r(\gamma(t_*)).
\]
For $\tau$ sufficiently close to zero, the curve
\[
    \eta(\tau)
    =
    \phi_Y^c\bigl(\gamma(t_*+e^{-c}\tau)\bigr)
\]
is an extended Reeb trajectory starting on $\Sigma_{s_0}$.
Hence it remains in that leaf locally. Since
$r\circ\phi_Y^c=r+c$, this implies that $r\circ\gamma$
is constant near $t_*$. By connectedness and continuity,
$r\circ\gamma$ is constant on $I$. Thus $(\Sigma,Y)$
satisfies the Liouville foliation invariance property.
\end{proof}

In the star-shaped setting, with respect to the standard
radial Liouville vector field $Y(x)=x/2$, the Liouville
foliation invariance property of $(\partial W,Y)$ is
equivalent to the energy conservation property for $H_W$.
Moreover,
\[
    \widetilde R(x)=\frac{1}{H_W(x)}J_0\partial H_W(x),
    \qquad x\in\mathbb{R}^{2n}\setminus\{0\}.
\]

In the following example, we construct a positively
$2$-homogeneous Hamiltonian $H_W$ that does not satisfy
the energy conservation property. This illustrates the
need for the Liouville foliation invariance property
introduced in
Definition~\ref{definitionliouvillefoliationinvarianceproperty}.

An example of an autonomous quasi-convex Hamiltonian for
which energy conservation fails was constructed in
\cite{Kun96}. However, for Hamiltonians that are positive
away from the origin and positively $2$-homogeneous,
quasi-convexity is equivalent to convexity. Thus that
example does not belong to this class.

\begin{example}\label{Conservationofenergycounterexample}
There exists a star-shaped domain $W\subset\mathbb{R}^{2}$
with Lipschitz boundary such that, through every
$x\in\mathbb{R}^{2}\setminus\{0\}$, there passes a periodic
solution of
\[
    \dot\gamma(t)\in J_0\partial H_W(\gamma(t))
    \qquad\text{a.e.}
\]
whose energy $H_W\circ\gamma$ is not constant on any
nonempty open interval.
\end{example}

\begin{proof}
Take the planar star-shaped domain from
Example~\ref{starshpaeddomainstrictlycontactomorphicwithdifferentReebdynamics}.
Its Hamiltonian is
\[
    H_W(\rho,\theta)=\frac{\rho^2}{h(\theta)},
\]
where $h$ is positive, Lipschitz, and not constant on any
nonempty open interval, while
$0\in\partial h(\theta)$ for every $\theta\in\mathbb T$.
In polar coordinates, the Hamiltonian inclusion becomes
\begin{equation}\label{RadialHamequation}
    \dot\rho\in
    \frac{\rho}{2\pi h(\theta)^2}\partial h(\theta),
    \qquad
    \dot\theta=\frac{1}{\pi h(\theta)}.
\end{equation}
See Figure~\ref{fig:conesonbadLipshitzboundary} for a
schematic illustration.

\begin{figure}[H]
\centering
\begin{tikzpicture}[scale=1.2]

\filldraw[
    thick,
    fill=gray!15
]
plot[
    smooth,
    samples=300,
    domain=0:360
]
({1.5*(1+0.18*cos(3*\x))*cos(\x)},
 {1.5*(1+0.18*cos(3*\x))*sin(\x)})
-- cycle;

\draw[
    red,
    very thick,
    samples=150,
    domain=10:80
]
plot
({1.5*(1+0.18*cos(3*\x))*cos(\x)},
 {1.5*(1+0.18*cos(3*\x))*sin(\x)});

\foreach \theta in {15,45,75} {

    \coordinate (x) at
    ({1.5*(1+0.18*cos(3*\theta))*cos(\theta)},
     {1.5*(1+0.18*cos(3*\theta))*sin(\theta)});

    \pgfmathsetmacro{\r}{1.5*(1+0.18*cos(3*\theta))}
    \pgfmathsetmacro{\rp}{-0.81*sin(3*\theta)}

    \pgfmathsetmacro{\tx}{\rp*cos(\theta)-\r*sin(\theta)}
    \pgfmathsetmacro{\ty}{\rp*sin(\theta)+\r*cos(\theta)}
    \pgfmathsetmacro{\tangent}{atan2(\ty,\tx)}

    \fill[gray!45]
        (x)
        -- ++({\tangent-22.5}:0.42)
        arc ({\tangent-22.5}:{\tangent+22.5}:0.42)
        -- cycle;

    \draw[thick]
        (x) -- ++({\tangent-22.5}:0.42);

    \draw[thick]
        (x) -- ++({\tangent+22.5}:0.42);

    \fill (x) circle (1.2pt);
}

\fill (0,0) circle (1.2pt);

\end{tikzpicture}
\caption{Illustration of characteristic cones
on $\partial W$.}
\label{fig:conesonbadLipshitzboundary}
\end{figure}
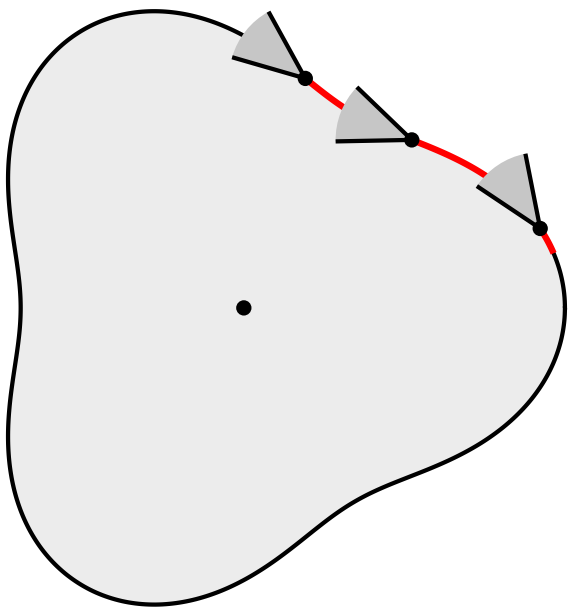

Given an initial point $(\rho_0,\theta_0)$ with $\rho_0>0$,
set $\rho(t)\equiv\rho_0$ and solve
\[
    \dot\theta(t)=\frac{1}{\pi h(\theta(t))},
    \qquad \theta(0)=\theta_0,
\]
using a real-valued lift of the angular coordinate.
Since $0\in\partial h(\theta)$, the curve
\[
    \gamma(t)=
    \rho_0\bigl(\cos(2\pi\theta(t)),\sin(2\pi\theta(t))\bigr)
\]
satisfies \eqref{RadialHamequation}. It is periodic with
period
\[
    T=\pi\int_0^1h(\theta)\,d\theta.
\]
Its energy is
\[
    H_W(\gamma(t))=\frac{\rho_0^2}{h(\theta(t))}.
\]
Because $\theta$ is strictly increasing and $h$ is not
constant on any nonempty open interval, the energy
$H_W\circ\gamma$ is not constant on any such interval.
\end{proof}

\begin{remark*}
Since $H_W$ is locally Lipschitz and positively
$2$-homogeneous, there exists $C>0$ such that
\[
    |v|\leq C|x|,
    \qquad x\in\mathbb{R}^{2n},\quad
    v\in J_0\partial H_W(x).
\]
Therefore, by Grönwall's inequality, every nontrivial
solution $\gamma:(a,b)\to\mathbb{R}^{2n}$ of
\[
    \dot\gamma(t)\in J_0\partial H_W(\gamma(t))
    \qquad\text{a.e.}
\]
satisfies $\gamma(t)\neq0$ for every $t\in(a,b)$.
In other words, every solution passing through the origin
is identically zero, so energy conservation holds
trivially at the origin.
\end{remark*}

Using Liouville coordinates, we can characterize solutions
of the extended Reeb system in terms of curves on $\Sigma$.
This provides a local characterization of the Liouville
foliation invariance property.

\begin{lemma}\label{lemmalocalcharacterisationpreservationoffoliation}
Let $(\Sigma,Y)$ be a Lipschitz hypersurface of contact type
in $(M,\omega)$. Then the following statements hold:
\begin{enumerate}
    \item An absolutely continuous curve
    $\gamma:(-\delta,\delta)\to\Sigma$ can be locally
    lifted to a solution of the extended Reeb system
    starting at $\gamma(0)$ if and only if, after shrinking
    $\delta$ if necessary, there exists an absolutely
    continuous function
    $s:(-\delta,\delta)\to(-\varepsilon,\varepsilon)$
    with $s(0)=0$ satisfying
    \begin{equation}\label{liftedReebinclusion}
        e^{s(t)}
        \bigl(\dot\gamma(t)+\dot s(t)Y(\gamma(t))\bigr)
        \in R(\gamma(t))
        \qquad\text{a.e.}
    \end{equation}
    The correspondence
    \[
        (\gamma,s)\longmapsto
        \widetilde\gamma(t)=\phi_Y^{s(t)}(\gamma(t))
    \]
    is locally bijective between such pairs and extended
    Reeb trajectories starting on $\Sigma$.

    \item The pair $(\Sigma,Y)$ satisfies the Liouville
    foliation invariance property if and only if every
    absolutely continuous pair
    \[
        \gamma:(a,b)\to\Sigma,
        \qquad
        s:(a,b)\to(-\varepsilon,\varepsilon),
        \qquad a<0<b,
    \]
    satisfying \eqref{liftedReebinclusion} and $s(0)=0$
    has $\dot s=0$ almost everywhere.
\end{enumerate}
\end{lemma}

\begin{proof}
\textbf{Claim (1):}
The Liouville collar map
\[
    F:\Sigma\times(-\varepsilon,\varepsilon)\to U,
    \qquad F(y,s)=\phi_Y^s(y),
\]
is a bi-Lipschitz homeomorphism. Thus every absolutely
continuous curve $\widetilde\gamma$ in $U$ has a unique
absolutely continuous decomposition
\[
    \widetilde\gamma(t)=\phi_Y^{s(t)}(\gamma(t)).
\]
If $\widetilde\gamma(0)\in\Sigma$, then $s(0)=0$ and
$\gamma(0)=\widetilde\gamma(0)$.

The chain rule and invariance of $Y$ under its flow give
\[
    \dot{\widetilde\gamma}(t)
    =
    D\phi_Y^{s(t)}(\gamma(t))
    \bigl(\dot\gamma(t)+\dot s(t)Y(\gamma(t))\bigr)
    \qquad\text{a.e.}
\]
Since
\[
    \widetilde R(\phi_Y^s(y))
    =
    e^{-s}D\phi_Y^s(y)R(y),
\]
the curve $\widetilde\gamma$ solves the extended Reeb
system if and only if $(\gamma,s)$ satisfies
\eqref{liftedReebinclusion}. This proves Claim (1).

\medskip
\noindent
\textbf{Claim (2):}
Suppose first that $(\Sigma,Y)$ satisfies the Liouville
foliation invariance property. If $(\gamma,s)$ satisfies
\eqref{liftedReebinclusion} and $s(0)=0$, then its lift
is an extended Reeb trajectory starting on $\Sigma$.
It therefore remains on $\Sigma$, so $s\equiv0$.

Conversely, assume that every such pair with $s(0)=0$
satisfies $\dot s=0$ almost everywhere. By Claim (1),
every extended Reeb trajectory starting on $\Sigma$
remains there.

Let $\widetilde\gamma:I\to U$ be any extended Reeb
trajectory, and write
\[
    (\gamma(t),s(t))=F^{-1}(\widetilde\gamma(t)).
\]
Fix $t_*\in\operatorname{int}I$, and set $c=s(t_*)$.
The covariance identity
\[
    \widetilde R(\phi_Y^{-c}(z))
    =
    e^cD\phi_Y^{-c}(z)\widetilde R(z)
\]
shows that
\[
    \eta(\tau)
    =
    \phi_Y^{-c}
    \bigl(\widetilde\gamma(t_*+e^c\tau)\bigr)
\]
is, locally near $\tau=0$, an extended Reeb trajectory
starting on $\Sigma$. Hence $\eta$ remains on $\Sigma$,
so $s(t)=c$ near $t_*$. Thus $s$ is locally constant
and, by connectedness and continuity, constant on $I$.
This proves Liouville foliation invariance.
\end{proof}

We now prove Proposition~\ref{propositionclarkeregularity},
which states that a Lipschitz hypersurface of contact type
$(\Sigma,Y)$ satisfies the Liouville foliation invariance
property if $\Sigma$ is Clarke regular
(see Definition~\ref{definitionClarkeregurlarity}) or
polyhedral in the following sense.

\begin{definition}\label{definitionpolyhedralhypersurfice}
A Lipschitz hypersurface $\Sigma\subset\mathbb{R}^{m}$ is
\emph{polyhedral} if it is a finite union of convex polytopes
of dimension $m-1$:
\[
    \Sigma=\bigcup_{i=1}^N F_i.
\]
\end{definition}

\begin{proof}[Proof of Proposition~\ref{propositionclarkeregularity}]
\textbf{Claim (1):}
Assume that $\Sigma$ is Clarke regular. Let
$\gamma:I\to\Sigma$ and $s:I\to(-\varepsilon,\varepsilon)$
be absolutely continuous maps satisfying
\[
    \eta(t)\defeq
    e^{s(t)}
    \bigl(\dot\gamma(t)+\dot s(t)Y(\gamma(t))\bigr)
    \in R(\gamma(t))
    \qquad\text{a.e.},\qquad s(0)=0.
\]

At almost every $t\in I$, the curve $\gamma$ is
differentiable and
\[
    \pm\dot\gamma(t)\in T_\Sigma^B(\gamma(t)).
\]
Choose a local epi-Lipschitz representation
$\Sigma=\partial\Omega$ such that $\Omega$ is Clarke
regular at $\gamma(t)$. Then
\[
    \pm\dot\gamma(t)
    \in T_\Sigma^B(\gamma(t))
    \subseteq T_\Omega^B(\gamma(t))
    =T_\Omega^C(\gamma(t)).
\]
Since $\eta(t)\in\mathcal C_\Sigma(\gamma(t))$, the
definition of the characteristic cone gives
\[
    \omega_{\gamma(t)}(\eta(t),\dot\gamma(t))=0.
\]
Moreover, writing $\lambda=\iota_Y\omega$, the Reeb
normalization yields
\[
    \omega_{\gamma(t)}(\eta(t),Y(\gamma(t)))
    =-\lambda(\gamma(t))[\eta(t)]=-1.
\]
Consequently,
\begin{align*}
    0
    &=\omega_{\gamma(t)}(\eta(t),\eta(t))\\
    &=e^{s(t)}
    \omega_{\gamma(t)}(\eta(t),\dot\gamma(t))
    +e^{s(t)}\dot s(t)
    \omega_{\gamma(t)}(\eta(t),Y(\gamma(t)))\\
    &=-e^{s(t)}\dot s(t).
\end{align*}
Thus $\dot s=0$ almost everywhere. Claim (2) of
Lemma~\ref{lemmalocalcharacterisationpreservationoffoliation}
now implies that $(\Sigma,Y)$ satisfies the Liouville
foliation invariance property.

\medskip
\noindent
\textbf{Claim (2):}
Assume that $M=\mathbb{R}^{2n}$ and that $\Sigma$ is
polyhedral. We identify vectors and covectors using
the Euclidean inner product. For each $x$, let
\[
    A_x:T_xM\to T_x^*M,
    \qquad A_x(v)=-\omega_x(v,\cdot),
\]
be the linear isomorphism from
Lemma~\ref{boundaryofepilipshitzReebeqationlocal}.

Let $\Sigma=\bigcup_{i=1}^N F_i$, where each $F_i$ is
a convex polytope of dimension $2n-1$. Define
\[
    T_x^{\mathrm{str}}\Sigma
    \defeq
    \bigcap_{x\in F_i}\operatorname{lin}(F_i-F_i).
\]
For every absolutely continuous curve $\gamma:I\to\Sigma$,
we claim that
\begin{equation}\label{tangentcurvealmosteverywheretangenttostratumtangentspace}
    \dot\gamma(t)\in T_{\gamma(t)}^{\mathrm{str}}\Sigma
    \qquad\text{a.e.}
\end{equation}
Indeed, write the hyperplane containing $F_i$ as
\[
    \{x\in\mathbb{R}^{2n}\mid\langle x,n_i\rangle=c_i\},
\]
and set $S_i=\{t\in I\mid\gamma(t)\in F_i\}$.
The absolutely continuous function
$t\mapsto\langle\gamma(t),n_i\rangle-c_i$ vanishes
on $S_i$, so
\[
    \langle\dot\gamma(t),n_i\rangle=0
    \qquad\text{for a.e. }t\in S_i.
\]
Since the family $\{F_i\}$ is finite,
\eqref{tangentcurvealmosteverywheretangenttostratumtangentspace}
follows.

Now let $\gamma:I\to\Sigma$ and
$s:I\to(-\varepsilon,\varepsilon)$ be absolutely continuous
maps satisfying
\[
    \eta(t)\defeq
    e^{s(t)}
    \bigl(\dot\gamma(t)+\dot s(t)Y(\gamma(t))\bigr)
    \in R(\gamma(t))
    \qquad\text{a.e.},\qquad s(0)=0.
\]
Set
\[
    n(t)=A_{\gamma(t)}\eta(t).
\]
For any local epi-Lipschitz representation
$\Sigma=\partial\Omega$, we have
\[
    n(t)\in N_\Omega^C(\gamma(t))
    \cup\bigl(-N_\Omega^C(\gamma(t))\bigr).
\]
The Clarke normal cone is contained in the span of the
normals to the polytopes $F_i$ containing $\gamma(t)$.
Hence
\eqref{tangentcurvealmosteverywheretangenttostratumtangentspace}
gives
\[
    \langle n(t),\dot\gamma(t)\rangle=0.
\]
Moreover, skew-symmetry of $\omega$ and the Reeb
normalization yield
\[
    \langle n(t),\eta(t)\rangle
    =-\omega_{\gamma(t)}(\eta(t),\eta(t))=0,
    \qquad
    \langle n(t),Y(\gamma(t))\rangle
    =\lambda(\gamma(t))[\eta(t)]=1.
\]
Pairing the defining identity for $\eta(t)$ with $n(t)$
therefore gives
\[
    0
    =
    e^{s(t)}\langle n(t),\dot\gamma(t)\rangle
    +
    e^{s(t)}\dot s(t)
    \langle n(t),Y(\gamma(t))\rangle
    =
    e^{s(t)}\dot s(t).
\]
Thus $\dot s=0$ almost everywhere. Claim (2) of
Lemma~\ref{lemmalocalcharacterisationpreservationoffoliation}
implies that $(\Sigma,Y)$ satisfies the Liouville
foliation invariance property.
\end{proof}

\section{Stability, closed Reeb orbits, and capacities}

In this section, we prove Theorems
\ref{mainexistanceofcloedcharacteristics} and
\ref{maincapacitiestheorem}, as well as
Corollary~\ref{ECHcapacitiescorrolarry}.

We begin by studying smooth approximations of compact
domains with Lipschitz boundaries of contact type and their
applications to Reeb dynamics. A natural first choice is
$W^{1,\infty}$ convergence of local defining graphs. However,
a Lipschitz function that is not $C^1$ cannot be approximated
by $C^1$ functions in the $W^{1,\infty}$ norm: on a fixed
compact coordinate domain, such an approximating sequence
would be Cauchy in the $C^1$ norm and hence have a $C^1$ limit.
We therefore consider a weaker distance that also controls
the Clarke normal cones.

Fix an auxiliary Riemannian metric $g$ on $M$. Denote by
$d_H^M$ the Hausdorff distance induced by $g$, and by
$d_H^{T^*M}$ the Hausdorff distance induced by the Sasaki
metric on $T^*M$ associated with $g$ and its Levi-Civita
connection. We regard Clarke normal cones as subsets of
the cotangent spaces.

For a compact epi-Lipschitz domain $\Omega\subset M$ with
nonempty boundary, define its oriented Clarke normal bundle by
\[
    \mathcal{N}_\Omega
    =
    \left\{
    (x,\xi)\in T^*M
    \ \middle|\
    x\in\Omega,\quad \xi\in N^C_\Omega(x)
    \right\},
\]
and its oriented unit Clarke normal bundle by
\[
    \mathcal{N}^1_\Omega
    =
    \left\{
    (x,\xi)\in\mathcal{N}_\Omega
    \ \middle|\
    \|\xi\|_{g^*}=1
    \right\}.
\]
Since $N^C_\Omega(x)=\{0\}$ at interior points,
$\mathcal{N}^1_\Omega$ lies over $\partial\Omega$.

\begin{definition}\label{defClarkeHausdorffdistandeepiLipshitz}
Let $\Omega_1,\Omega_2\subset M$ be compact epi-Lipschitz
domains with nonempty boundaries. Their
\emph{Clarke--Hausdorff distance} is
\[
    d_{CH}^{\mathrm{dom}}(\Omega_1,\Omega_2)
    =
    d_H^M(\Omega_1,\Omega_2)
    +
    d_H^{T^*M}
    \bigl(\mathcal{N}^1_{\Omega_1},
          \mathcal{N}^1_{\Omega_2}\bigr).
\]
\end{definition}

We define an analogous distance for compact Lipschitz
hypersurfaces, without choosing a coorientation.
For such a hypersurface $\Sigma\subset M$, set
\[
    \mathcal{N}_\Sigma(x)
    =
    N^C_\Omega(x)\cup\bigl(-N^C_\Omega(x)\bigr),
    \qquad x\in\Sigma,
\]
where $\Omega$ is a local epi-Lipschitz domain whose boundary
agrees with $\Sigma$ near $x$. This union is independent
of the choice of the local side $\Omega$.

The \emph{unoriented Clarke normal bundle} and its unit
subbundle are
\[
    \mathcal{N}_\Sigma
    =
    \left\{
    (x,\xi)\in T^*M
    \ \middle|\
    x\in\Sigma,\quad \xi\in\mathcal{N}_\Sigma(x)
    \right\},
    \qquad
    \mathcal{N}^1_\Sigma
    =
    \left\{
    (x,\xi)\in\mathcal{N}_\Sigma
    \ \middle|\
    \|\xi\|_{g^*}=1
    \right\}.
\]

\begin{definition}\label{defClarkeHausdorffdistandehypersurfice}
Let $\Sigma_1,\Sigma_2\subset M$ be compact Lipschitz
hypersurfaces. Their \emph{Clarke--Hausdorff distance} is
\[
    d_{CH}^{\mathrm{hyp}}(\Sigma_1,\Sigma_2)
    =
    d_H^{T^*M}
    \bigl(\mathcal{N}^1_{\Sigma_1},
          \mathcal{N}^1_{\Sigma_2}\bigr).
\]
\end{definition}

The unit Clarke normal bundles are compact. Moreover,
the projection $T^*M\to M$ is $1$-Lipschitz for the
chosen metrics, so
\[
    d_H^M(\Sigma_1,\Sigma_2)
    \leq d_{CH}^{\mathrm{hyp}}(\Sigma_1,\Sigma_2).
\]
Thus the Clarke--Hausdorff distance between hypersurfaces
already controls their Hausdorff distance.

\begin{lemma}\label{smoothaproximation}
For every $\varepsilon>0$, the following statements hold:
\begin{enumerate}
    \item For every compact coorientable Lipschitz hypersurface
    $\Sigma\subset M$, there exists a compact smooth
    hypersurface $\Sigma'\subset M$ such that
    \[
        d_{CH}^{\mathrm{hyp}}(\Sigma,\Sigma')<\varepsilon.
    \]

    \item For every compact epi-Lipschitz domain
    $\Omega\subset M$ with nonempty boundary, there exists
    a compact domain $\Omega'\subset M$ with smooth boundary
    such that
    \[
        d_{CH}^{\mathrm{dom}}(\Omega,\Omega')<\varepsilon.
    \]
\end{enumerate}
\end{lemma}

\begin{proof}
The proof is an adaptation of the argument of Czarnecki
and Rifford \cite[Section~5]{CR06}, who established
smooth approximation of epi-Lipschitz domains in
$\mathbb{R}^N$ with convergence of their unit Clarke
normal bundles. We follow their construction, in particular
the use of a partition of unity that preserves
selected conormals, and adapt it to Lipschitz
hypersurfaces in smooth manifolds using a transverse collar.

\medskip
\noindent
\textbf{Claim (1):}
Let $\Sigma\subset M$ be a compact coorientable Lipschitz
hypersurface. Choose a smooth vector field $Z$ that is
positively transverse with respect to the chosen coorientation.
Its flow defines a collar neighborhood of $\Sigma$ and
a Lipschitz collar coordinate $r$ satisfying
\[
    r(\phi_Z^t(x))=t,
    \qquad x\in\Sigma.
\]
In particular, $\Sigma=r^{-1}(0)$. In flow-box charts,
we have
\[
    Z=\partial_t,\qquad
    \Sigma=\{t=f_i(u)\},\qquad
    r(u,t)=t-f_i(u),
\]
where $f_i$ is Lipschitz. Notice that every
$\zeta\in\partial r(x)$ satisfies
\[
    \zeta(Z(x))=1.
\]

Fix a smaller collar neighborhood
\[
    V=\{\phi_Z^t(x)\mid x\in\Sigma,\ |t|<\delta\}
\]
whose closure is compact and contained in the original
collar. All uniform estimates below are taken on $V$
or on the relevant compact portions of the local charts.

\medskip
\noindent
\textbf{Choice of the partition.}
Consider the compact graph
\[
    \Gamma
    \defeq
    \{(x,\zeta)\in T^*M\mid
    x\in\Sigma,\ \zeta\in\partial r(x)\}.
\]
For each $k$, choose a finite $1/k$-net
$\mathcal{G}_k$ in $\Gamma$, and let
$x_1,\ldots,x_{m_k}$ be its distinct base points.
We construct a partition of unity with one function
equal to $1$ near each of these points, so that the
corresponding local approximation remains unchanged there.

Choose pairwise disjoint flow-box neighborhoods
$U_j$ of the points $x_j$, and extend them to a finite
flow-box cover of $\overline V$. The cover and its
index set may depend on $k$. We suppress this
dependence in the notation. Let $\alpha_i$ be a
smooth partition of unity subordinate to this cover.
For each $j\in\{1,\ldots,m_k\}$, choose
\[
    \beta_j\in C_c^\infty(U_j,[0,1])
\]
equal to $1$ on an open neighborhood $B_j$ of $x_j$.
Set $\beta_i=0$ for the remaining indices, and define
\[
    \chi_{i,k}
    \defeq
    \beta_i+
    \left(1-\sum_{j=1}^{m_k}\beta_j\right)\alpha_i.
\]
Since the supports of the $\beta_j$ are pairwise
disjoint, the functions $\chi_{i,k}$ form a smooth
partition of unity. Moreover,
\[
    \chi_{j,k}=1
    \quad\text{on }B_j.
\]

\medskip
\noindent
\textbf{Local approximation, transversality, and compactness.}
By the Czarnecki--Rifford theorem, each $f_i$ admits
smooth approximations that converge uniformly to
$f_i$ and whose gradient graphs approximate the graph
of $\partial f_i$ in both Hausdorff directions on
the relevant compact subsets.

For each $k$, choose such approximations $f_{i,k}$,
and set
\[
    r_{i,k}(u,t)=t-f_{i,k}(u),
    \qquad
    r_k=\sum_i\chi_{i,k}r_{i,k}.
\]
We choose the local approximations after fixing the
charts and partition. In particular, setting
\[
    C_k\defeq
    \sup_{y\in V}\sum_i\|d\chi_{i,k}(y)\|,
\]
we require
\[
    \max_i\|r_{i,k}-r\|_\infty
    <
    \frac{1}{k(1+C_k)}.
\]
Since the charts may depend on $k$, we also choose
the gradient-graph approximation errors sufficiently
small that the induced errors in base points and
covectors tend uniformly to zero in the chosen
metrics on $M$ and $T^*M$. This is possible because,
for each $k$, only finitely many charts and compact
subsets are involved. We impose any additional accuracy
needed to recover the finitely many selected conormals
inside the neighborhoods $B_j$.

Since $\sum_i d\chi_{i,k}=0$, the product rule gives
\[
\begin{aligned}
    dr_k
    &=\sum_i\chi_{i,k}\,dr_{i,k}
      +\sum_i r_{i,k}\,d\chi_{i,k}\\
    &=\sum_i\chi_{i,k}\,dr_{i,k}
      +\sum_i(r_{i,k}-r)\,d\chi_{i,k}
      +r\sum_i d\chi_{i,k}\\
    &=\sum_i\chi_{i,k}\,dr_{i,k}+E_k,
\end{aligned}
\]
where
\[
    E_k\defeq\sum_i(r_{i,k}-r)\,d\chi_{i,k}.
\]
Consequently,
\[
    \|r_k-r\|_\infty
    \leq
    \max_i\|r_{i,k}-r\|_\infty
    \longrightarrow0,
\]
and
\[
    \|E_k\|_\infty
    \leq
    \max_i\|r_{i,k}-r\|_\infty
    \sup_{y\in V}\sum_i\|d\chi_{i,k}(y)\|
    \longrightarrow0.
\]

Since $dr_{i,k}(Z)=1$, it follows that
\[
    dr_k(Z)=1+E_k(Z)>\frac12
\]
for sufficiently large $k$. Therefore,
\[
    \Sigma_k\defeq\{y\in V\mid r_k(y)=0\}
\]
is a smooth hypersurface transverse to $Z$.

Uniform convergence ensures that, for sufficiently
large $k$,
\[
    r_k(\phi_Z^{-\delta/2}(x))<0,
    \qquad
    r_k(\phi_Z^{\delta/2}(x))>0,
    \qquad x\in\Sigma.
\]
Together with $dr_k(Z)>0$, this implies that each
collar fiber meets $\Sigma_k$ exactly once.
Hence there exists a continuous function
$u_k:\Sigma\to(-\delta/2,\delta/2)$ such that
\[
    \Sigma_k
    =
    \{\phi_Z^{u_k(x)}(x)\mid x\in\Sigma\}.
\]
Moreover,
\[
    \|u_k\|_\infty
    \leq
    \|r_k-r\|_\infty
    \longrightarrow0.
\]
The collar projection is therefore a homeomorphism
$\Sigma_k\to\Sigma$. In particular, $\Sigma_k$ is compact.

\medskip
\noindent
\textbf{Convergence of conormals.}
Define
\[
    \Gamma_k
    \defeq
    \{(y,dr_k(y))\in T^*M\mid y\in\Sigma_k\}.
\]
The local gradient-graph approximations and the
estimate for $E_k$ give a uniform bound on the
covectors occurring in $\Gamma_k$.

Let $(y_k,\zeta_k)\in\Gamma_k$ be a sequence such that
\[
    (y_k,\zeta_k)\longrightarrow(y,\zeta).
\]
Uniform convergence of $r_k$ to $r$ implies
$y\in\Sigma$. By the local gradient-graph approximation,
each $dr_{i,k}(y_k)$ with $\chi_{i,k}(y_k)\neq0$
is close to an element of $\partial r$ at a point
tending to $y$, with an error tending uniformly to zero.
Working in a fixed local trivialization near $y$,
upper semicontinuity and convexity of the values of
$\partial r$, together with $E_k\to0$, give
\[
    \zeta
    =
    \lim_{k\to\infty}
    \left(
    \sum_i\chi_{i,k}(y_k)\,dr_{i,k}(y_k)
    +E_k(y_k)
    \right)
    \in\partial r(y).
\]
Therefore, $(y,\zeta)\in\Gamma$.

Conversely, let $(x,\zeta)\in\Gamma$. For each $k$, choose
\[
    (x_{j_k},\eta_k)\in\mathcal{G}_k
\]
within distance $1/k$ of $(x,\zeta)$. By the reverse
gradient-graph approximation, the local approximation
can be chosen so that there exists a point $y_k$ on
the smooth graph $t=f_{j_k,k}(u)$ satisfying
\[
    y_k\in B_{j_k},
    \qquad
    d_{T^*M}
    \bigl((y_k,dr_{j_k,k}(y_k)),(x_{j_k},\eta_k)\bigr)
    <\frac1k.
\]
These requirements can be imposed simultaneously for
all points of $\mathcal{G}_k$, since the net is finite.

Since $\chi_{j_k,k}=1$ on the open set $B_{j_k}$, we have
\[
    r_k(y_k)=r_{j_k,k}(y_k)=0,
    \qquad
    dr_k(y_k)=dr_{j_k,k}(y_k).
\]
Thus $(y_k,dr_k(y_k))\in\Gamma_k$, and
\[
    (y_k,dr_k(y_k))\longrightarrow(x,\zeta).
\]

Consequently, $\Gamma_k$ converges to $\Gamma$ in
Hausdorff distance. The covectors in these graphs
are uniformly bounded away from zero: on $\Gamma$
they satisfy $\zeta(Z)=1$, while on $\Gamma_k$ they
satisfy $dr_k(Z)>1/2$, and $Z$ is bounded on $\overline V$.
Normalizing and taking both signs therefore gives
Hausdorff convergence of the unoriented unit conormal
lifts $\mathcal{N}^1_{\Sigma_k}$ to $\mathcal{N}^1_\Sigma$.
Hence
\[
    d_{CH}^{\mathrm{hyp}}(\Sigma_k,\Sigma)
    \longrightarrow0.
\]
This proves Claim (1).

\medskip
\noindent
\textbf{Claim (2):}
Let $\Omega$ be a compact epi-Lipschitz domain with
nonempty boundary. Apply the preceding construction
to $\Sigma=\partial\Omega$, choosing $Z$ positively
transverse to $\partial\Omega$. In the collar, we have
\[
    \Omega=\{r\leq0\}.
\]
Replacing this sublevel set by $\{r_k\leq0\}$ in the
collar and leaving $\Omega$ unchanged elsewhere
produces compact domains $\Omega_k$ with smooth boundary
\[
    \partial\Omega_k=\Sigma_k.
\]
This replacement is well defined because $r_k$ and
$r$ have the same sign near the ends of the collar
for sufficiently large $k$.

Uniform convergence $u_k\to0$ gives
$d_H^M(\Omega_k,\Omega)\to0$, while the preceding
argument gives convergence of their outward unit
conormal lifts. Therefore,
\[
    d_{CH}^{\mathrm{dom}}(\Omega_k,\Omega)
    \longrightarrow0.
\]
This proves Claim (2).
\end{proof}

The following proposition summarizes the main properties
of the Clarke--Hausdorff distance relevant to generalized
Reeb dynamics.

\begin{proposition}\label{PropositionapproximationClarkeHausdorff}
Let $(\Sigma,\lambda)$ be a compact Lipschitz hypersurface
of contact type in a symplectic manifold $(M,\omega)$,
where $\lambda$ is a Liouville form defined on a
neighborhood of $\Sigma$. Denote by $R$ the corresponding
generalized Reeb vector field. Then the following
statements hold:
\begin{enumerate}
    \item There exists $\varepsilon>0$ such that every
    compact Lipschitz hypersurface $\Sigma'\subset M$
    satisfying
    \[
        d_{CH}^{\mathrm{hyp}}(\Sigma,\Sigma')<\varepsilon
    \]
    is of contact type with respect to $\lambda$.

    \item Let $(\Sigma_k,\lambda)$ be a sequence of compact
    Lipschitz hypersurfaces of contact type converging
    to $\Sigma$ in the Clarke--Hausdorff distance, and
    denote by $R_k$ their generalized Reeb vector fields.
    Let $a,b\in\mathbb R$ with $a<b$, and suppose that
    \[
        \gamma_k:[a,b]\to\Sigma_k,
        \qquad
        \dot\gamma_k(t)\in R_k(\gamma_k(t))
        \quad\text{for a.e. }t\in[a,b],
    \]
    is a sequence of Reeb orbits. Then, after passing
    to a subsequence, $\gamma_k$ converges uniformly
    and weakly$^*$ in $W^{1,\infty}$ to a Reeb orbit
    \[
        \gamma:[a,b]\to\Sigma,
        \qquad
        \dot\gamma(t)\in R(\gamma(t))
        \quad\text{for a.e. }t\in[a,b].
    \]

    \item Let $(\Sigma_k,\lambda)$ be as in (2), and let
    $\gamma_k\in\mathcal R(\Sigma_k)$ be a sequence
    of closed Reeb orbits whose actions are uniformly
    bounded above. Then, after passing to a subsequence,
    their periods converge to some $T>0$, and, after
    reparametrization on a common interval, $\gamma_k$
    converges uniformly and weakly$^*$ in $W^{1,\infty}$
    to a closed Reeb orbit
    $\gamma\in\mathcal R(\Sigma)$ of period $T$.
    Moreover,
    \[
        \mathcal A(\gamma_k)
        =\int_{\gamma_k}\lambda
        \longrightarrow
        \int_\gamma\lambda
        =\mathcal A(\gamma).
    \]
\end{enumerate}
\end{proposition}

Here, the Clarke--Hausdorff metric is defined with
respect to an auxiliary Riemannian metric $g$.
The weak$^*$ topology on the space of Sobolev loops
$W^{1,\infty}(S^1,M)$ is understood through the map
$\gamma\mapsto\iota\circ\gamma$ into
$W^{1,\infty}(S^1,\mathbb{R}^N)$, equipped with its
weak$^*$ topology, where
\[
\iota:M\hookrightarrow\mathbb{R}^N
\]
is a smooth embedding. For the sequences considered
below, whose images lie in a fixed compact subset
of $M$, this notion of convergence is independent
of the chosen embedding. We use the same convention
for curves defined on compact intervals.

\begin{remark}\label{liouvilledomainsremark}
Let $\Omega_k\subset M$ be a sequence of compact
epi-Lipschitz domains converging to a compact
epi-Lipschitz domain $\Omega\subset M$ in the
Clarke--Hausdorff distance for domains. Then their
boundaries $\Sigma_k=\partial\Omega_k$ converge to
$\Sigma=\partial\Omega$ in the Clarke--Hausdorff
distance for hypersurfaces.

Indeed, convergence in the Clarke--Hausdorff
distance for domains implies Hausdorff convergence
of their outward unit Clarke conormal bundles.
Since the unoriented unit conormal bundle is obtained
by adjoining the negatives of the outward unit
conormals, the required convergence follows.

Consequently, the preceding stability properties
also apply to boundaries of Lipschitz Liouville
domains.
\end{remark}

\begin{proof}
Fix an auxiliary Riemannian metric $g$ on $M$.

\textbf{Claim (1):}
Let $Y$ be the Liouville vector field associated
with $\lambda$. Since $\Sigma$ is compact and $Y$
is transverse to $\Sigma$, compactness of the unit
Clarke conormal bundle gives a constant $\alpha>0$
such that
\[
|\eta(Y(x))|\geq\alpha,
\qquad
(x,\eta)\in\mathcal{N}^1_\Sigma.
\]

Suppose, for a contradiction, that no
$\varepsilon>0$ as in the claim exists. Then there
is a sequence of compact Lipschitz hypersurfaces
$\Sigma_k$ converging to $\Sigma$ in the
Clarke--Hausdorff metric that are not of contact
type with respect to $\lambda$.

Hausdorff convergence of the unit Clarke conormal
bundles implies Hausdorff convergence of the
hypersurfaces, since the hypersurfaces are precisely
the projections of their unit conormal bundles onto
$M$. Consequently, for all sufficiently large $k$,
the hypersurfaces $\Sigma_k$ lie in a neighborhood
of $\Sigma$ on which $Y$ is defined.

We show that $Y$ is transverse to $\Sigma_k$ for
all sufficiently large $k$. Otherwise, after
passing to a subsequence, there exist
\[
(x_k,\eta_k)\in\mathcal{N}^1_{\Sigma_k}
\]
such that
\begin{equation}\label{transversalityofseqancecontradiction}
\eta_k(Y(x_k))=0.
\end{equation}
Indeed, if transversality fails and the pairing
takes both positive and negative values on a local
one-sided conormal cone, convexity and pointedness
of that cone give a nonzero conormal on which the
pairing vanishes.

By Clarke--Hausdorff convergence and compactness
of $\mathcal{N}^1_\Sigma$, after passing to a further
subsequence, we may assume that
\[
(x_k,\eta_k)\longrightarrow
(x,\eta)\in\mathcal{N}^1_\Sigma.
\]
Continuity of $Y$ and of the natural pairing between
tangent and cotangent vectors, together with
\eqref{transversalityofseqancecontradiction}, gives
\[
\eta(Y(x))=0.
\]
This contradicts the transversality of $Y$ to
$\Sigma$. Therefore, $Y$ is transverse to $\Sigma_k$
for all sufficiently large $k$.

\medskip
\noindent
\textbf{Claim (2):}
We first show that the derivatives of the Reeb
orbits $\gamma_k$ are uniformly bounded with
respect to $g$. It suffices to establish a uniform
bound for the set-valued Reeb fields $R_k$.

Since $(\Sigma,\lambda)$ is of contact type and
\[
\mathcal{N}^1_{\Sigma_k}\longrightarrow
\mathcal{N}^1_\Sigma
\]
in Hausdorff distance, there exists $\alpha>0$
such that, for all sufficiently large $k$,
\[
|\nu(Y(x))|\geq\alpha,
\qquad
(x,\nu)\in\mathcal{N}^1_{\Sigma_k}.
\]
By Claim~(1) of
Lemma~\ref{boundaryofepilipshitzReebeqationlocal}
and the uniform invertibility of $A_x$ on a compact
neighborhood of $\Sigma$, there exists $\beta>0$
such that
\[
|\lambda_x(v)|\geq\beta,
\qquad
x\in\Sigma_k,\quad
v\in\mathcal{C}_{\Sigma_k}(x),\quad
\|v\|_g=1,
\]
for all sufficiently large $k$.

Hence, for $x\in\Sigma_k$ and $v\in R_k(x)$,
\[
1
=
\left|
\lambda_x\left(\frac{v}{\|v\|_g}\right)
\right|\|v\|_g
\geq
\beta\|v\|_g.
\]
After discarding finitely many terms, the fields
$R_k$ are therefore uniformly bounded.
Consequently, the derivatives of the Reeb orbits
$\gamma_k$ are uniformly bounded.

Choose a smooth embedding
$\iota:M\hookrightarrow\mathbb{R}^N$ and identify
the curves with their images under $\iota$ and
the Reeb fields with their images under $d\iota$.
Since $\Sigma_k$ converges to the compact
hypersurface $\Sigma$ in Hausdorff distance,
all sufficiently large $\Sigma_k$ lie in a fixed
compact neighborhood of $\Sigma$. Adding the
finitely many remaining hypersurfaces gives a
compact subset of $M$ containing every $\Sigma_k$.

Their images under $\iota$ are therefore uniformly
bounded. Moreover, the metric $g$ and the metric
induced by $\iota$ are uniformly equivalent on this
compact subset, so the Euclidean derivatives of
$\gamma_k$ are uniformly bounded as well.

By Arzelà--Ascoli and weak$^*$ compactness, after
passing to a subsequence, we may assume that
$\gamma_k$ converges uniformly and in the weak$^*$
topology of $W^{1,\infty}$ to some
\[
\gamma\in W^{1,\infty}([a,b],\mathbb{R}^N).
\]
Since $\Sigma_k$ converges to $\Sigma$ in Hausdorff
distance, we have
\[
\gamma([a,b])\subseteq\Sigma.
\]
It remains to show that $\gamma$ satisfies the
generalized Reeb equation.

For $v\in\mathbb{R}^N$, define the support functions
of $R_k$ and $R$ by
\[
\sigma_k(x;v)
\defeq
\max_{\eta\in R_k(x)}\langle v,\eta\rangle,
\qquad x\in\Sigma_k,
\]
and
\[
\sigma(x;v)
\defeq
\max_{\eta\in R(x)}\langle v,\eta\rangle,
\qquad x\in\Sigma,
\]
respectively. Here, the Reeb fields are understood
as subsets of $\mathbb{R}^N$ through the chosen
embedding. Since their values are nonempty,
compact, and convex, they are determined by their
support functions. Moreover, upper semicontinuity
of $R_k$ and $R$ implies that these support functions
are upper semicontinuous in $x$ for each fixed $v$.

We use the following two facts. First, there exists
$K>0$ such that, for every $k\in\mathbb{N}$,
\begin{equation}\label{uniformboundsupportfunctions}
|\sigma_k(x;v)|\leq K\|v\|,
\qquad
v\in\mathbb{R}^N,\quad x\in\Sigma_k.
\end{equation}
Here, $K$ is a uniform Euclidean bound for the
fields $R_k$.

Second, for every $t\in[a,b]$ and $v\in\mathbb{R}^N$,
\begin{equation}\label{limsupineqalityapproximationsupport}
\limsup_{k\to\infty}
\sigma_k(\gamma_k(t);v)
\leq
\sigma(\gamma(t);v).
\end{equation}
To see this, fix $t$ and $v$, and choose
$\eta_k\in R_k(\gamma_k(t))$ such that
\[
\sigma_k(\gamma_k(t);v)=\langle v,\eta_k\rangle.
\]
By uniform boundedness, after passing to a
subsequence, we may assume that
\[
\langle v,\eta_k\rangle
\longrightarrow
\limsup_{k\to\infty}\sigma_k(\gamma_k(t);v)
\]
and that $\eta_k$ converges to some $\eta$.

Since $\gamma_k(t)\to\gamma(t)$, Clarke--Hausdorff
convergence and the characterization of the Reeb
fields imply that
\[
\eta\in R(\gamma(t)).
\]
Indeed, in a local trivialization, apply
$A_{\gamma_k(t)}$ to $\eta_k$ and normalize the
resulting nonzero conormals. Their limits belong
to the unit conormal bundle of $\Sigma$, while
continuity of $\lambda$ preserves the normalization
$\lambda(\eta)=1$.
The definition of the support function now yields
\eqref{limsupineqalityapproximationsupport}.

Let $U\subseteq[a,b]$ be an arbitrary measurable set.
Since $\gamma_k$ is a Reeb orbit on $\Sigma_k$, for
every $v\in\mathbb{R}^N$ we have
\[
\int_U\sigma_k(\gamma_k(t);v)\,dt
\geq
\int_U\langle\dot{\gamma}_k(t),v\rangle\,dt.
\]
By weak$^*$ convergence in $W^{1,\infty}$, the
right-hand side converges to
\[
\int_U\langle\dot{\gamma}(t),v\rangle\,dt.
\]
On the other hand, the uniform bound
\eqref{uniformboundsupportfunctions} and inequality
\eqref{limsupineqalityapproximationsupport} allow
us to apply the reverse Fatou lemma, yielding
\[
\limsup_{k\to\infty}
\int_U\sigma_k(\gamma_k(t);v)\,dt
\leq
\int_U\sigma(\gamma(t);v)\,dt.
\]
Combining these inequalities gives
\[
\int_U\sigma(\gamma(t);v)\,dt
\geq
\int_U\langle\dot{\gamma}(t),v\rangle\,dt.
\]

Since $U$ is an arbitrary measurable subset of
$[a,b]$, it follows that, for each fixed
$v\in\mathbb{R}^N$,
\begin{equation}\label{limitreebsupport}
\sigma(\gamma(t);v)
\geq
\langle\dot{\gamma}(t),v\rangle
\end{equation}
for almost every $t\in[a,b]$.

Taking a countable intersection of sets of full
measure, we conclude that
\eqref{limitreebsupport} holds for every
$v\in\mathbb{Q}^N$ outside a single set of measure
zero. By density and continuity in $v$, it therefore
holds for every $v\in\mathbb{R}^N$ outside the same
exceptional set. Since $R(\gamma(t))$ is closed and
convex, this is equivalent to
\[
\dot{\gamma}(t)\in R(\gamma(t))
\quad\text{for a.e. }t\in[a,b].
\]
This proves Claim~(2).

\medskip
\noindent
\textbf{Claim (3):}
Let $\gamma_k$ be a sequence of closed Reeb orbits
whose periods $T_k$ are uniformly bounded.
Passing to a subsequence, we may assume that
$T_k\to T$ for some $T\geq0$.

We first show that $T>0$. Suppose, for a
contradiction, that $T=0$. Consider the periodic
extensions parametrized by Reeb time,
\[
\widetilde{\gamma}_k:\mathbb{R}\to\Sigma_k.
\]
Fix $L>0$ and consider the restrictions
$\widetilde{\gamma}_k|_{[0,L]}$. By Claim~(2),
after passing to a subsequence, these converge
uniformly and in the weak$^*$ topology of
$W^{1,\infty}$ to a Reeb orbit $\gamma$.

However, since $T_k\to0$ and the Reeb fields are
uniformly bounded, the limit $\gamma$ must be
constant. Indeed, the diameter of each orbit is
bounded by $KT_k$, which tends to zero.
This is impossible, since there are no constant
Reeb orbits. Therefore, $T>0$.

Returning to the normalized parametrizations,
we have
\[
\gamma_k:\mathbb{T}\to\Sigma_k,
\qquad
\dot{\gamma}_k(t)\in T_kR_k(\gamma_k(t))
\quad\text{a.e.}
\]
Since $T_k\to T>0$, the argument of Claim~(2),
applied to the rescaled fields $T_kR_k$, shows
that, after passing to a subsequence, $\gamma_k$
converges uniformly and in the weak$^*$ topology
of $W^{1,\infty}$ to a closed generalized Reeb
orbit $\gamma$ of period $T$.

Finally, in these normalized parametrizations,
\[
\lambda(\dot{\gamma}_k)=T_k,
\qquad
\lambda(\dot{\gamma})=T
\quad\text{a.e.}
\]
Hence
\[
\mathcal{A}(\gamma_k)=T_k
\longrightarrow T=\mathcal{A}(\gamma),
\]
which completes the proof.
\end{proof}

\begin{proof}[Proof of Theorem~\ref{mainexistanceofcloedcharacteristics}]
We prove the theorem by smooth approximation, using
ECH spectral invariants and Hofer--Zehnder capacities
to obtain closed Reeb orbits on the approximating
hypersurfaces with uniformly bounded periods.

Let $Y$ be the Liouville vector field associated
with $\lambda$. By Claim~(1) of
Lemma~\ref{smoothaproximation} and
Proposition~\ref{PropositionapproximationClarkeHausdorff},
there exists a sequence of smooth compact
hypersurfaces $\Sigma_k$ converging to $\Sigma$
in the Clarke--Hausdorff metric, all of contact
type with respect to $\lambda$.

Using the approximation construction with $Y$
as the transverse vector field, we choose these
hypersurfaces as graphs in a fixed Liouville collar.
In particular, they are identified with a fixed
smooth transverse hypersurface by projection along
the Liouville flow.

In case~(2), let $\Omega$ be the compact domain
bounded by $\Sigma$ and containing the zero
section in its interior. The approximating
hypersurfaces can be chosen as boundaries of
compact domains $\Omega_k$ that also contain
the zero section in their interiors. Indeed,
the approximation changes $\Omega$ only in a
collar of its boundary, disjoint from the zero
section.

We first show that the hypersurfaces $\Sigma_k$
admit closed Reeb orbits with uniformly bounded
periods.

\medskip
\noindent
\textbf{Case (1):}
Fix a smooth hypersurface $S$ transverse to $Y$
in the collar, and set $\alpha=\lambda|_S$.
Using the Liouville flow to identify $\Sigma_k$
with $S$, the induced contact forms take the form
\[
\alpha_k=e^{u_k}\alpha,
\qquad
\sup_k\|u_k\|_\infty\leq a
\]
for some $a>0$.

Choose an ECH class $\sigma$ such that
\[
0<c_\sigma(S,\alpha)<\infty.
\]
Such a class exists by Taubes's isomorphism and
the infinite-dimensionality of ECH in a suitable
homology class. One chooses a class outside the
span of the empty orbit set. See
\cite[Remark~3.2(a) and Section~4]{Hut11}.

By monotonicity and conformality of ECH spectral
invariants,
\[
0<
e^{-a}c_\sigma(S,\alpha)
\leq
c_\sigma(S,\alpha_k)
\leq
e^a c_\sigma(S,\alpha).
\]
By spectrality, $c_\sigma(S,\alpha_k)$ is the total
action of a nonempty Reeb orbit set. At least one
of its constituent orbits therefore has period at
most $e^a c_\sigma(S,\alpha)$. This gives the
required uniform bound (see
\cite[Sections~3--4]{Hut11}).

\medskip
\noindent
\textbf{Cases (2) and (3):}
We use the Hofer--Zehnder capacity to obtain a
uniform period bound.

In case~(3), let $\Omega_k$ denote compact domains
bounded by $\Sigma_k$, chosen consistently with
the collar approximation. Choose an open ball $B$
containing all $\Omega_k$ and their Liouville
collars. By \cite{HZ94},
\[
c_{\mathrm{HZ}}(B)<\infty.
\]

In case~(2), choose an open disk cotangent bundle
$D_R^*Q$ containing all $\Omega_k$ and their
Liouville collars. Its Hofer--Zehnder capacity
relative to the zero section is finite:
\[
c_{\mathrm{HZ}}(D_R^*Q,Q)<\infty.
\]
Here, the relative capacity is defined using
Hofer--Zehnder admissible Hamiltonians that attain
their maximum on a neighborhood of the zero section.

To see finiteness, first suppose that $Q$ is
connected and has a nontrivial free homotopy class.
Weber's computation of the BPS capacity
\cite{Web06} implies that every compactly supported
Hamiltonian whose constant maximum near $Q$ is
sufficiently large has a nonconstant periodic orbit
of period one. Applying Weber's result to the
negative Hamiltonian and reversing time gives
this statement with our convention. Thus the
relative Hofer--Zehnder capacity is bounded by
the corresponding finite BPS capacity.

If $Q$ is simply connected, it is orientable and
rationally inessential. Hence \cite{FP17} gives
finiteness of the ordinary Hofer--Zehnder capacity,
which bounds the relative capacity from above.
For disconnected $Q$, the same argument applies
to its finitely many connected components.

Let $C_0$ denote the relevant finite capacity,
and fix $A>C_0$. Since the hypersurfaces $\Sigma_k$
are graphs in a fixed Liouville collar and their
graph functions converge uniformly, we may choose
$\delta>0$, independent of $k$, such that
\[
\Psi_k:(-\delta,\delta)\times\Sigma_k
\longrightarrow M,
\qquad
\Psi_k(s,x)=\phi_Y^s(x),
\]
defines a Liouville collar $U_k$ of $\Sigma_k$.
After decreasing $\delta$ and discarding finitely
many terms if necessary, we may also arrange that
$\overline{\Omega_k\cup U_k}$ is contained in the
chosen ball or disk cotangent bundle. In case~(2),
we choose these collars disjoint from the zero
section.

Fix a smooth function $\chi:\mathbb{R}\to[0,1]$
satisfying
\[
\chi(s)=1
\quad\text{for }s\leq-\frac12,
\qquad
\chi(s)=0
\quad\text{for }s\geq\frac12,
\]
and
\[
\chi'(s)<0
\quad\text{for }-\frac12<s<\frac12.
\]
Set
\[
h(s)\defeq A\chi\left(\frac{s}{\delta}\right).
\]

First suppose that $Y$ points outward along
$\Sigma_k$, so that
\[
\Omega_k\cap U_k
=
\{\Psi_k(s,x)\mid s\leq0\}.
\]
Define
\[
H_k(z)\defeq
\begin{cases}
A,
& z\in\Omega_k\setminus U_k,\\[2pt]
h(s),
& z=\Psi_k(s,x)\in U_k,\\[2pt]
0,
& z\notin\Omega_k\cup U_k.
\end{cases}
\]
On any boundary component along which $Y$ points
inward, use $h(-s)$ instead. Thus $H_k$ equals
$A$ on the interior side of each collar and
vanishes on its exterior side.

Since the transition profile is constant near
the ends of the collar, $H_k$ is smooth and
compactly supported in the chosen containing
domain. Taking $\delta$ sufficiently small
ensures that $H_k$ attains its maximum on a
nonempty open set. Its only critical values
are $0$ and $A$, and
\[
\max H_k=A>C_0.
\]
In case~(2), $H_k$ attains its maximum on a
neighborhood of $Q$.

By the definition of the relevant Hofer--Zehnder
capacity, $H_k$ admits a nonconstant periodic
Hamiltonian orbit with period $\tau_k\leq1$.
Since $H_k$ is constant outside the transition
region and strictly monotone in the collar
coordinate within that region, the orbit lies
on a hypersurface
\[
\Sigma_{k,s_k}\defeq\phi_Y^{s_k}(\Sigma_k),
\qquad |s_k|<\delta.
\]

On this hypersurface, the Hamiltonian vector
field is a constant multiple of the Reeb vector
field, with absolute multiplier at most
$\|h'\|_\infty$. Moreover,
\[
(\phi_Y^s)^*\lambda=e^s\lambda.
\]
Transporting the orbit to $\Sigma_k$ by
$\phi_Y^{-s_k}$ and reparametrizing it in the
positive Reeb direction therefore gives a
closed Reeb orbit whose period satisfies
\[
T_k
\leq
e^{-s_k}\|h'\|_\infty\tau_k
\leq
e^\delta\|h'\|_\infty
=
\frac{Ae^\delta}{\delta}\|\chi'\|_\infty.
\]
The right-hand side is independent of $k$,
which proves the required uniform period bound
in both cases.

In each case, we have obtained closed Reeb orbits
$\gamma_k\in\mathcal{R}(\Sigma_k)$ with uniformly
bounded periods. Claim~(3) of
Proposition~\ref{PropositionapproximationClarkeHausdorff}
then gives, after passing to a subsequence, a
limit $\gamma\in\mathcal{R}(\Sigma)$.
\end{proof}

\begin{corollary}\label{existanceofsystole}
Let $(\Sigma,\lambda)$ be a Lipschitz hypersurface
of contact type, and suppose that
$\mathcal{R}(\Sigma)\neq\emptyset$. Then $\Sigma$
admits a systole, that is, a closed generalized
Reeb orbit of minimal positive action.
In particular, $\sigma(\Sigma,\lambda)$ is
bounded below by a positive constant, and its
infimum is attained.

This applies, in particular, under the hypotheses
of Theorem~\ref{mainexistanceofcloedcharacteristics}.
\end{corollary}

\begin{proof}
Choose a sequence
$\gamma_k\in\mathcal{R}(\Sigma)$ such that
\[
\mathcal{A}(\gamma_k)
\longrightarrow
\inf\sigma(\Sigma,\lambda).
\]
Since the action spectrum is nonempty, its infimum
is finite, and the actions of this sequence are
bounded.

Taking $\Sigma_k=\Sigma$ and applying Claim~(3)
of Proposition~\ref{PropositionapproximationClarkeHausdorff},
we obtain, after passing to a subsequence,
convergence in the weak$^*$ topology of
$W^{1,\infty}$ to some
$\gamma\in\mathcal{R}(\Sigma)$. Moreover,
\[
0<
\mathcal{A}(\gamma)
=
\lim_{k\to\infty}\mathcal{A}(\gamma_k)
=
\inf\sigma(\Sigma,\lambda).
\]
This proves the claim.
\end{proof}

\begin{proof}[Proof of Theorem~\ref{maincapacitiestheorem}]
\textbf{Claim (1):}
Let $c$ be a capacity on smooth Liouville domains.
All Clarke--Hausdorff convergence statements below are understood
with the corresponding ambient Liouville form held fixed.

Let $(\Omega,\lambda)$ be a Lipschitz Liouville domain, and let
$\varphi_t$ denote the flow of the Liouville vector field $Y$
associated with $\lambda$. Since $\Omega$ is compact, $\varphi_t$
is defined on a neighborhood of $\Omega$ for all sufficiently
small $|t|$. Since $\lambda(Y)=0$, Cartan's formula gives
\[
\mathcal{L}_Y\lambda
=
\iota_Yd\lambda+d(\lambda(Y))
=
\lambda.
\]
Consequently,
\[
\varphi_t^*\lambda=e^t\lambda.
\]
Thus, whenever $W$ is a smooth Liouville domain in this
neighborhood and $|t|$ is sufficiently small,
\[
\varphi_t:(W,e^t\lambda)
\longrightarrow(\varphi_t(W),\lambda)
\]
is a strict Liouville isomorphism. Monotonicity in both directions
and conformality therefore imply
\begin{equation}\label{capacityliouvilleflowscaling}
c(\varphi_t(W),\lambda)
=
c(W,e^t\lambda)
=
e^t c(W,\lambda).
\end{equation}

Suppose that $(\Omega_k,\lambda)$ converges to $(\Omega,\lambda)$
in the Clarke--Hausdorff metric. We show that, for every sufficiently
small $\varepsilon>0$ and all sufficiently large $k$,
\begin{equation}\label{capacityliouvilleflowinclusions}
\varphi_{-\varepsilon}(\Omega)
\subseteq\Omega_k
\subseteq\varphi_\varepsilon(\Omega).
\end{equation}
Since $Y$ is positively transverse to $\partial\Omega$,
\[
\varphi_{-\varepsilon}(\Omega)\subseteq\operatorname{int}\Omega,
\qquad
\Omega\subseteq\operatorname{int}\varphi_\varepsilon(\Omega).
\]
Compactness of $\Omega$ and Hausdorff convergence of the domains
give $\Omega_k\subseteq\varphi_\varepsilon(\Omega)$ for all
sufficiently large $k$.

For the other inclusion, cover $\varphi_{-\varepsilon}(\Omega)$
by finitely many connected open balls centered on this set, with
closures contained in $\operatorname{int}\Omega$. Projection of
the outward unit conormal bundles gives Hausdorff convergence of
$\partial\Omega_k$ to $\partial\Omega$. Hence each ball is disjoint
from $\partial\Omega_k$ for all sufficiently large $k$. Each ball
also meets $\Omega_k$, since its center belongs to $\Omega$ and
the domains converge in Hausdorff distance. By connectedness,
each ball is then contained in $\operatorname{int}\Omega_k$.
This proves \eqref{capacityliouvilleflowinclusions}.

By smooth approximation and convergence of the outward unit
conormals, there exists a sequence of smooth Liouville domains
$(\Omega_k,\lambda)$ converging to $(\Omega,\lambda)$ in the
Clarke--Hausdorff metric. For any such sequence,
\eqref{capacityliouvilleflowinclusions} gives, for every
sufficiently small $\varepsilon>0$ and all sufficiently large
$j,k$,
\[
\Omega_k
\subseteq\varphi_\varepsilon(\Omega)
\subseteq\varphi_{2\varepsilon}(\Omega_j).
\]
Hence monotonicity and \eqref{capacityliouvilleflowscaling} give
\begin{equation}\label{capacityapproximationcomparison}
c(\Omega_k,\lambda)
\leq e^{2\varepsilon}c(\Omega_j,\lambda).
\end{equation}
Taking the upper limit in $k$ and the lower limit in $j$, we obtain
\[
\limsup_{k\to\infty}c(\Omega_k,\lambda)
\leq e^{2\varepsilon}
\liminf_{j\to\infty}c(\Omega_j,\lambda).
\]
Letting $\varepsilon\to0$, we conclude that the limit exists
in $[0,+\infty]$. We define
\[
\overline{c}(\Omega,\lambda)
\defeq
\lim_{k\to\infty}c(\Omega_k,\lambda).
\]

Interleaving any two smooth approximating sequences shows that
this limit is independent of the chosen sequence. For smooth
$\Omega$, the constant sequence gives
$\overline{c}(\Omega,\lambda)=c(\Omega,\lambda)$.

To prove continuity of the extension, let
$(\widetilde{\Omega}_k,\lambda)$ be Lipschitz Liouville domains
converging to $(\Omega,\lambda)$ in the Clarke--Hausdorff metric.
Fix a metric $d$ inducing the usual topology on $[0,+\infty]$.
For each $k$, choose a smooth Liouville domain $(W_k,\lambda)$
at Clarke--Hausdorff distance less than $1/k$ from
$\widetilde{\Omega}_k$ such that
\[
d\bigl(c(W_k,\lambda),
       \overline{c}(\widetilde{\Omega}_k,\lambda)\bigr)<1/k.
\]
Then $W_k\to\Omega$ in the Clarke--Hausdorff metric, so
$c(W_k,\lambda)\to\overline{c}(\Omega,\lambda)$. It follows that
\[
\overline{c}(\widetilde{\Omega}_k,\lambda)
\longrightarrow
\overline{c}(\Omega,\lambda).
\]

We now verify the capacity axioms.
Conformality passes to the limit along any smooth approximating
sequence:
\[
\overline{c}(\Omega,a\lambda)
=
\lim_{k\to\infty}c(\Omega_k,a\lambda)
=
a\lim_{k\to\infty}c(\Omega_k,\lambda)
=
a\,\overline{c}(\Omega,\lambda),
\qquad a>0.
\]
Nontriviality is inherited from $c$, since $\overline{c}$ agrees
with $c$ on the smooth class.

To verify monotonicity, let
\[
\varphi:(\Omega,\lambda)
\hookrightarrow(\Omega',\lambda')
\]
be a generalized Liouville embedding in the Lipschitz category.
Thus $\varphi$ is a Lipschitz embedding, its restriction to
$\operatorname{int}\Omega$ is smooth and symplectic, and there
exists a Lipschitz function $f:\partial\Omega\to\mathbb{R}$
such that
\[
(\varphi|_{\partial\Omega})^*\lambda'
-\lambda|_{\partial\Omega}
=
df.
\]
Choose smooth Liouville inner approximations $\Omega_j$ of
$\Omega$ and outer approximations $\Omega'_j$ of $\Omega'$,
converging in the respective Clarke--Hausdorff metrics, such that
\[
\Omega_j\subset\operatorname{int}\Omega,
\qquad
\Omega'\subset\operatorname{int}\Omega'_j.
\]
These are obtained from the smooth graph approximations in the
respective Liouville collars by inward and outward flow shifts
tending to zero and exceeding the uniform norms of the graph
functions in absolute value.

Collar projection gives a bi-Lipschitz homeomorphism
\[
P_j:\partial\Omega_j\longrightarrow\partial\Omega.
\]
Define the Lipschitz homotopy
\[
H:[0,1]\times\partial\Omega_j\longrightarrow\Omega,
\qquad
H(\tau,\varphi_s(x))=\varphi_{(1-\tau)s}(x),
\]
where $x\in\partial\Omega$ and $\varphi_s(x)\in\partial\Omega_j$.
Then $H_0$ is the inclusion, $H_1=P_j$, and
$H_\tau(\partial\Omega_j)\subset\operatorname{int}\Omega$
for $\tau<1$. Set $G=\varphi\circ H$. Since $\varphi$ is
symplectic on $\operatorname{int}\Omega$,
\[
G^*d\lambda'=H^*d\lambda
\quad\text{almost everywhere on }(0,1)\times\partial\Omega_j.
\]
Applying the Lipschitz homotopy formula to the smooth forms
$\lambda'$ and $\lambda$
\cite[Sections~4.1.9, 4.1.14, and~4.1.19]{Fed69}, we obtain
\[
(G_1^*\lambda'-H_1^*\lambda)
-
(G_0^*\lambda'-H_0^*\lambda)
=
d\left(
\int_0^1
\iota_{\partial_\tau}(G^*\lambda'-H^*\lambda)\,d\tau
\right).
\]
Since $P_j$ is bi-Lipschitz, the boundary condition gives
\[
G_1^*\lambda'-H_1^*\lambda
=
P_j^*\bigl(
(\varphi|_{\partial\Omega})^*\lambda'
-\lambda|_{\partial\Omega}
\bigr)
=
d(f\circ P_j).
\]
Hence
\[
G_0^*\lambda'-H_0^*\lambda
=
(\varphi|_{\partial\Omega_j})^*\lambda'
-\lambda|_{\partial\Omega_j}
\]
has a Lipschitz primitive. Since this form is smooth, its primitive
locally differs by a constant from a smooth primitive and is
therefore smooth.

Thus the restrictions
\[
\varphi|_{\Omega_j}:
(\Omega_j,\lambda)\hookrightarrow(\Omega'_j,\lambda')
\]
are generalized Liouville embeddings of smooth Liouville domains.
Monotonicity on the smooth class therefore gives
\[
c(\Omega_j,\lambda)\leq c(\Omega'_j,\lambda').
\]
Passing to the limit yields
\[
\overline{c}(\Omega,\lambda)
\leq
\overline{c}(\Omega',\lambda').
\]

Finally, uniqueness follows from the density of smooth Liouville
domains in the Clarke--Hausdorff metric with the ambient Liouville
form held fixed.

\medskip
\noindent
\textbf{Claim (2):}
Assume that $c$ is spectral whenever it is finite, and let
$(\Omega,\lambda)$ be a Lipschitz Liouville domain such that
\[
T\defeq\overline{c}(\Omega,\lambda)<+\infty.
\]

Choose smooth Liouville inner approximations $(\Omega_k,\lambda)$
converging to $(\Omega,\lambda)$ in the Clarke--Hausdorff metric.
By monotonicity,
\[
c(\Omega_k,\lambda)
=
\overline{c}(\Omega_k,\lambda)
\leq
\overline{c}(\Omega,\lambda)
=
T<+\infty.
\]
The spectrality assumption therefore gives closed Reeb orbits
$\gamma_k$ on $\partial\Omega_k$ with periods
\[
T_k=c(\Omega_k,\lambda).
\]
By continuity of the extension,
\[
T_k\longrightarrow T.
\]

Since the periods are uniformly bounded, Claim~(3) of
Proposition~\ref{PropositionapproximationClarkeHausdorff}
and Remark~\ref{liouvilledomainsremark} imply that, after
parametrizing the loops on a common interval and passing to
a subsequence,
\[
\gamma_k\longrightarrow
\gamma\in\mathcal{R}(\partial\Omega)
\]
uniformly and in the weak$^*$ topology of $W^{1,\infty}$.
Their actions converge as well, so
\[
T
=
\lim_{k\to\infty}T_k
=
\lim_{k\to\infty}\mathcal{A}(\gamma_k)
=
\mathcal{A}(\gamma)
=
\int_\gamma\lambda.
\]
Consequently,
\[
\overline{c}(\Omega,\lambda)
=
T
\in\sigma(\partial\Omega,\lambda),
\]
which concludes the proof.
\end{proof}

Throughout, ECH is taken with coefficients in $\mathbb{Z}/2$.
For disconnected contact manifolds, we use the tensor-product
description of ECH, with one $U$-map for each connected component,
as in \cite[Section~2.2]{Hut11}. The ECH spectrum and capacities
are understood in the distinguished sense of
\cite[Definitions~4.3 and~4.8]{Hut11}.

\begin{corollary}\label{ECHcapacitiescorrolarry}
Let $(\Sigma,\lambda)\subset(M,\omega)$ be a closed Lipschitz
hypersurface of contact type, where $\dim M=4$. Choose a closed
smooth hypersurface $S$ transverse to the Liouville vector field
such that $\Sigma$ is a Lipschitz graph in its Liouville collar,
and set
\[
\alpha\defeq\lambda|_S,
\qquad
\xi\defeq\ker\alpha.
\]
Let $P$ denote projection onto $S$ along the Liouville flow.
We consider graphs over $S$ in this collar, with the ambient
Liouville form held fixed, and use $P$ to identify their ECH
classes in the smooth case.

Then the following statements hold.
\begin{enumerate}
    \item For every $\Gamma\in H_1(S;\mathbb{Z})$ and every
    nonzero class $\sigma\in\operatorname{ECH}(S,\xi,\Gamma)$,
    the smooth ECH spectral invariant $c_\sigma$ admits a unique
    extension to continuous graphs that is continuous in the
    uniform norm on graph functions. Its restriction to Lipschitz
    graphs is also the unique Clarke--Hausdorff continuous
    extension of the smooth invariant.

    \item On $\Sigma$, every positive value of the extended
    spectral invariant admits a representation
    \[
    c_\sigma(\Sigma,\lambda)
    =\sum_{i=1}^N m_i\mathcal{A}(\gamma_i),
    \qquad
    \sum_{i=1}^N m_i[P\circ\gamma_i]=\Gamma
    \quad\text{in }H_1(S;\mathbb{Z}),
    \]
    where $m_i\in\mathbb{N}$ and each $\gamma_i$ is an
    embedded closed generalized Reeb orbit on $\Sigma$.
    Here embedded means that the Reeb-time parametrization
    is injective on its parameter circle. If
    $c_\sigma(\Sigma,\lambda)=0$, then $\Gamma=0$ and the
    empty sum gives the representation.

    \item If the ECH contact invariant of $(S,\xi)$ is nonzero,
    each entry of the distinguished ECH spectrum admits the same
    unique continuous extension, with values in $[0,+\infty]$.
    On $\Sigma$, every finite value
    $c_k^{\mathrm{ECH}}(\Sigma,\lambda)$, $k\geq1$, admits a
    representation as in~(2) with $\Gamma=0$.

    In particular, if $(\Omega,\lambda)$ is a four-dimensional
    Lipschitz Liouville domain, the extended distinguished spectrum
    of $(\partial\Omega,\lambda)$ agrees with Hutchings's ECH
    capacities of the subset $\Omega$
    \cite[Definition~4.9]{Hut11}. Every finite positive capacity
    is a sum of actions of embedded closed generalized Reeb orbits
    on $\partial\Omega$ with positive integer multiplicities,
    and their total homology class is zero in
    $H_1(\partial\Omega;\mathbb{Z})$.
\end{enumerate}
\end{corollary}

\begin{remark}\label{ECHcapacitiesremark}
The embedded generalized Reeb orbits appearing in such a
representation may intersect.

For example, consider the polydisc
\[
P(a,b)
=
\left\{
(z_1,z_2)\in\mathbb{C}^2:
\pi|z_1|^2\leq a,\quad
\pi|z_2|^2\leq b
\right\},
\qquad a,b>0.
\]
By \cite[Theorem~1.4]{Hut11}, its ECH capacities satisfy
\[
c_k^{\mathrm{ECH}}(P(a,b))
=
\min\left\{
am+bn:
m,n\in\mathbb{Z}_{\geq0},\quad
(m+1)(n+1)\geq k+1
\right\},
\qquad k\geq0.
\]
Thus these capacities can be represented using the embedded
closed generalized Reeb orbits
\[
\gamma_1:\mathbb{R}/a\mathbb{Z}\longrightarrow\partial P(a,b),
\qquad
\gamma_1(t)
=
\left(
\sqrt{\frac{a}{\pi}}e^{2\pi it/a},
\sqrt{\frac{b}{\pi}}
\right),
\]
and
\[
\gamma_2:\mathbb{R}/b\mathbb{Z}\longrightarrow\partial P(a,b),
\qquad
\gamma_2(t)
=
\left(
\sqrt{\frac{a}{\pi}},
\sqrt{\frac{b}{\pi}}e^{2\pi it/b}
\right).
\]
Their actions with respect to the standard Liouville form
$\lambda_0$ are $a$ and $b$, respectively, and their images
intersect at
\[
\left(
\sqrt{\frac{a}{\pi}},
\sqrt{\frac{b}{\pi}}
\right).
\]

These intersecting orbits demonstrate the nonuniqueness of
generalized Reeb dynamics. If generalized Reeb trajectories are
uniquely determined by their initial point, then distinct
embedded closed generalized Reeb orbits are disjoint. After
collecting repeated orbits, the representation therefore consists
of pairwise disjoint embedded orbits. This applies, for example,
to the symplectic convex four-polytopes of \cite{CH21}.
For this class, Naugle proves local uniqueness of oriented
unit-speed generalized characteristics
\cite[Proposition~3.2.2 and Theorem~3.2.30]{Nau18}.
The positive Reeb parametrization is obtained by integrating
$\lambda_0(\dot\gamma)$ along such a characteristic. Indeed,
if $B_r(0)$ is contained in the polytope and $\dot\gamma=J_0\nu$
for an outward unit normal $\nu$, then
\[
\lambda_0(\dot\gamma)
=\tfrac12\langle\gamma,\nu\rangle\geq r/2
\quad\text{almost everywhere}.
\]

For the polydisc, one can also choose disjoint orbits representing
these capacities, namely the two coordinate circles. It is not
clear to the author whether disjoint representatives can always
be chosen without assuming uniqueness of generalized Reeb dynamics.
\end{remark}

\begin{proof}[Proof of Corollary~\ref{ECHcapacitiescorrolarry}]
\textbf{Claim (1):}
Let $Y$ be the Liouville vector field associated with $\lambda$.
For a smooth graph function $u$, write
\[
F_u:S\longrightarrow\Sigma_u,
\qquad
F_u(x)=\phi_Y^{u(x)}(x).
\]
Since $(\phi_Y^s)^*\lambda=e^s\lambda$ and $\lambda(Y)=0$,
we have $F_u^*\lambda=e^u\alpha$.

Fix a nonzero class $\sigma\in\operatorname{ECH}(S,\xi,\Gamma)$.
For any smooth graph functions $u,v$, monotonicity and conformality
of ECH spectral invariants \cite[Section~2.3]{Iri15} give
\[
e^{-\|u-v\|_\infty}c_\sigma(S,e^v\alpha)
\leq c_\sigma(S,e^u\alpha)
\leq e^{\|u-v\|_\infty}c_\sigma(S,e^v\alpha).
\]
For a continuous graph function $u$, choose smooth $u_j\to u$
uniformly and define
\[
c_\sigma(\Sigma_u,\lambda)
\defeq\lim_{j\to\infty}c_\sigma(S,e^{u_j}\alpha).
\]
Comparison with $c_\sigma(S,\alpha)$ bounds the approximating
values uniformly. The displayed estimate then shows that they
form a Cauchy sequence and that the limit is independent of the
approximation. The same estimate passes to continuous $u,v$,
giving continuity in the uniform norm. Uniqueness follows from
the uniform density of smooth graph functions.

Clarke--Hausdorff convergence implies Hausdorff convergence
of the graphs. In a fixed collar, Hausdorff convergence to the
graph of a continuous function on the compact base $S$ implies
uniform convergence of the graph functions. This gives the
claimed Clarke--Hausdorff continuity on Lipschitz graphs.
Uniqueness in this topology follows from the smooth approximation
construction with $Y$ as transverse vector field.
Naturality for smooth graphs and passage to the uniform limit
give independence of the transverse hypersurface when the ECH
class is transported by projection along the Liouville flow.

\medskip
\noindent
\textbf{Claim (2):}
Use the smooth approximation construction with $Y$ as transverse
vector field to choose smooth graphs $\Sigma_j=\Sigma_{u_j}$
converging to $\Sigma$ in the Clarke--Hausdorff metric.
By an arbitrarily small smooth perturbation of each $u_j$,
we may assume that $e^{u_j}\alpha$ is nondegenerate. The
perturbations can be chosen to change each smooth graph by less
than $1/j$ in Clarke--Hausdorff distance, since its unit conormal
bundle varies continuously under $C^1$ perturbations of its
graph function.

Write
\[
L_j=c_\sigma(S,e^{u_j}\alpha),
\qquad
L=c_\sigma(\Sigma,\lambda).
\]
By Claim~(1), $L_j\to L$. For each $j$, the ECH complex in
class $\Gamma$ has only finitely many generators below any fixed
action bound. Its filtration can therefore change only at the
action of a generator in that class. Hence $L_j$ is realized by
an orbit set satisfying
\[
L_j=\sum_{i=1}^{N_j}m_i^j\mathcal{A}(\gamma_i^j),
\qquad
\sum_{i=1}^{N_j}m_i^j[P\circ\gamma_i^j]=\Gamma,
\]
where the $\gamma_i^j$ are embedded closed Reeb orbits on
$\Sigma_j$ and $m_i^j\in\mathbb{N}$. The empty orbit set is
allowed in class zero.

Claim~(3) of Proposition~\ref{PropositionapproximationClarkeHausdorff}
gives $\delta_0>0$ such that every closed Reeb orbit on
$\Sigma_j$ has period at least $\delta_0$ for all sufficiently
large $j$. Otherwise, a sequence of orbits with periods tending
to zero would contradict the positivity of the limiting period.
If $L=0$, then $L_j<\delta_0$ for large $j$, so the realizing
orbit sets are empty and $\Gamma=0$.

Suppose that $L>0$. Since
\[
\delta_0\sum_{i=1}^{N_j}m_i^j\leq L_j
\]
for large $j$, both $N_j$ and the multiplicities are bounded.
After passing to a subsequence and labelling the orbits, we may
assume that $N_j=N$ and $m_i^j=m_i$ for $i=1,\ldots,N$.
Each sequence $\gamma_i^j$ has uniformly bounded periods.
By Proposition~\ref{PropositionapproximationClarkeHausdorff},
after passing to a further subsequence and parametrizing the
loops on a common interval, we have
\[
\gamma_i^j\longrightarrow\gamma_i\in\mathcal{R}(\Sigma)
\]
uniformly and in the weak$^*$ topology of $W^{1,\infty}$,
simultaneously for $i=1,\ldots,N$. Their actions converge as well.
Moreover, $P\circ\gamma_i^j$ is uniformly close to
$P\circ\gamma_i$ for large $j$, so the two loops are homotopic
in $S$. Consequently,
\[
L=\sum_{i=1}^N m_i\mathcal{A}(\gamma_i),
\qquad
\sum_{i=1}^N m_i[P\circ\gamma_i]=\Gamma.
\]

Parametrize a limiting orbit by Reeb time,
$\gamma:[0,T]\to\Sigma$, with $\gamma(0)=\gamma(T)$.
If the induced map $\mathbb{R}/T\mathbb{Z}\to\Sigma$ is
not injective, choose $0\leq s<t<T$ with $\gamma(s)=\gamma(t)$.
The restriction to $[s,t]$ defines a closed generalized Reeb
orbit of period $t-s$. Concatenating the restrictions to $[0,s]$
and $[t,T]$ gives another of period $T-(t-s)$. Both satisfy the
Reeb inclusion almost everywhere. Their actions add to $T$, and
their oriented homology classes add to $[\gamma]$ in
$H_1(\Sigma;\mathbb{Z})$.

By Corollary~\ref{existanceofsystole}, every closed generalized
Reeb orbit on $\Sigma$ has period at least some $\delta>0$.
Each splitting increases the number of loops by one and preserves
their total period $T$, so their number is at most
$\lfloor T/\delta\rfloor$. Thus the procedure terminates in
embedded orbits. Applying it to each $\gamma_i$ and collecting
repeated orbits preserves both the total action and the total
homology class. This proves Claim~(2).

\medskip
\noindent
\textbf{Claim (3):}
Suppose that the ECH contact invariant of $(S,\xi)$ is nonzero.
The distinguished spectrum satisfies the same comparison as in
Claim~(1), entry by entry \cite[Definition~4.3]{Hut11}.
If $c_k^{\mathrm{ECH}}(S,\alpha)=+\infty$, the corresponding
entry is identically $+\infty$ on smooth graphs. If it is finite,
the comparison gives a unique extension continuous in the uniform
norm, as in Claim~(1).

Fix $k\geq1$ for which $c_k^{\mathrm{ECH}}(\Sigma,\lambda)$
is finite. Use the nondegenerate approximations from Claim~(2).
Their $k$-th distinguished values are positive, uniformly bounded,
and converge to $c_k^{\mathrm{ECH}}(\Sigma,\lambda)$.
By \cite[Definition~4.3 and Remark~4.4(a)]{Hut11}, each such
value is the spectral invariant of a class in the $\Gamma=0$
summand. Thus each is realized by an orbit set of total homology
class zero. The compactness and splitting argument of Claim~(2)
gives the asserted representation.

Finally, let $(\Omega,\lambda)$ be a four-dimensional Lipschitz
Liouville domain. By applying small inward Liouville-flow
shifts to smooth graph approximations, choose smooth Liouville
domains $\Omega_j\subset\operatorname{int}\Omega$ converging
to $\Omega$ in the Clarke--Hausdorff metric such that every
compact subset of $\operatorname{int}\Omega$ is contained in
$\operatorname{int}\Omega_j$ for all sufficiently large $j$.
Their boundaries are graphs in a fixed Liouville collar and have
nonzero ECH contact invariant by exact fillability. By continuity
and the smooth boundary formula \cite[Definition~4.8]{Hut11},
\[
c_k^{\mathrm{ECH}}(\partial\Omega,\lambda)
=\lim_{j\to\infty}c_k^{\mathrm{ECH}}(\partial\Omega_j,\lambda)
=\lim_{j\to\infty}c_k^{\mathrm{ECH}}(\Omega_j).
\]
Hutchings's capacity of the subset $\Omega$ is the supremum of
$c_k^{\mathrm{ECH}}(W)$ over all smooth Liouville domains
$W\subset\operatorname{int}\Omega$ admissible in
\cite[Definition~4.9]{Hut11}. Each $\Omega_j$ is admissible.
Conversely, each admissible $W$ is compact and hence lies in
$\operatorname{int}\Omega_j$ for all sufficiently large $j$.
Monotonicity \cite[Theorem~1.1]{Hut11} therefore gives
\[
c_k^{\mathrm{ECH}}(\Omega)
=\sup_{W\subset\operatorname{int}\Omega}c_k^{\mathrm{ECH}}(W)
=\lim_{j\to\infty}c_k^{\mathrm{ECH}}(\Omega_j)
=c_k^{\mathrm{ECH}}(\partial\Omega,\lambda).
\]
Thus the capacity depends only on the symplectic interior.
The representation by generalized Reeb orbits on $\partial\Omega$
follows from the first part of Claim~(3).
\end{proof}

{\footnotesize
\bibliography{citations}
\bibliographystyle{alpha}
}

\Address

\end{document}